\documentclass[11pt]{article}
\usepackage[margin=1in]{geometry}
\usepackage[pagewise]{lineno}
\usepackage{amsmath,amssymb,amsthm}
\usepackage{bm}
\usepackage[colorlinks=true,linkcolor=blue,citecolor=blue,urlcolor=blue]{hyperref}

\allowdisplaybreaks
\numberwithin{equation}{section}

\newcommand{\R}{\mathbb{R}}

\theoremstyle{plain}
\newtheorem{theorem}{Theorem}[section]
\newtheorem{lemma}{Lemma}[section]

\newtheorem{corollary}[theorem]{Corollary}
\theoremstyle{remark}
\newtheorem{remark}{Remark}[section]
\theoremstyle{definition}
\newtheorem{definition}{Definition}[section]

\title{Struwe-like Solutions for Magnetoviscoelastic Flows Coupled with Maxwell’s Equations}
\author{Xinyuan Xu\textsuperscript{1}, Ying Zhang\textsuperscript{2,$*$}, Boling Guo\textsuperscript{3}\\[2mm]
	\textsuperscript{1}Institute of Applied Physics and Computational Mathematics, Beijing 100088, China\\
	\textsuperscript{2}Jiangsu Normal University, Xuzhou, 221116, P. R. China.\\
    \textsuperscript{3}Graduate School of China Academy of Engineering Physics, Beijing 100193, China\\
	(\texttt{xuxinyuan25@gscaep.ac.cn}\quad\texttt{yz503576344@163.com}\quad\texttt{gbl@mail.iapcm.ac.cn})}
\date{}

\begin{document}
	
	\maketitle
	
	\begin{abstract}
In this paper, we establish the global existence and uniqueness of Struwe-like weak solutions to the incompressible magnetoviscoelastic fluid system coupled with Maxwell's equations in a two-dimensional periodic domain for general finite-energy initial data. Moreover, we show that only finitely many singular times can occur on any
finite time interval and characterize the singular points by the local concentration of the exchange energy. The existence proof relies on local energy estimates and compactness arguments, while the uniqueness follows from suitable energy estimates in fractional Sobolev spaces.
	\end{abstract}
	
	
	\section{Introduction}
	\setcounter{equation}{0}
	This paper studies the Cauchy problem for an evolution model of magneto-viscoelastic materials under a magnetic field satisfying Maxwell's equations.
	\begin{equation}\label{a1}
		\begin{cases}
			\partial_t v+(v\cdot\nabla) v+\nabla p=\nabla\cdot\bigl(W'(F)F^{\top}-\nabla M\odot\nabla M\bigr)+\nu\Delta v+(\nabla H)^{\top}M, & (0,T)\times\mathbb{T}^2\\[1mm] 
			\partial_t F+(v\cdot\nabla) F=\nabla v\,F+\kappa\Delta F,& \\[1mm]
			\partial_t M+(v\cdot\nabla) M=-M\times(\Delta M+H)-M\times\bigl(M\times(\Delta M+H)\bigr),&\\[1mm]
			\partial_t E+E=\nabla\times H,& \\[1mm]
			\partial_t(H+M)=-\nabla\times E,&\\[1mm]
			\nabla\cdot v=0,\quad|M|=1 &
		\end{cases}
	\end{equation}
	with initial data
	\begin{equation}\label{a2}
		\begin{aligned}
			&v(x,0)=v_0(x),\quad F(x,0)=F_0(x),\quad M(x,0)=M_0(x),\quad |M_0|\equiv 1,\\
			&E(x,0)=E_0(x),\quad H(x,0)=H_0(x),
		\end{aligned}
	\end{equation}
	where $Q_T=(0,T)\times\mathbb T^2$. The fields $v:Q_T\to\R^2$, $F:Q_T\to\R^{2\times2}$,
	$M:Q_T\to\mathbb S^2$, $E,H:Q_T\to\R^3$ and $p:Q_T\to\R$ denote the velocity, deformation gradient,
	magnetization, electric field, magnetic field and pressure, respectively. We assume $\nu,\kappa>0$.
	We use $(\nabla H)_{\alpha j}=\partial_jH_\alpha$ and
	$(\nabla M\odot\nabla M)_{ij}=\partial_iM\cdot\partial_jM$.
	The curl is taken in three dimensions with $\partial_3=0$.
	
	The magnetoviscoelastic system describes the interactions between fluid motion, elastic deformation and magnetization, and plays an important role in the mathematical modeling of magnetically responsive materials (see \cite{LiuWalkington,BFLS,Kalousek2021,KS} and the references therein). In recent years, considerable attention has been devoted to the well-posedness of magnetoviscoelastic systems. In 2018, Bene\v{s}ov\'a, Forster, Liu and Schl\"omerkemper \cite{BFLS} established the global existence of weak solutions to a two-dimensional magnetoelastic system under suitable smallness assumptions on the
	initial energy and the external magnetic field. In 2021, Kalousek, Kortum and Schl\"omerkemper \cite{Kalousek2021} extended this result by incorporating the stray field energy and relaxing the assumptions on the elastic energy density. They also established the local existence of strong solutions and weak-strong uniqueness. In the
	same year, Kalousek and Schl\"omerkemper \cite{KS} obtained the global existence of dissipative solutions for general initial data in two and three dimensions. For related models with a penalization of the unit-length constraint, the uniqueness of weak solutions and the global well-posedness of strong solutions in two dimensions were investigated in \cite{SZ2018,GKMS2022}, respectively. Further results concerning local well-posedness and global existence for small initial data can be found in \cite{DSS2023,JLL2023,Liu2026}.
	
	An important issue in the study of magnetoviscoelastic systems is whether the smallness assumption on the initial energy can be removed while preserving the unit-length constraint on the magnetization. In 1985, Struwe \cite{Struwe1985} established the existence and uniqueness of global weak solutions to the harmonic map heat flow on Riemannian surfaces in a class of solutions which are smooth except at finitely many singular points. In 1993, Guo and Hong \cite{GH1993} obtained a similar existence and partial regularity result for the two-dimensional Landau--Lifshitz equation. The uniqueness and bubbling phenomena for this equation were further
	investigated by Harpes \cite{Harpes2004}. For the hydrodynamic flow of nematic liquid crystals, Lin, Lin and Wang \cite{LLW2010} and Hong \cite{Hong2011} independently established the global existence of weak solutions in two dimensions. Related uniqueness results were obtained in \cite{LW2010,DZ2016}. Inspired by these works, De Anna, Kortum and Schl\"omerkemper \cite{DKS2022} established the global existence and uniqueness of Struwe-like solutions to a two-dimensional magnetoviscoelastic system with a prescribed external magnetic field. Furthermore, they characterized the singular points by the concentration of the exchange energy.
	
	If $F\equiv0$, system \eqref{a1} reduces to an incompressible Navier-Stokes-Landau-Lifshitz-Maxwell system. The mathematical analysis of the Landau--Lifshitz equation coupled with Maxwell's equations has attracted considerable attention due to its physical background and mathematical relevance. In 2007, Ding, Guo, Lin and Zeng \cite{DGLZ2007} established the global existence of weak solutions to a Landau-Lifshitz-Maxwell system with internal polarization. In 2009, Ding and Lin \cite{DL2009} and Ding, Liu and Wang \cite{DLW2009} investigated the existence and partial regularity of weak solutions in two and three dimensions, respectively.
	In 2014, Dumas and Sueur \cite{DS2014} established weak-strong uniqueness for the Maxwell-Landau-Lifshitz equations. For the Landau-Lifshitz equation coupled with the incompressible Navier-Stokes equations, Wang and Guo \cite{WG2017} proved the
	existence and uniqueness of weak solutions in two dimensions. In 2019, Guo and Liu \cite{GL2019} studied the existence of weak and smooth solutions to the incompressible
	Navier-Stokes-Landau-Lifshitz-Maxwell equations in two and three dimensions. For the magnetoviscoelastic system coupled with Maxwell's equations, Guo and Xu \cite{GX2026} established the global existence of weak solutions under a smallness assumption on the initial energy and the local existence of strong solutions for sufficiently regular initial data in two dimensions.
	
	Our goal is to remove the initial energy restriction in the coupled problem and to prove uniqueness in a class of Struwe-like weak solutions. In the model of De Anna, Kortum and Schl\"omerkemper \cite{DKS2022} the external magnetic field is prescribed. Here $H$ evolves with $E$ and $M$, and the basic energy estimate controls $E,H$ only in $L^\infty(0,T;L^2)$.
Two features of the coupling allow us to work at this regularity.
First, we write
\begin{equation*}
 (\nabla H)^\top M=\nabla(M\cdot H)-(\nabla M)^\top H   
\end{equation*}
in distributions. This gives an equation for $p-M\cdot H$ that requires no spatial derivative of $H$. Localizing both Maxwell equations with the same weight $\phi^2$ leaves a flux bounded by
$C\int_{\mathbb T^2}|E||H||\phi||\nabla\phi|\,\mathrm{d}x$.
Second, the equation for $H+M$ allows a difference estimate in $L^2$
without differentiating the magnetization difference in time.
	
	Following \cite{DKS2022}, we first introduce the notion of a Struwe-like weak solution to system \eqref{a1}. 
	\begin{definition}\label{def1.1}
		A quintuple $(v,F,M,E,H)$ is called a Struwe-like solution to system~\eqref{a1} in $(0,T)\times\mathbb T^2$ with initial data $(v_0,F_0,E_0,H_0)\in L^2(\mathbb T^2)\times L^2(\mathbb T^2)\times L^2(\mathbb T^2)\times L^2(\mathbb T^2)$ and $M_0\in H^1(\mathbb T^2)$, satisfying $\nabla\cdot v_0=0$ and $|M_0|=1$, if it fulfills
		\begin{equation}\label{aa}
			\begin{alignedat}{2}
				v &\in L^\infty(0,T;L^2(\mathbb T^2))\cap L^2(0,T;H^1(\mathbb T^2)),
				&\qquad \quad&\partial_t v\in L^2(T_i,\widetilde T;H^{-1}(\mathbb T^2)),\\[1mm]
				F &\in L^\infty(0,T;L^2(\mathbb T^2))\cap L^2(0,T;H^1(\mathbb T^2)),
				&\qquad \quad&\partial_t F\in L^{\frac{4}{3}}(0,T;H^{-1}(\mathbb T^2)),\\[1mm]
				M &\in L^\infty(0,T;H^1(\mathbb T^2))\cap L^2(T_i,\widetilde T;H^2(\mathbb T^2)),&\qquad \quad
				&\partial_t M\in L^2(T_i,\widetilde T;L^2(\mathbb T^2)),\\[1mm]
				E &,H \in L^\infty(0,T;L^2(\mathbb T^2)),&\qquad \quad
				&\partial_t E,\ \partial_t H\in L^2(0,T;H^{-1}(\mathbb T^2)).
			\end{alignedat}
		\end{equation}
		Here $0<T_1<\cdots<T_N\leq T$ is a possibly empty finite family of times, and $T_0=0$.
		For any $i\in\{0,\ldots,N\}$ with $T_i<T$, the local bounds in \eqref{aa} hold for any
		$T_i<\widetilde T\leq T$ such that $(T_i,\widetilde T]\cap\{T_1,\ldots,T_N\}=\varnothing$. 
		
		Furthermore, the following identities are satisfied. For any $\phi\in \dot{H}^1(\mathbb T^2)$,
		\begin{equation*}
			\int_{\mathbb T^2}v(t,x)\cdot\nabla\phi(x)\mathrm{d}x=0,\qquad\text{for any }t\in(0,T).
		\end{equation*}
		For any $\varphi\in C_c^\infty([0,T)\times\mathbb T^2;\mathbb R^2)$ with $\nabla\cdot \varphi=0$,
		\[
		\begin{aligned}
			&-\int_0^T\int_{\mathbb T^2}v\cdot\partial_t\varphi\mathrm{d}x\mathrm{d}t-\int_0^T\!\!\int_{\mathbb T^2}
			(v\otimes v):\nabla\varphi\mathrm{d}x\mathrm{d}t+\nu\int_0^T\int_{\mathbb T^2}
			\nabla v:\nabla\varphi\mathrm{d}x\mathrm{d}t\\
			=&\int_{\mathbb T^2}v_0(x)\cdot\varphi(0,x)\mathrm{d}x+\int_0^T\int_{\mathbb T^2}(\nabla M\odot\nabla M):\nabla\varphi\mathrm{d}x\mathrm{d}t\\
			&-\int_0^T\int_{\mathbb T^2}W'(F)F^\top:\nabla\varphi\mathrm{d}x\mathrm{d}t
			-\int_0^T\int_{\mathbb T^2}H\cdot\bigl((\varphi\cdot\nabla)M\bigr)\mathrm{d}x\mathrm{d}t.
		\end{aligned}
		\]
		Similarly, for any $\Xi\in C_c^\infty([0,T)\times\mathbb T^2;\mathbb R^{2\times2})$,
		\[
		\begin{aligned}
			-&\int_0^T\!\!\int_{\mathbb T^2}F:\partial_t\Xi\mathrm{d}x\mathrm{d}t-\int_0^T\int_{\mathbb T^2}
			F:\bigl((v\cdot\nabla)\Xi\bigr)\mathrm{d}x\mathrm{d}t\\
            &-\int_0^T\int_{\mathbb T^2}((\nabla v)F):\Xi\mathrm{d}x\mathrm{d}t+\kappa\int_0^T\int_{\mathbb T^2}
			\nabla F:\nabla\Xi\mathrm{d}x\mathrm{d}t=\int_{\mathbb T^2}F_0(x):\Xi(0,x)\mathrm{d}x .
		\end{aligned}
		\]
		For any $\eta,\zeta\in C_c^\infty([0,T)\times\mathbb T^2;\mathbb R^3)$, the Maxwell equations satisfy
		\[
		\begin{aligned}
			-\int_0^T\int_{\mathbb T^2}E\cdot\partial_t\eta\mathrm{d}x\mathrm{d}t+\int_0^T\!\!\int_{\mathbb T^2}E\cdot\eta\mathrm{d}x\mathrm{d}t=\int_{\mathbb T^2}E_0(x)\cdot\eta(0,x)\mathrm{d}x+\int_0^T\int_{\mathbb T^2}
			H\cdot(\nabla\times\eta)\mathrm{d}x\mathrm{d}t,
		\end{aligned}
		\]
		and
		\[
		\begin{aligned}
			-\int_0^T\int_{\mathbb T^2}(H+M)\cdot\partial_t\zeta\mathrm{d}x\mathrm{d}t
			+\int_0^T\int_{\mathbb T^2}E\cdot(\nabla\times\zeta)\mathrm{d}x\mathrm{d}t=\int_{\mathbb T^2}(H_0+M_0)(x)\cdot\zeta(0,x)\mathrm{d}x.
		\end{aligned}
		\]
		Finally, the magnetization equation is satisfied pointwise almost everywhere in $(0,T)\times\mathbb T^2$,
		\begin{equation*}
			\partial_t M+(v\cdot\nabla)M=-M\times(\Delta M+H)-M\times\bigl(M\times(\Delta M+H)\bigr),
		\end{equation*}
		together with the initial condition $M(t,\cdot)\longrightarrow M_0$ in $L^2(\mathbb T^2)$ as $t\to0^+$.
		
		If $\{T_1,\ldots,T_N\}$ is the smallest set for which the above conditions hold, its elements are called the singular times of the Struwe-like solution.
	\end{definition}
	We assume that the elastic energy density $W:\R^{2\times2}\to\R$ is convex, belongs to $C^{k+1}$ for a fixed integer $k\geq2$, and satisfies $W(0)=W'(0)=0$ together with the following bounds.
	
	(i) There exists a positive constant $C_1$ such that
	\begin{equation}\label{a4}
		C_1(|A|^2-1)\le W(A)\le C_1(|A|^2+1),\qquad \forall A\in\R^{2\times2}.
	\end{equation}
	
	(ii) There exists positive constants $\chi>0$, $C_2$ such that
	\begin{equation}\label{a5}
		|W'(A)-\chi A|\le C_2,\qquad \forall A\in\R^{2\times2}.
	\end{equation}
	
	(iii) There exists a positive constant $C_3$ such that
	\begin{equation}\label{a6}
		\sup_{A\in\R^{2\times2}}|D^{j}W(A)|\le C_3,\qquad 2\le j\le k+1.
	\end{equation}
	By \eqref{a6} with $j=2$, $W'$ is globally Lipschitz. In particular, $|W'(A)|\le C_3|A|$ since $W'(0)=0$. We use \eqref{a5} to estimate the elastic remainder in Lemma~\ref{lem3.5}.
	
	The main results of this paper are as follows. 
	
	\begin{theorem}\label{thm1.1}
		Let $(v_0,F_0,M_0,E_0,H_0)\in L^2(\mathbb T^2)\times L^2(\mathbb T^2)\times H^1(\mathbb T^2)\times L^2(\mathbb T^2)\times L^2(\mathbb T^2)$
		be given initial data satisfying $\nabla\cdot v_0=0$ in the sense of distributions. Assume that $|M_0|=1$ almost everywhere in $\mathbb T^2$. Then there exists a unique global Struwe-like solution $(v,F,M,E,H)$ to system \eqref{a1} in the sense of Definition \ref{def1.1}. Furthermore, there exist constants $\varepsilon_0>0$ and $R_0>0$ such that, for each singular time $T_i$, there is at least one singular point $y_i\in\mathbb T^2$ characterized by the condition
		\begin{equation*}
			\limsup_{t\to T_i^-}\int_{B_R(y_i)}|\nabla M(t,x)|^2\mathrm{d}x\geq \varepsilon_0,
		\end{equation*}
		for any $0<R\leq R_0$.
	\end{theorem}
	\begin{remark}
		We emphasize that no smallness assumption on the initial energy
		is imposed in Theorem \ref{thm1.1}. The main idea is to exploit the smallness of the local exchange energy. Indeed, since $M_0\in H^1(\mathbb T^2)$, we have
		\begin{equation*}
			\lim_{R\to0^+}\sup_{x_0\in\mathbb T^2}
			\int_{B_R(x_0)}|\nabla M_0(x)|^2\mathrm{d}x=0.
		\end{equation*}
		By means of the local energy inequality, this smallness can be preserved for a sufficiently short time. Furthermore, the dissipation of the total energy ensures that only finitely many singular times can occur on any finite time interval.
	\end{remark}
\begin{remark}
    We consider the periodic domain $\mathbb T^2$ to avoid
    boundary terms in the energy estimates and to take advantage
    of the compactness of the domain in the analysis of singularities.
\end{remark}

	We now explain the main ideas and difficulties encountered in establishing
	the global existence and uniqueness of Struwe-like weak solutions to
	system \eqref{a1}. A key step in proving the global existence of Struwe-like weak solutions is to establish a uniform lower bound for the lifespans of the approximate strong solutions.
	
	Due to the nonlinear structure of the magnetization equation, the basic energy estimate only provides a bound for $\|M\times(\Delta M+H)\|_{L^2(0,t;L^2)}$. Recalling that $|M|=1$, we have
	\begin{equation*}
		\|\Delta M\|_{L^2}^2=\|M\times\Delta M\|_{L^2}^2+\|\nabla M\|_{L^4}^4.
	\end{equation*}
	Hence, the main difficulty lies in controlling $\|\nabla M\|_{L^4}^4$ without imposing any smallness condition on the initial energy. To overcome this difficulty, following the strategy in \cite{DKS2022}, we establish a local energy inequality and make use of
	the local interpolation inequality to obtain suitable estimates of $\|\Delta M\|_{L^2(0,t;L^2)}$. Together with the blow-up criterion and compactness arguments, we obtain the local existence of weak solutions. Furthermore, by exploiting the energy dissipation of the coupled system and analyzing the concentration of the exchange energy, we show that only finitely many singular times can occur on any finite
	time interval. We can thus extend the weak solution globally.
	
	For uniqueness, write $\delta$ for the difference of two solutions. Testing the difference equations for $\delta E$ and $\delta H+\delta M$ against these same fields cancels the two curl terms involving the pair. The remaining source $-\nabla\times\delta M$ in the equation for $\delta E$ is controlled by the fractional dissipation of $\delta M$. The resulting estimate closes on each regular interval. Weak continuity then transfers equality of the solutions across each singular time.

	The rest of this paper is divided into three sections. In Section 2, we introduce the function spaces and recall the interpolation, product, transport and precession estimates used below. In Section 3, we prove the existence of global Struwe-like weak solutions to system \eqref{a1}. In Section 4, we establish the uniqueness of Struwe-like weak solutions by deriving suitable energy estimates for the differences of two solutions in fractional Sobolev spaces and applying Gr\"onwall's inequality. This completes the proof of our main theorem.
	
	\section{Preliminaries}
	\setcounter{equation}{0}
	\vskip .1in 
	\ \ \ \ In this section we introduce several tool lemmas which serve as a preparation for the proofs of our main results.  For $0\leq a<b\leq T$, we first introduce the following notation for the energy spaces of the velocity, the deformation gradient, and the
	magnetization.
	\begin{align*}
		\mathcal H(a,b)&:= \Bigl\{\, v:[a,b]\times\mathbb{T}^2\to\mathbb{R}^2 :v \text{ is measurable and }\\
		&\qquad
		\operatorname*{ess\,sup}_{a\leq t\leq b}
		\int_{\mathbb{T}^2}|v|^2\mathrm{d}x
		+\int_a^b\!\!\int_{\mathbb{T}^2}|\nabla v|^2\mathrm{d}x\mathrm{d}t<\infty \,\Bigr\},\\[2mm]
		\mathcal K(a,b)
		&:= \Bigl\{\, G:[a,b]\times\mathbb{T}^2\to\mathbb{R}^{2\times2} :
		G \text{ is measurable and }\\
		&\qquad
		\operatorname*{ess\,sup}_{a\leq t\leq b}
		\int_{\mathbb{T}^2}|G|^2\mathrm{d}x
		+\int_a^b\!\!\int_{\mathbb{T}^2}|\nabla G|^2\mathrm{d}x\mathrm{d}t
		<\infty \,\Bigr\},\\[2mm]
		\mathcal V(a,b)
		&:= \Bigl\{\, M:[a,b]\times\mathbb{T}^2\to\mathbb{S}^2 :
		M \text{ is measurable and }\\
		&\qquad
		\operatorname*{ess\,sup}_{a\leq t\leq b}
		\int_{\mathbb{T}^2}|\nabla M|^2\mathrm{d}x
		+\int_a^b\!\!\int_{\mathbb{T}^2}
		\bigl(|\nabla^2 M|^2+|\partial_t M|^2\bigr)\mathrm{d}x\mathrm{d}t
		<\infty \,\Bigr\},\\
        \mathcal X(a,b)
       &:= \Bigl\{\, U:[a,b]\times\mathbb{T}^2\to\mathbb{R}^3 :
       U \text{ is measurable and }\operatorname*{ess\,sup}_{a\leq t\leq b}
    \int_{\mathbb{T}^2}|U|^2\mathrm{d}x<\infty \,\Bigr\}.
	\end{align*}
	Then, we recall a local $L^4$ estimate on $\mathbb T^2$ that follows from the two-dimensional Sobolev inequality.
	\begin{lemma}\label{lem2.1}
		(\cite{Struwe1985},Lemma 3.1)There exists a constant $C_1$ such that for any $f \in \mathcal H(0,T)$ and any $R>0$,
		\begin{equation*}
			\int_{0}^{T}\int_{\mathbb{T}^2}|f|^4\,\mathrm{d}x\,\mathrm{d}t
	        \leq C_1\left(\operatorname*{ess\,sup}_{0<t<T,\; x\in\mathbb T^2}
	        \int_{B_R(x)}|f(t,y)|^2\,\mathrm{d}y\right)
	        \int_{0}^{T}\int_{\mathbb{T}^2}\bigl(|\nabla f|^2+R^{-2}|f|^2\bigr)\,\mathrm{d}x\,\mathrm{d}t.
		\end{equation*}
	\end{lemma}
	This lemma will be a consequence of a more refined local result:
	\begin{lemma}\label{lem2.2}
		(\cite{Struwe1985},Lemma 3.2)	Let $x_0\in\mathbb T^2$, $R>0$ and let
	    $\varphi\in C_c^\infty(B_R(x_0))$ be radially nonincreasing about $x_0$, with
	    $0\leq\varphi\leq1$ and $\varphi=1$ on $B_{\frac{R}{2}}(x_0)$. Then
		\begin{equation*}
			\int_{0}^{T}\int_{\mathbb{T}^2}|f|^4\varphi\mathrm{d}x\mathrm{d}t\leq C_1
			\left(\operatorname*{ess\,sup}_{0<t<T,\;x\in\mathbb T^2}
	            \int_{B_R(x)}|f(t,y)|^2\,\mathrm{d}y\right)\left(\int_{0}^{T}\int_{\mathbb{T}^2}|\nabla f|^2\varphi\mathrm{d}x\mathrm{d}t
			+ R^{-2}\int_{0}^{T}\int_{\mathbb{T}^2}|f|^2\varphi\mathrm{d}x\mathrm{d}t\right)
		\end{equation*}
		where $C_1$ is independent of $R$, $T$ and $\varphi$.
	\end{lemma}
	Next, we introduce the product laws between homogeneous Sobolev spaces.
	\begin{lemma}\label{lem2.3}
		(\cite{DZ2016}, Theorem A.1)	Let $s$ and $t$ be two real numbers such that $|s|$ and $|t|$ belong to $[0,\frac{d}{2})$. Let us assume that $s+t$ is positive, then there exists a positive constant $C$ such that
		\begin{equation*}
			\|ab\|_{\dot{H}^{s+t-\frac{d}{2}}(\mathbb{T}^d)}
			\le C\,\|a\|_{\dot{H}^s(\mathbb{T}^d)}\,\|b\|_{\dot{H}^t(\mathbb{T}^d)},
		\end{equation*}
		for any $a\in\dot{H}^s(\mathbb{T}^d)$ and for any $b\in\dot{H}^t(\mathbb{T}^d)$.
	\end{lemma}
	Finally, we recall two estimates for the transport and precession
	terms in the difference equations.
	\begin{lemma}\label{lem2.4}
		(\cite{DKS2022}, Lemma 6.2)	Let $v\in\dot H^1(\mathbb T^2)$ be divergence free,
		and let $B\in\dot H^{\frac{1}{2}}(\mathbb T^2)$.
		Assume that $v$ and $B$ have zero spatial mean. Then
		\begin{equation*}
			\left|\big\langle v\cdot\nabla B,B\big\rangle_{\dot H^{-\frac{1}{2}}}\right|
			\leq C\|\nabla v\|_{L^2}\|\nabla B\|_{\dot H^{-\frac{1}{2}}}\|B\|_{\dot H^{-\frac{1}{2}}} .
		\end{equation*}
	\end{lemma}
	
	\begin{lemma}\label{lem2.5}
		(\cite{DKS2022}, Proposition 6.1)	Let $M_1,M_2\in H^2(\mathbb T^2)$ and $\delta M=M_1-M_2$. For any $\varepsilon>0$,
		\begin{equation*}
			\left|\big\langle M_{2,h}\times\Delta\delta M,\Delta\delta M
			\big\rangle_{\dot H^{-\frac{1}{2}}}\right|\leq C\left(1+\|\nabla M_2\|_{L^2}^2\right)\|\Delta M_2\|_{L^2}^2\|\nabla\delta M\|_{\dot H^{-\frac{1}{2}}}^2+\varepsilon\|\Delta\delta M\|_{\dot H^{-\frac{1}{2}}}^2 .
		\end{equation*}
	\end{lemma}

	\section{Existence of weak solutions}
	\setcounter{equation}{0}	
	This section is devoted to the proof of the first statement of Theorem \ref{thm1.1}, concerning the existence of Struwe-like solutions, as presented in Definition \ref{def1.1}. We first state our existence result in the following theorem.
	\begin{theorem}\label{thm3.1}
		Let $T>0$, and $(v_0(x),F_0(x),E_0(x),H_0(x))\in L^2(\mathbb{T}^{2})\times L^2(\mathbb{T}^{2})\times L^2(\mathbb{T}^{2})\times L^2(\mathbb{T}^{2})$, $M_0(x)\in H^1(\mathbb{T}^{2})$ be initial data satisfying $\nabla\cdot v_0=0$ and $|M_0|=1$ almost everywhere in $\mathbb T^2$. Then system \eqref{a1} admits a weak solution $(v,F,M,E,H)\colon [0,T]\times\mathbb T^2\longrightarrow\mathbb R^2\times\mathbb R^{2\times2}\times\mathbb S^2\times\mathbb R^3\times\mathbb R^3$ with the prescribed initial data, such that $(v,F,E,H)\in\mathcal H(0,T)\times\mathcal K(0,T)\times\mathcal X(0,T)\times\mathcal X(0,T)$ and
		\begin{equation*}
			M \in  \bigcup_{i=1}^{N}\ \bigcap_{\varepsilon>0} \mathcal V(T_{i-1},\,T_i-\varepsilon)\ \cup\ \mathcal V(T_N,\,T).
		\end{equation*}
		for finitely many $0=T_0<T_1<\cdots<T_N< T$. Moreover there exist constants $\varepsilon_0>0$ and $R_0>0$ such that, for each singular time $T_i$, there is at least one point $y_i\in\mathbb T^2$ satisfying
		\begin{equation*}
			\limsup_{t\to T_i^-}\int_{B_R(y_i)}|\nabla M(t,x)|^2\mathrm{d}x
			\geq \varepsilon_0, \qquad\text{for any }0<R\leq R_0 .
		\end{equation*}
	\end{theorem}
	
	We first obtain a common existence interval for the strong solutions with regularized initial data. We then pass to the limit and continue the resulting weak solution up to the first singular time. At each singular time the energy drops by at least a fixed positive amount, so the construction needs to be restarted only finitely many times. As in \cite[Section~2]{DKS2022}, we approximate the initial data by a sequence
	\[
	(v_0^m,F_0^m,M_0^m,E_0^m,H_0^m)
	\in H^1(\mathbb T^2)\times H^1(\mathbb T^2)\times H^2(\mathbb T^2)
	\times H^1(\mathbb T^2)\times H^1(\mathbb T^2)
	\]
	such that \(\nabla\cdot v_0^m=0\), \(|M_0^m|=1\), and
	\[
	\begin{aligned}
		v_0^m&\to v_0 \quad\text{in }L^2(\mathbb T^2),&
		F_0^m&\to F_0 \quad\text{in }L^2(\mathbb T^2),&
		M_0^m&\to M_0 \quad\text{in }H^1(\mathbb T^2),\\
		E_0^m&\to E_0 \quad\text{in }L^2(\mathbb T^2),&
		H_0^m&\to H_0 \quad\text{in }L^2(\mathbb T^2).
	\end{aligned}
	\]
	By Lemma~\ref{lem3.1}, each approximation gives a local strong solution $(v^m,F^m,M^m,E^m,H^m)$ of \eqref{a1}. Denoting its maximal existence time by $T^m>0$, we have, for any $0<t<T^m$,
	\begin{equation*}
		\begin{split}
			(v^m,F^m)&\in C([0,T^m];H^1(\mathbb T^2))
			\cap L^2(0,T^m;H^2(\mathbb T^2)),\\
			M^m&\in C([0,T^m];H^2(\mathbb T^2))
			\cap L^2(0,T^m;H^3(\mathbb T^2)),\\
			(E^m,H^m)&\in C([0,T^m];H^1(\mathbb T^2)).
		\end{split}
	\end{equation*}
	Our aim is to find $\tilde{T}\in(0,T)$ such that $\tilde{T}<T^m$ for any $m\in\mathbb N$. We first derive a priori estimates for the strong solutions on $[0,t]$ with $t<T^m$. We omit the superscript $m$ in these calculations.
	
	Following \cite{Struwe1985,LLW2010,DKS2022}, we begin with the initial energy
	\begin{equation*}
		\mathcal E_0:=\frac{1}{2}\int_{\mathbb T^2}
		\left(|v_0|^2+2W(F_0)+|\nabla M_0|^2+|E_0|^2+|H_0|^2
		\right)\mathrm{d}x.
	\end{equation*}
	Next, we recall the basic energy law that the system satisfies. Indeed, multiplying the momentum equation of \eqref{a1} by $v$, the equation for the deformation tensor by $W'(F)$, the magnetization equation by $-(\Delta M+H)$, and the two Maxwell equations by $E$ and $H$, respectively, and integrating over $[0,t]\times\mathbb T^2$, we obtain
	\begin{equation*}
		\begin{split}
			&\int_{\mathbb T^2}\left(|v(t)|^2+2W(F(t))+|\nabla M(t)|^2+|E(t)|^2+|H(t)|^2
			\right)\mathrm{d}x\\
			&\quad+2\int_0^t\int_{\mathbb T^2}
			\left(\nu|\nabla v|^2+\kappa\nabla F:\nabla W'(F)+|M\times(\Delta M+H)|^2+|E|^2\right)\mathrm{d}x\mathrm{d}s\\
			=&\int_{\mathbb T^2}\left(|v_0|^2+2W(F_0)+|\nabla M_0|^2+|E_0|^2+|H_0|^2
			\right)\mathrm{d}x .
		\end{split}
	\end{equation*}
	We remark the presence of dissipative terms in the second line of the above identity. For the velocity field $v$, the dissipation provides a bound for $\nabla v$, while for the magnetization $M$ a more elaborate analysis is required. For the deformation tensor $F$, the term involving $\nabla F$ satisfies $\nabla F:\nabla W'(F)\geq0$ since $W$ is convex, leading to the following energy inequality
	\begin{equation}\label{c1}
		\begin{split}
			&\int_{\mathbb T^2}\left(|v(t)|^2+2W(F(t))+|\nabla M(t)|^2+|E(t)|^2+|H(t)|^2
			\right)\mathrm{d}x\\
			&\quad+2\int_0^t\int_{\mathbb T^2}
			\left(\nu|\nabla v|^2+|M\times(\Delta M+H)|^2+|E|^2\right)\mathrm{d}x\mathrm{d}s
			\le 2\mathcal E_0 .
		\end{split}
	\end{equation}
	To control $\nabla F$, we test the deformation equation by $F$. Since $\int_{\mathbb T^2}\nabla v\,\mathrm{d}x=0$, we may subtract $\overline F\,\overline F^\top$ from $FF^\top$ in the stretching term, where $\overline F$ is the spatial average of $F$. The periodic Ladyzhenskaya and Poincar\'e inequalities give
	\begin{equation*}
		\|FF^\top-\overline F\,\overline F^\top\|_{L^2}
		\leq \|F-\overline F\|_{L^4}^2+2|\overline F|\,\|F-\overline F\|_{L^2}
		\leq C\|F\|_{L^2}\|\nabla F\|_{L^2}.
	\end{equation*}
	Thus,
	\begin{equation*}
		\begin{split}
			\frac{1}{2}\frac{\mathrm{d}}{\mathrm{d}t}\int_{\mathbb T^2}|F|^2\mathrm{d}x
			+\kappa\int_{\mathbb T^2}|\nabla F|^2\mathrm{d}x
			&\leq C\|\nabla v\|_{L^2}\|F\|_{L^2}\|\nabla F\|_{L^2}\\
			&\leq \frac{\kappa}{2}\|\nabla F\|_{L^2}^2
			+C\|\nabla v\|_{L^2}^2
			\int_{\mathbb T^2}|F|^2\mathrm{d}x .
		\end{split}
	\end{equation*}
	Applying Gr\"onwall's inequality in its integrating factor form and using \eqref{c1}, we obtain
	\begin{equation}\label{c2}
		\int_0^t\int_{\mathbb T^2}|\nabla F|^2\mathrm{d}x\mathrm{d}s
		\leq C\|F_0\|_{L^2}^2\exp\left(C\int_0^t\|\nabla v(s)\|_{L^2}^2\mathrm{d}s\right)
		\leq C\|F_0\|_{L^2}^2
		\exp(C\mathcal E_0)=: \mathcal L
	\end{equation}
	for any $0\leq t<T^m$, where $C$ may depend on the fixed parameters $\nu$ and $\kappa$.
	
	In the present model the magnetic field $H$ evolves according to Maxwell’s equations. In particular, the term involving $\partial_tM\cdot H$ in the magnetization equation cancels with the corresponding term in the electromagnetic energy balance. We also derive from \eqref{a1} and \eqref{c1} the following estimate for the magnetization,
	\begin{equation*}
		\|\partial_tM\|_{L^2(0,T;L^{\frac{4}{3}})}\leq\|v\|_{L^2(0,T;L^4)}\|\nabla M\|_{L^\infty(0,T;L^2)}+C\|M\times(\Delta M+H)\|_{L^2(0,T;L^2)}\leq C(T,\mathcal E_0),
	\end{equation*}
	for $0<t<T^m$ with $t\leq T$. Integrating the basic energy law over $[t_1,t_2]\times\mathbb T^2$ gives the following bound for the total energy of the system,
	\begin{equation}\label{c3}
		\begin{split}
			&\int_{\mathbb T^2}
			\left(|v(t_2)|^2+2W(F(t_2))+|\nabla M(t_2)|^2+|E(t_2)|^2+|H(t_2)|^2
			\right)\mathrm{d}x\\
			&\quad+2\int_{t_1}^{t_2}\!\!\int_{\mathbb T^2}\left(\nu|\nabla v|^2+|M\times(\Delta M+H)|^2+|E|^2\right)\mathrm{d}x\mathrm{d}s\\
			\leq&\int_{\mathbb T^2}\left(|v(t_1)|^2+2W(F(t_1))+|\nabla M(t_1)|^2+|E(t_1)|^2+|H(t_1)|^2\right)\mathrm{d}x,
		\end{split}
	\end{equation}
	for all $0\leq t_1\le t_2<T^m$. Estimate \eqref{c3} plays a major role in showing that only finitely many singular times occur. 
	
	We are now in a position to address the strategy introduced at the beginning of this section. We recall that $(v^m,F^m,M^m,E^m,H^m)_{m\in\mathbb N}$ stands for the sequence of approximate solutions whose local existence is given by the following lemma.
	\begin{lemma}\label{lem3.1}
		(\cite{GX2026}, Theorem 1.2) For given initial data $(v_0^m,F_0^m,E_0^m,H_0^m)\in H^1(\mathbb T^2)\times H^1(\mathbb T^2)\times H^1(\mathbb T^2)\times H^1(\mathbb T^2)$, $M_0^m\in H^2(\mathbb T^2)$ satisfying $\nabla\cdot v_0^m=0$ and $|M_0^m|=1$ almost everywhere, there exist a time $t_m>0$ and a unique strong solution
		\begin{equation*}
			(v^m,p^m,F^m,M^m,E^m,H^m)\colon [0,t_m]\times\mathbb T^2
			\longrightarrow
			\mathbb R^2\times\mathbb R\times\mathbb R^{2\times2}
			\times\mathbb S^2\times\mathbb R^3\times\mathbb R^3
		\end{equation*}
		of \eqref{a1} with the prescribed initial data and $\int_{\mathbb T^2}p^m(t,x)\,\mathrm{d}x=0$ for almost every $t$, such that
		\begin{equation*}
			\begin{split}
				(v^m,F^m,M^m)
				&\in C\!\left([0,T^m];H^1(\mathbb T^2)\times H^1(\mathbb T^2)\times H^2(\mathbb T^2)\right)\cap L^2\!\left(0,T^m;H^2(\mathbb T^2)\times H^2(\mathbb T^2)\times H^3(\mathbb T^2)\right),\\
				(E^m,H^m)
				&\in C\!\left([0,T^m];H^1(\mathbb T^2)\times H^1(\mathbb T^2)\right),\\
				p^m&\in L^2(0,T^m;H^1(\mathbb T^2)).
			\end{split}
		\end{equation*}
	\end{lemma}	
	The proof of \cite[Theorem~1.2]{GX2026} with $k=2$ applies to any fixed $\nu>0$ by retaining $\nu$ in the velocity dissipation and choosing the constants in Young's inequality accordingly. For the pressure, $v^m,F^m,\nabla M^m$ belong to $L^\infty(0,t_m;L^4)$ and their spatial gradients to $L^2(0,t_m;L^4)$. By \eqref{a6} and $|M^m|=1$, the convection term, both stress divergences and the magnetic force belong to $L^2(0,t_m;L^2)$. Projecting the momentum equation onto gradients and using the zero mean of $p^m$ gives the stated pressure bound.

	Restarting the local construction gives a maximal interval $[0,T^m)$. The following criterion characterizes a finite maximal existence time.
	
	\begin{lemma}\label{lem3.2}
		Suppose that $(v^m,F^m,M^m,E^m,H^m)$ is a strong solution of \eqref{a1} on its maximal interval of existence $[0,T^m)$. Then, for almost every $t\in(0,T^m)$, we have
		\begin{equation}\label{c4}
			\begin{split}
				&\frac{\mathrm{d}}{\mathrm{d}t}\Bigl(\|\nabla v^m\|_{L^2}^2+\|\nabla F^m\|_{L^2}^2
				+\|\Delta M^m\|_{L^2}^2+\|\nabla E^m\|_{L^2}^2+\|\nabla H^m\|_{L^2}^2
				\Bigr)\\
				&\quad
				+\nu\|\Delta v^m\|_{L^2}^2+\kappa\|\Delta F^m\|_{L^2}^2+\|\nabla\Delta M^m\|_{L^2}^2
				+\|\nabla E^m\|_{L^2}^2\\
				\leq& C\Bigl(1+\|\nabla v^m\|_{L^2}^2+\|\nabla F^m\|_{L^2}^2+\|\Delta M^m\|_{L^2}^2\Bigr)\\
				&\times
				\Bigl(
				1+\|\nabla v^m\|_{L^2}^2+\|\nabla F^m\|_{L^2}^2
				+\|\Delta M^m\|_{L^2}^2
				+\|\nabla E^m\|_{L^2}^2+\|\nabla H^m\|_{L^2}^2
				\Bigr),
			\end{split}
		\end{equation}
		where $C>0$ depends only on the model parameters, the torus and a common upper bound for the initial energies, and is independent of $m$. In particular, if $T^m<\infty$, then
		\begin{equation*}
			\lim_{t\to (T^m)^-}\int_0^t\|\Delta M^m(s)\|_{L^2(\mathbb T^2)}^2\mathrm{d}s
			=+\infty .
		\end{equation*}
	\end{lemma}
	\begin{proof}
		We first test the momentum equation of \eqref{a1} by $-\Delta v^m$. Since $\nabla\cdot v^m=0$ and 
		\begin{equation*}
		\nabla\cdot(\nabla M^m\odot\nabla M^m)=(\nabla M^m)^\top\Delta M^m+\frac{1}{2}\nabla|\nabla M^m|^2,
		\end{equation*}
		 we obtain
		\begin{equation*}
			\begin{split}
				\frac{1}{2}\frac{\mathrm{d}}{\mathrm{d}t}\|\nabla v^m\|_{L^2}^{2}+\nu\|\Delta v^{m}\|_{L^2}^{2}&=\int_{\mathbb{T}^2}(v^m\cdot\nabla)v^m\cdot\Delta v^{m}\mathrm{d}x-\int_{\mathbb{T}^2}((\nabla H^m)^\top M^m)\cdot\Delta v^m\mathrm{d}x\\
				&\quad-\int_{\mathbb{T}^2}\nabla\cdot(W'(F^m)F^{m\top})\cdot\Delta v^{m}\mathrm{d}x+\int_{\mathbb{T}^2}(\Delta v^m\cdot\nabla)M^m\cdot\Delta M^m\mathrm{d}x\\
				&:=I_{1}+I_2+I_3+\int_{\mathbb{T}^2}(\Delta v^m\cdot\nabla)M^m\cdot\Delta M^m\mathrm{d}x.
			\end{split}
		\end{equation*}
		By \eqref{a4} and \eqref{c1}, the $L^2$ norms of $v^m,F^m,\nabla M^m,E^m,H^m$ are uniformly bounded. Spatial derivatives have zero mean, so Poincar\'e's inequality applies to them.
		Thus H\"older's and Young's inequalities give
		\begin{equation*}
			\begin{split}
				|I_{1}|&\leq \|v^m\|_{L^4}\|\nabla v^m\|_{L^4}\|\Delta v^m\|_{L^2}\\
				&\leq \frac{\varepsilon}{2}\|\Delta v^m\|_{L^2}^{2}+C_\varepsilon(1+\|\nabla v^m\|_{L^2})\|\nabla v^m\|_{L^2}\|\Delta v^m\|_{L^2}\\
				&\leq \varepsilon\|\Delta v^m\|_{L^2}^{2}+C_\varepsilon(\|\nabla v^m\|_{L^2}^{2}+\|\nabla v^m\|_{L^2}^{4}),
			\end{split}
		\end{equation*}
		\begin{equation*}
			|I_{2}|\leq \|\nabla H^m\|_{L^2}\|\Delta v^m\|_{L^2}\leq \varepsilon\|\Delta v^m\|_{L^2}^{2}+C_\varepsilon\|\nabla H^m\|_{L^2}^{2},
		\end{equation*}
		\begin{equation*}
			\begin{split}
				|I_{3}|&\leq C\|F^m\|_{L^4}\|\nabla F^m\|_{L^4}\|\Delta v^m\|_{L^2}\\
				&\leq \varepsilon\|\Delta v^m\|_{L^2}^{2}+C_\varepsilon(1+\|\nabla F^m\|_{L^2})\|\nabla F^m\|_{L^2}\|\Delta F^m\|_{L^2}\\
				&\leq \varepsilon(\|\Delta v^m\|_{L^2}^{2}+\|\Delta F^m\|_{L^2}^{2})+C_\varepsilon(\|\nabla F^m\|_{L^2}^{2}+\|\nabla F^m\|_{L^2}^{4}),
			\end{split}
		\end{equation*}
		where we used $W'(0)=0$ and \eqref{a6}. 
        
        Next, multiplying the deformation equation of \eqref{a1} by $-\Delta F^m$ and integrating over $\mathbb T^2$, we obtain
		\begin{equation*}
			\begin{split}
				\frac{1}{2}\frac{\mathrm{d}}{\mathrm{d}t}\|\nabla F^m\|_{L^2}^{2}+\kappa\|\Delta F^{m}\|_{L^2}^{2}&=\int_{\mathbb{T}^2}(v^m\cdot\nabla)F^m:\Delta F^{m}\mathrm{d}x-\int_{\mathbb{T}^2}(\nabla v^m)F^m:\Delta F^{m}\mathrm{d}x\\
				&\leq \varepsilon(\|\Delta v^m\|_{L^2}^{2}+\|\Delta F^m\|_{L^2}^{2})+C_\varepsilon(1+\|\nabla v^m\|_{L^2}^{4}+\|\nabla F^m\|_{L^2}^{4}).
			\end{split}
		\end{equation*}
		We next test the magnetization equation of \eqref{a1} by $\Delta^2 M^m$, equivalently by testing its $x_j$-derivative with $-\partial_j\Delta M^m$ and summing over $j=1,2$. Using $|M^m|=1$, $M^m\cdot\Delta M^m=-|\nabla M^m|^2$ and $(M^m\times\partial_j\Delta M^m)\cdot\partial_j\Delta M^m=0$, we obtain
		\begin{equation*}
			\begin{split}
				&\frac{1}{2}\frac{\mathrm{d}}{\mathrm{d}t}\|\Delta M^m\|_{L^2}^2 + \|\nabla \Delta M^m\|_{L^2}^2\\
                =&-\int_{\mathbb{T}^2}\!(\Delta v^m\!\cdot\!\nabla)M^m\!\cdot\!\Delta M^m\mathrm{d}x -2\!\sum_{j=1}^2 \int_{\mathbb{T}^2}\!(\partial_j v^m\!\cdot\!\nabla) \partial_j M^m\!\cdot\!\Delta M^m\mathrm{d}x\\ 
				-&\int_{\mathbb{T}^2} (v^m\cdot \nabla)\Delta M^m\cdot\Delta M^m \mathrm{d}x
				-2\sum_{j,k=1}^2\int_{\mathbb{T}^2} (\partial_{jk}^2M^m\cdot\partial_kM^m)(M^m\cdot \partial_j\Delta M^m)\mathrm{d}x\\ 
				-& \sum_{j=1}^2\int_{\mathbb{T}^2}|\nabla M^m|^2\partial_j M^m \cdot \partial_j \Delta M^m\mathrm{d}x 
				+ \sum_{j=1}^2 \int_{\mathbb{T}^2} (\partial_j M^m\times (\Delta M^m+H^m))\cdot\partial_j \Delta M^m\mathrm{d}x \\
				+& \sum_{j=1}^2 \int_{\mathbb{T}^2}(M^m\times \partial_j H^m)\cdot\partial_j \Delta M^m\mathrm{d}x 
				+ \sum_{j=1}^2 \int_{\mathbb{T}^2} (M^m \cdot H^m) \partial_j M^m \cdot \partial_j \Delta M^m \mathrm{d}x\\ 
				+&\sum_{j=1}^2 \int_{\mathbb{T}^2} \partial_j (M^m \cdot H^m)(M^m \cdot \partial_j \Delta M^m)\mathrm{d}x-\int_{\mathbb{T}^2} \nabla H^m : \nabla \Delta M^m\mathrm{d}x\\
				:=&-\int_{\mathbb{T}^2} (\Delta v^m \cdot \nabla)M^m \cdot \Delta M^m\mathrm{d}x+\sum_{i=1}^{9}J_{i}.
			\end{split}
		\end{equation*}
		Integration by parts and $\nabla\cdot v^m=0$ give $J_2=0$. Using the periodic interpolation inequalities and $\|\nabla^2M^m\|_{L^2}=\|\Delta M^m\|_{L^2}$, we obtain
		\begin{equation*}
			|J_{1}|\leq C\|\nabla v^m\|_{L^2}\|\nabla^2M^m\|_{L^4}^2\leq\varepsilon\|\nabla\Delta M^m\|_{L^2}^2+C_\varepsilon\|\nabla v^m\|_{L^2}^{2}\|\Delta M^m\|_{L^2}^{2},
		\end{equation*}
		\begin{equation*}
			|J_{3}|\leq C\|\nabla M^m\|_{L^4}\|\nabla^2 M^m\|_{L^4}\|\nabla\Delta M^m\|_{L^2}\leq\varepsilon\|\nabla\Delta M^m\|_{L^2}^2+C_\varepsilon\|\nabla M^m\|_{L^2}^2\|\Delta M^m\|_{L^2}^{4},
		\end{equation*}
		\begin{equation*}
			\begin{split}
				|J_{4}|&\leq \|\nabla M^m\|_{L^6}^3\|\nabla\Delta M^m\|_{L^2}\\
				&\leq C\|\nabla M^m\|_{L^2}\|\Delta M^m\|_{L^2}^2\|\nabla\Delta M^m\|_{L^2}\\
				&\leq \varepsilon\|\nabla\Delta M^m\|_{L^2}^2+C_\varepsilon\|\nabla M^m\|_{L^2}^2\|\Delta M^m\|_{L^2}^4,
			\end{split}
		\end{equation*}
		\begin{equation*}
			\begin{split}
				|J_{5}|&\leq (\|\nabla M^m\|_{L^4}\|\Delta M^m\|_{L^4}+\|H^m\|_{L^4}\|\nabla M^m\|_{L^4}) \|\nabla\Delta M^m\|_{L^2}\\
				&\leq \varepsilon\|\nabla\Delta M^m\|_{L^2}^2+C_\varepsilon(1+\|\nabla H^m\|_{L^2}^2+\|\Delta M^m\|_{L^2}^4),
			\end{split}
		\end{equation*}
		\begin{equation*}
			|J_{6}|+|J_{9}|\leq 2\|\nabla H^m\|_{L^2}\|\nabla\Delta M^m\|_{L^2}\leq\varepsilon\|\nabla\Delta M^m\|_{L^2}^2+C_\varepsilon\|\nabla H^m\|_{L^2}^2,
		\end{equation*}
		\begin{equation*}
			\begin{split}
				|J_{7}|+|J_{8}|&\leq C(\|H^m\|_{L^4}\|\nabla M^m\|_{L^4}+\|\nabla H^m\|_{L^2})\|\nabla\Delta M^m\|_{L^2}\\
				&\leq \varepsilon\|\nabla\Delta M^m\|_{L^2}^2+C_\varepsilon(1+\|\nabla H^m\|_{L^2}^2+\|\Delta M^m\|_{L^2}^2).
			\end{split}
		\end{equation*}
        
		Finally, we mollify both Maxwell equations in space and test them by the negative Laplacians of the mollified fields. The curl terms cancel upon addition. Passing to the limit in the integrated identity, using $E^m,H^m\in C([0,t];H^1)$ and $\partial_tM^m\in L^2(0,t;H^1)$ for $t<T^m$, we obtain
		\begin{equation*}
			\begin{split}
				\frac{1}{2}\frac{\mathrm{d}}{\mathrm{d}t}
				\left(\|\nabla E^m\|_{L^2}^2+\|\nabla H^m\|_{L^2}^2\right)+\|\nabla E^m\|_{L^2}^2
				=-\int_{\mathbb T^2}\nabla\partial_t M^m:\nabla H^m\mathrm{d}x.
			\end{split}
		\end{equation*}
		Substituting the magnetization equation and applying the preceding interpolation inequalities, we obtain
		\begin{equation*}
			\begin{split}
				&-\int_{\mathbb{T}^2}\nabla\partial_tM^{m}:\nabla H^{m}\mathrm{d}x\\
				=&-\int_{\mathbb{T}^2}\nabla\Bigl[
				\Delta M^{m}-(v^m\cdot\nabla)M^m+|\nabla M^m|^2M^m-M^m\times(\Delta M^m+H^m)\\
                &-(M^m\cdot H^m)M^m+H^m
				\Bigr]:\nabla H^m\mathrm{d}x\\
				\leq& C\Bigl[\|\nabla\Delta M^m\|_{L^2}+\|\nabla v^m\|_{L^4}\|\nabla M^m\|_{L^4}
				+\|v^m\|_{L^4}\|\nabla^2M^m\|_{L^4}
				+\|\nabla M^m\|_{L^4}\|\nabla^2M^m\|_{L^4}\\
				& +\|\nabla M^m\|_{L^6}^3
				+\|H^m\|_{L^4}\|\nabla M^m\|_{L^4}+\|\nabla H^m\|_{L^2}
				\Bigr]\|\nabla H^m\|_{L^2}\\
			\leq& \varepsilon\Bigl(\|\Delta v^m\|_{L^2}^2+\|\nabla\Delta M^m\|_{L^2}^2\Bigr)
				+C_\varepsilon\Bigl(1+\|\nabla v^m\|_{L^2}^4+\|\Delta M^m\|_{L^2}^4+\|\nabla H^m\|_{L^2}^2
				\Bigr).
			\end{split}
		\end{equation*}
		Summing the estimates and choosing $\varepsilon>0$ sufficiently small yields \eqref{c4}.
		Suppose that $T^m<\infty$ and $\int_0^{T^m}\|\Delta M^m(s)\|_{L^2}^2\mathrm{d}s<\infty$. By \eqref{c1}--\eqref{c2}, the first factor on the right-hand side of \eqref{c4} belongs to $L^1(0,T^m)$. Gr\"onwall's inequality and integration of \eqref{c4} then give
		\begin{equation*}
			\begin{split}
				v^m,F^m,\nabla M^m&\in L^\infty(0,T^m;H^1)\cap L^2(0,T^m;H^2),\\
				E^m,H^m&\in L^\infty(0,T^m;H^1).
			\end{split}
		\end{equation*}
		Projecting the momentum equation onto divergence-free fields and applying the preceding product estimates to \eqref{a1} give $\partial_tv^m,\partial_tF^m\in L^2(0,T^m;L^2)$ and $\partial_tM^m\in L^2(0,T^m;H^1)$. For any $t<T^m$, the Maxwell energy estimate bounds the difference of two spatial mollifications in $C([0,t];H^1)$ by the corresponding differences of the initial fields in $H^1$ and of the source $-\partial_tM^m$ in $L^1(0,T^m;H^1)$. These differences tend to zero uniformly in $t$, and each mollification extends continuously to $T^m$. Together with the time trace theorem for $v^m,F^m,M^m$, this yields
		\begin{equation*}
			v^m,F^m,E^m,H^m\in C([0,T^m];H^1),\qquad M^m\in C([0,T^m];H^2).
		\end{equation*}
		The traces satisfy $\nabla\cdot v^m(T^m)=0$ and $|M^m(T^m)|=1$. Lemma~\ref{lem3.1} thus extends the solution beyond $T^m$, contradicting maximality.
	\end{proof}
    
We justify the energy tests for the weak solutions in Lemmas~\ref{lem3.3}--\ref{lem3.5}.
	On any interval $[a,b]$ with $(v,F,M)\in\mathcal H(a,b)\times\mathcal K(a,b)\times\mathcal V(a,b)$
	and $E,H\in L^\infty(a,b;L^2)$, two-dimensional interpolation gives $v,F,\nabla M\in L^4$ in space-time.
	Thus $v\otimes v$, $v\otimes F$ and both stresses belong to $L^2$, while $(\nabla v)F\in L^{\frac{4}{3}}$.
	We interpret $(\nabla H)^\top M$ as $\nabla(M\cdot H)-(\nabla M)^\top H$.
	Since $(\nabla M)^\top H\in L^2(a,b;L^{\frac{4}{3}})$, the periodic Helmholtz decomposition,
	elliptic estimates and $W^{1,\frac{4}{3}}\hookrightarrow L^2$ recover the original pressure
	$p\in L^2(a,b;L^2)$ with zero spatial mean.

	We mollify the equations in space before testing, retaining the pressure when the test field is $v\phi^2$. Terms involving $\nabla p$ or $(\nabla H)^\top M$ below are understood by duality after integration by parts.
	For spatial mollifications $F^\eta$, \eqref{a6} and the chain rule give
	\begin{equation*}
	    W'(F^\eta)\to W'(F)\quad\text{in }L^4,\qquad
	    \nabla W'(F^\eta)=W''(F^\eta)\nabla F^\eta\to W''(F)\nabla F\quad\text{in }L^2.
	\end{equation*}
	Indeed, $W''$ is bounded and continuous and $\nabla F^\eta\to\nabla F$ in $L^2$.
	Writing the transport terms in divergence form, the integrability above justifies passage to the limit.
	The magnetic tests and the time derivative of the weighted gradient energy follow from
	$M\in L^2(a,b;H^2)$ and $\partial_tM\in L^2(a,b;L^2)$.
	In the Maxwell equations we add the two identities before passing to the limit. The resulting flux and source terms converge in $L^1$ by strong $L^2$ convergence of the mollifications of $E,H,\partial_tM$.

	The equations give weakly continuous representatives by testing against smooth spatial functions.
	For $v,F$ and the pair $(E,H)$, the time derivatives of the mollified squared $L^2$ norms converge in $L^1(a,b)$ by the preceding tests with $\phi=1$. The norms thus have continuous representatives agreeing with the weak traces, since spatial mollification converges at each fixed time.
	Consequently $v,F,E,H\in C([a,b];L^2)$ and the time trace theorem gives $M\in C([a,b];H^1)$.
	In particular, \eqref{c1}--\eqref{c3} hold on such intervals with initial time $a$ and the corresponding data.	
	
	\begin{lemma}\label{lem3.3}
		Let $\widetilde T>0$, and let $(v,F,M,E,H)$ be a weak solution of \eqref{a1} satisfying 
		$(v,F,M,E,H)\in\mathcal H(0,\widetilde T)\times\mathcal K(0,\widetilde T)
		\times\mathcal V(0,\widetilde T)\times\mathcal X(0,\widetilde T)\times\mathcal X(0,\widetilde T)$. There exists a constant $\varepsilon_1>0$ such that, if
		\begin{equation*}
			\operatorname*{ess\,sup}_{0\le t\le\widetilde T,\;x\in\mathbb T^2}
			\int_{B_R(x)}|\nabla M(t,y)|^2\,\mathrm{d}y<\varepsilon_1,
		\end{equation*}
		for some $R>0$, then
		\begin{equation*}
			\int_0^{\widetilde T}\int_{\mathbb T^2}
			\left(\nu|\nabla v|^2+|\Delta M|^2\right)\mathrm{d}x\mathrm{d}t\leq C\left(1+\widetilde T R^{-2}+\widetilde T\right)\mathcal E_0,
		\end{equation*}
		where $C$ is independent of $R$ and $\widetilde T$.
	\end{lemma}
	\begin{proof}
		Since $|M|=1$ and $M\in L^2(0,\widetilde T;H^2(\mathbb T^2))$, we have
		\begin{equation*}
			M\cdot\Delta M=-|\nabla M|^2
			\qquad\text{a.e. in }[0,\widetilde T]\times\mathbb T^2.
		\end{equation*}
		Thus, by the identity $|M\times\Delta M|^2=|\Delta M|^2-|M\cdot\Delta M|^2$,
		\begin{equation}\label{c5}
			\begin{split}
				|\Delta M|^2
				&=|M\times\Delta M|^2+|\nabla M|^4\\
				&=|M\times(\Delta M+H)-M\times H|^2+|\nabla M|^4\\
				&\le 2|M\times(\Delta M+H)|^2+2|H|^2+|\nabla M|^4.
			\end{split}
		\end{equation}
		Applying Lemma \ref{lem2.1}  to $f=\nabla M$ and using the local smallness assumption, we obtain
		\begin{equation}\label{c6}
			\begin{split}
				&\iint_{[0,\widetilde T]\times\mathbb T^2}|\nabla M|^4\mathrm{d}x\mathrm{d}t\\
				\leq& C_1
				\left(\operatorname*{ess\,sup}_{0\le t\le\widetilde T,\;x\in\mathbb T^2}\int_{B_R(x)}|\nabla M(t,y)|^2\mathrm{d}y
				\right)\iint_{[0,\widetilde T]\times\mathbb T^2}
				\left(|\nabla^2M|^2+R^{-2}|\nabla M|^2\right)\,\mathrm{d}x\,\mathrm{d}t\\
				\leq& C_1\varepsilon_1\iint_{[0,\widetilde T]\times\mathbb T^2}\left(|\Delta M|^2+R^{-2}|\nabla M|^2\right)\mathrm{d}x\mathrm{d}t.
			\end{split}
		\end{equation}
		Choose $\varepsilon_1=(2C_1)^{-1}$. Integrating \eqref{c5} over $[0,\widetilde T]\times\mathbb T^2$, substituting \eqref{c6}, we have
		\begin{align*}
			\iint_{[0,\widetilde T]\times\mathbb T^2}|\Delta M|^2\mathrm{d}x\mathrm{d}t
			\leq&
			4\iint_{[0,\widetilde T]\times\mathbb T^2}|M\times(\Delta M+H)|^2\mathrm{d}x\mathrm{d}t
			+4\iint_{[0,\widetilde T]\times\mathbb T^2}|H|^2\mathrm{d}x\mathrm{d}t\\&+R^{-2}\iint_{[0,\widetilde T]\times\mathbb T^2}|\nabla M|^2\mathrm{d}x\mathrm{d}t.
		\end{align*}
		By the basic energy inequality \eqref{c1}, we deduce that
		\begin{equation*}
			\begin{split}
				\iint_{[0,\widetilde T]\times\mathbb T^2}\left(\nu|\nabla v|^2+|\Delta M|^2\right)\mathrm{d}x\mathrm{d}t
				&\leq (4+2\widetilde T R^{-2})\mathcal E_0
				+4\iint_{[0,\widetilde T]\times\mathbb T^2}|H|^2\,\mathrm{d}x\,\mathrm{d}t\\
				&\le (4+2\widetilde T R^{-2}+8\widetilde T)\mathcal E_0.
			\end{split}
		\end{equation*}
		This proves the lemma.
	\end{proof}
	In order to apply Lemma \ref{lem3.3}, it is necessary to uniformly control the magnetic exchange energy within each ball $B_R(x)$ for some fixed radius $R>0$ over the time interval under consideration. However, the basic energy estimate \eqref{c1} only gives
	\begin{equation*}
		\operatorname*{ess\,sup}_{0<s<\widetilde T}
		\int_{\mathbb T^2}|\nabla M(s,y)|^2\mathrm{d}y\leq 2\mathcal E_0,
	\end{equation*}
	and this estimate alone is still insufficient to rule out the concentration of magnetic exchange energy in small balls. Therefore, we need to examine the evolution of the local energy over time. We first prove the following local energy inequality.
	\begin{lemma}\label{lem3.4}
		Let $\widetilde T>0$, and let $(v,F,M,E,H)$ be a weak solution of system \eqref{a1} on 
		$[0,\widetilde T]\times\mathbb T^2$ with initial data $(v_0,F_0,M_0,E_0,H_0)$, satisfying $(v,F,M,E,H)\in\mathcal H(0,\widetilde T)\times\mathcal K(0,\widetilde T)
		\times\mathcal V(0,\widetilde T)\times\mathcal X(0,\widetilde T)\times\mathcal X(0,\widetilde T)$. Then for any real-valued function $\phi\in C^\infty(\mathbb T^2)$ and any $0\leq t\leq\widetilde T$, we have
		\begin{equation*}
			\begin{split}
				&\int_{\mathbb{T}^2}\bigl(|v(t)|^2+\chi|F(t)|^2+|\nabla M(t)|^2+|E(t)|^2+|H(t)|^2\bigr)\phi^2\mathrm{d}x\\
				&\quad+\int_0^t\int_{\mathbb{T}^2}
				\bigl(\nu|\nabla v|^2+\kappa\chi|\nabla F|^2
				+|\Delta M+|\nabla M|^2M|^2+|E|^2\bigr)\phi^2\mathrm{d}x\mathrm{d}s\\
				\leq&\int_{\mathbb{T}^2}\bigl(|v_0|^2+\chi|F_0|^2+|\nabla M_0|^2+|E_0|^2+|H_0|^2\bigr)\phi^2\mathrm{d}x\\
				&\quad+C\int_0^t\int_{\mathbb{T}^2}
				\bigl(|v|^2+|F|^2+|\nabla M|^2+|p|\bigr)
				|v||\phi||\nabla\phi|\mathrm{d}x\mathrm{d}s\\
				&\quad+C\int_0^t\int_{\mathbb{T}^2}
				\bigl(|v|^2+|F|^2+|\nabla M|^2\bigr)
				\bigl(|\nabla\phi|^2+|\phi||\nabla^2\phi|\bigr)\mathrm{d}x\mathrm{d}s\\
				&\quad+C\int_0^t\int_{\mathbb{T}^2}
				|\nabla v||F||\chi F-W'(F)|\phi^2\mathrm{d}x\mathrm{d}s\\
				&\quad+C\int_0^t\int_{\mathbb{T}^2} (|v|^2+|H|^2)\phi^2\mathrm{d}x\mathrm{d}s
				+C\int_0^t\int_{\mathbb{T}^2}|E||H||\phi||\nabla\phi|\mathrm{d}x\mathrm{d}s.
			\end{split}
		\end{equation*}
	\end{lemma}
	\begin{proof}
		Using the regularization above, we test the momentum equation of \eqref{a1} by $v\phi^2$ and integrate over $\mathbb{T}^2$ to obtain
		\begin{equation*}
			\begin{split}
				&\frac{1}{2}\frac{\mathrm{d}}{\mathrm{d}t}\int_{\mathbb{T}^2}|v|^2\phi^2\mathrm{d}x+\int_{\mathbb{T}^2}(v\cdot\nabla)v\cdot v\phi^2\mathrm{d}x-\nu\int_{\mathbb{T}^2}\Delta v\cdot v\phi^2\mathrm{d}x+\int_{\mathbb{T}^2}\nabla p\cdot v\phi^2\mathrm{d}x\\
{}=&\int_{\mathbb{T}^2}\big(\nabla\cdot(W'(F)F^\top)-\nabla\cdot(\nabla M\odot\nabla M)+(\nabla H)^\top M\big)\cdot v\phi^2\mathrm{d}x.
			\end{split}
		\end{equation*}
		Since
		\begin{equation*}
			\int_{\mathbb{T}^2}(v\cdot\nabla)v\cdot v\phi^2\mathrm{d}x=-\frac{1}{2}\int_{\mathbb{T}^2}|v|^2v\cdot\nabla(\phi^2)\mathrm{d}x\geq-\int_{\mathbb{T}^2}|v|^2|v||\phi||\nabla\phi|\mathrm{d}x,
		\end{equation*}
		\begin{equation*}
			-\nu\int_{\mathbb{T}^2}\Delta v\cdot v\phi^2\mathrm{d}x\geq\nu\int_{\mathbb{T}^2}|\nabla v|^2\phi^2\mathrm{d}x-\nu\int_{\mathbb{T}^2}|v|^2(|\nabla\phi|^2+|\phi||\Delta\phi|)\mathrm{d}x,
		\end{equation*}
		\begin{equation*}
			\left|\int_{\mathbb T^2}\nabla p\cdot v\phi^2\mathrm{d}x\right|
			=2\left|\int_{\mathbb T^2}p\phi\,v\cdot\nabla\phi\mathrm{d}x\right|
			\leq 2\int_{\mathbb T^2}|v||p||\phi||\nabla\phi|\mathrm{d}x,
		\end{equation*}
		\begin{equation*}
			\begin{split}
				\int_{\mathbb{T}^2}(\nabla H)^\top M\cdot v\phi^2\mathrm{d}x&=-\int_{\mathbb{T}^2}H\cdot(v\cdot\nabla)M\phi^2\mathrm{d}x-\int_{\mathbb{T}^2}(M\cdot H)v\cdot\nabla(\phi^2)\mathrm{d}x\\
				&\leq-\int_{\mathbb{T}^2}H\cdot(v\cdot\nabla)M\phi^2\mathrm{d}x+\int_{\mathbb{T}^2}|H|^2\phi^2\mathrm{d}x+\int_{\mathbb{T}^2}|v|^2|\nabla\phi|^2\mathrm{d}x
			\end{split}
		\end{equation*}
		where we use $|M|=1$. Therefore
		\begin{equation*}
			\begin{split}
				&\frac{1}{2}\frac{\mathrm{d}}{\mathrm{d}t}\int_{\mathbb{T}^2}|v|^2\phi^2\mathrm{d}x+\nu\int_{\mathbb{T}^2}|\nabla v|^2\phi^2\mathrm{d}x\\
				\leq& C\int_{\mathbb{T}^2}(|v|^2+|p|)|v||\phi||\nabla\phi|\mathrm{d}x+C\int_{\mathbb{T}^2}|v|^2(|\nabla\phi|^2+|\phi||\nabla^2\phi|)\mathrm{d}x+C\int_{\mathbb{T}^2}|H|^2\phi^2\mathrm{d}x\\
				&+\int_{\mathbb{T}^2}\nabla\cdot(W'(F)F^\top)\cdot v\phi^2\mathrm{d}x-\int_{\mathbb{T}^2}\nabla\cdot(\nabla M\odot\nabla M)\cdot v\phi^2\mathrm{d}x-\int_{\mathbb{T}^2}H\cdot(v\cdot\nabla)M\phi^2\mathrm{d}x.
			\end{split}
		\end{equation*}
		Next, multiplying the equation for $F$ in \eqref{a1} by $\chi F\phi^2$, integrating over $\mathbb{T}^2$, we have that
				\begin{equation*}
			\begin{split}
				\frac{\chi}{2}\frac{\mathrm{d}}{\mathrm{d}t}\int_{\mathbb{T}^2}|F|^2\phi^2\mathrm{d}x+\kappa\chi\int_{\mathbb{T}^2}|\nabla F|^2\phi^2\mathrm{d}x\leq& \chi\int_{\mathbb{T}^2}|F|^2|v||\phi||\nabla\phi|\mathrm{d}x+\kappa\chi\int_{\mathbb{T}^2}|F|^2(|\nabla\phi|^2+|\phi||\Delta\phi|)\mathrm{d}x\\
				&+\chi\int_{\mathbb{T}^2}((\nabla v)F):F\phi^2\mathrm{d}x.
			\end{split}
		\end{equation*}
		Combining the stretching term and the elastic stress on the right-hand side, we obtain
		\begin{equation*}
			\begin{split}
				&\int_{\mathbb{T}^2} \chi((\nabla v)F):F\phi^2\mathrm{d}x
				+\int_{\mathbb{T}^2}\nabla\cdot \big(W'(F)F^{\top}\big)\cdot v\phi^2\mathrm{d}x \\
				=&\int_{\mathbb{T}^2}\partial_j v_i\,F_{jk}\chi F_{ik}\phi^2\mathrm{d}x
				+\int_{\mathbb{T}^2}\partial_j\big(W'(F)_{ik}F_{jk}\big)v_i\phi^2\mathrm{d}x \\
				=&-\int_{\mathbb{T}^2}v_iW'(F)_{ik}F_{jk}2\phi\partial_j\phi\mathrm{d}x
				+\int_{\mathbb{T}^2}((\nabla v)F):\big(\chi F-W'(F)\big)\phi^2\mathrm{d}x \\
				\leq& C\int_{\mathbb{T}^2}|v||F|^2|\phi||\nabla\phi|\mathrm{d}x
				+\int_{\mathbb{T}^2}|\nabla v||F||\chi F-W'(F)|\phi^2\mathrm{d}x.
			\end{split}
		\end{equation*}
		Then, multiplying the LLG equation in \eqref{a1} by $-(\Delta M+|\nabla M|^2M)\phi^2$, and integrating over $\mathbb{T}^2$, we deduce that
		\begin{equation*}
			\begin{split}
				&-\int_{\mathbb{T}^2} \partial_tM\cdot\bigl(\Delta M+|\nabla M|^2M\bigr)\phi^2\mathrm{d}x-\int_{\mathbb{T}^2}(v\cdot\nabla)M\cdot
				\bigl(\Delta M+|\nabla M|^2M\bigr)\phi^2\mathrm{d}x\\
				=&\int_{\mathbb{T}^2}\bigl(M\times(\Delta M+H)+M\times(M\times(\Delta M+H))\bigr)\cdot\bigl(\Delta M+|\nabla M|^2M\bigr)\phi^2\mathrm{d}x.
			\end{split}
		\end{equation*}
		We begin with the first term on the left-hand side. Since $|M|=1$, we have $M\cdot\partial_tM=\frac{1}{2}\partial_t|M|^2=0$. Therefore
		\begin{equation*}
			\begin{split}
				-\int_{\mathbb{T}^2}\partial_tM\cdot\bigl(\Delta M+|\nabla M|^2M\bigr)\phi^2\mathrm{d}x&=-\sum_{j=1}^2\int_{\mathbb{T}^2} \partial_tM\cdot\partial_{jj}M\,\phi^2\mathrm{d}x\\
				&=\frac{1}{2}\frac{\mathrm{d}}{\mathrm{d}t}\int_{\mathbb{T}^2}|\nabla M|^2\phi^2\mathrm{d}x
				+2\sum_{j=1}^2\int_{\mathbb{T}^2}
				(\partial_tM\cdot\partial_jM)\phi\partial_j\phi\mathrm{d}x .
			\end{split}
		\end{equation*}
		Since $|M|=1$, the two cross products in the magnetization equation are orthogonal and have equal length. Hence
		\begin{equation*}
			\begin{split}
				|\partial_tM|
				&\leq |v||\nabla M|+\sqrt{2}|M\times(\Delta M+H)|\\
				&\leq |v||\nabla M|+\sqrt{2}\bigl|\Delta M+|\nabla M|^2M\bigr|+\sqrt{2}|H|.
			\end{split}
		\end{equation*}
		By the Cauchy--Schwarz and Young inequalities,
		\begin{equation*}
			\begin{split}
				&\left|\sum_{j=1}^2\int_{\mathbb{T}^2}
				(\partial_tM\cdot\partial_jM)\phi\partial_j\phi\mathrm{d}x\right|\\
                \leq& \int_{\mathbb{T}^2} |\partial_tM||\nabla M||\phi||\nabla\phi|\mathrm{d}x\\
				\leq& \int_{\mathbb{T}^2}|v||\nabla M|^2|\phi||\nabla\phi|\mathrm{d}x+C\int_{\mathbb{T}^2}
				\bigl|\Delta M+|\nabla M|^2M\bigr||\phi||\nabla M||\nabla\phi|\mathrm{d}x+C\int_{\mathbb{T}^2}|H||\phi||\nabla M||\nabla\phi|\mathrm{d}x\\
				\leq& \int_{\mathbb{T}^2}|v||\nabla M|^2|\phi||\nabla\phi|\mathrm{d}x
				+\frac{1}{8}\int_{\mathbb{T}^2}\bigl|\Delta M+|\nabla M|^2M\bigr|^2\phi^2\mathrm{d}x+C\int_{\mathbb{T}^2}|H|^2\phi^2\mathrm{d}x
				+C\int_{\mathbb{T}^2} |\nabla M|^2|\nabla\phi|^2\mathrm{d}x.
			\end{split}
		\end{equation*}
		For the second term on the left-hand side, we have
		\begin{equation*}
			\begin{split}
				&\int_{\mathbb{T}^2}(v\cdot\nabla)M\cdot\Big(\Delta M+|\nabla M|^2M\Big)\phi^2\mathrm{d}x
				-\int_{\mathbb{T}^2}\nabla\cdot(\nabla M\odot\nabla M)\cdot v\phi^2\mathrm{d}x \\
				=&\int_{\mathbb{T}^2}v_i\partial_i M_k\,\partial_j^2 M_k\phi^2\mathrm{d}x
				-\int_{\mathbb{T}^2}\partial_j\big(\partial_i M_k\partial_j M_k\big)v_i\phi^2\mathrm{d}x \\
				=&\int_{\mathbb{T}^2}\frac{1}{2}|\nabla M|^2v\cdot 2\phi\nabla\phi\mathrm{d}x \\
				\leq &C\int_{\mathbb{T}^2}|\nabla M|^2|v||\phi||\nabla\phi|\mathrm{d}x.
			\end{split}
		\end{equation*}
		Developing the first term on the right-hand side, we deduce that
		\begin{equation*}
			\int_{\mathbb{T}^2}(M\times(\Delta M+H))\cdot\bigl(\Delta M+|\nabla M|^2M\bigr)\phi^2\mathrm{d}x=\int_{\mathbb{T}^2}(M\times H)\cdot\Delta M\phi^{2}\mathrm{d}x,
		\end{equation*}
		while the second term yields
		\begin{equation*}
			\begin{split}
				&\int_{\mathbb{T}^2}\bigl(M\times(M\times(\Delta M+H))\bigr)\cdot
				\bigl(\Delta M+|\nabla M|^2M\bigr)\phi^2\mathrm{d}x\\
				=&-\int_{\mathbb{T}^2}(\Delta M+H)\cdot\bigl(\Delta M+|\nabla M|^2M\bigr)\phi^2\mathrm{d}x\\
				=&-\int_{\mathbb{T}^2}\bigl|\Delta M+|\nabla M|^2M\bigr|^2\phi^2\mathrm{d}x-\int_{\mathbb{T}^2}H\cdot\bigl(\Delta M+|\nabla M|^2M\bigr)\phi^2\mathrm{d}x\\
				\leq& -\int_{\mathbb{T}^2}\bigl|\Delta M+|\nabla M|^2M\bigr|^2\phi^2\mathrm{d}x
				+\frac{1}{8}\int_{\mathbb T^2}\bigl|\Delta M+|\nabla M|^2M\bigr|^2\phi^2\mathrm{d}x
				+C\int_{\mathbb{T}^2}|H|^2\phi^2\mathrm{d}x\\
				=&-\frac{7}{8}\int_{\mathbb{T}^2}\bigl|\Delta M+|\nabla M|^2M\bigr|^2\phi^2\mathrm{d}x+C\int_{\mathbb{T}^2}|H|^2\phi^2\mathrm{d}x .
			\end{split}
		\end{equation*}
		Moreover, multiplying the two Maxwell equations by $E\phi^2$ and $H\phi^2$, respectively, and then adding them together gives
		\begin{equation*}
			\begin{split}
				\frac{1}{2}\frac{\mathrm{d}}{\mathrm{d}t}\int_{\mathbb{T}^2}(|E|^2+|H|^2)\phi^2\mathrm{d}x+\int_{\mathbb{T}^2}|E|^2\phi^2\mathrm{d}x
				=&-\int_{\mathbb{T}^2}\partial_tM\cdot H\phi^2\mathrm{d}x+\int_{\mathbb T^2}(E\times H)\cdot\nabla(\phi^2)\mathrm{d}x\\
				\leq&-\int_{\mathbb{T}^2}\partial_tM\cdot H\phi^2\mathrm{d}x+2\int_{\mathbb{T}^2}|E||H||\phi||\nabla\phi|\mathrm{d}x.
			\end{split}
		\end{equation*}
		Next
		\begin{equation*}
			\begin{split}
				&-\int_{\mathbb T^2} H\cdot (v\cdot\nabla)M\phi^2\mathrm{d}x-\int_{\mathbb T^2} \partial_t M\cdot H\phi^2\mathrm{d}x\\
				=& \int_{\mathbb T^2} H\cdot (M\times(\Delta M+H))\phi^2\mathrm{d}x + \int_{\mathbb T^2} H\cdot (M\times(M\times(\Delta M+H)))\phi^2\mathrm{d}x \\
				=&-\int_{\mathbb T^2} (M\times H)\cdot \Delta M\phi^2\mathrm{d}x-\int_{\mathbb T^2} H\cdot(\Delta M+|\nabla M|^2 M)\phi^2\mathrm{d}x-\int_{\mathbb T^2} |M\times H|^2\phi^2\mathrm{d}x \\
				\leq& -\int_{\mathbb T^2} (M\times H)\cdot \Delta M\phi^2\mathrm{d}x + \int_{\mathbb T^2} |H||\Delta M+|\nabla M|^2 M|\phi^2\mathrm{d}x+\int_{\mathbb T^2} |H|^2\phi^2\mathrm{d}x\\
				\leq&-\int_{\mathbb T^2} (M\times H)\cdot \Delta M\phi^2\mathrm{d}x + C\int_{\mathbb T^2} |H|^2\phi^2\mathrm{d}x + \frac{1}{8}\int_{\mathbb T^2} |\Delta M+|\nabla M|^2 M|^2\phi^2\mathrm{d}x.
			\end{split}
		\end{equation*}
		Finally, integration over $[0,t]$ yields the assertion.
	\end{proof}
	Further, we analyse how the local energy term evolves in time.
	\begin{lemma}\label{lem3.5}
		Let $\widetilde T>0$, and let $(v,F,M,E,H)$ be a weak solution of \eqref{a1} on $[0,\widetilde T]\times\mathbb T^2$ with initial data $(v_0,F_0,E_0,H_0)\in L^2(\mathbb T^2)\times L^2(\mathbb T^2)\times L^2(\mathbb T^2)\times L^2(\mathbb T^2)$, $M_0\in H^1(\mathbb T^2)$. Assume that
		$(v,F,M,E,H)\in\mathcal H(0,\widetilde T)\times\mathcal K(0,\widetilde T)
		\times\mathcal V(0,\widetilde T)\times\mathcal X(0,\widetilde T)\times\mathcal X(0,\widetilde T)$. There exist constants $\varepsilon_1>0$ and $R>0$ satisfying
		\begin{equation*}
			\operatorname*{ess\,sup}_{0<s<\widetilde T,\;x\in\mathbb T^2}
			\int_{B_{2R}(x)}|\nabla M(s,y)|^2\mathrm{d}y<\varepsilon_1,
		\end{equation*}
		then for any $t\in[0,\widetilde T]$ and $x_0\in\mathbb T^2$ we have
		\begin{equation*}
			\begin{split}
				&\int_{B_R(x_0)}\Bigl(|v(t)|^2+\chi|F(t)|^2+|\nabla M(t)|^2
				+|E(t)|^2+|H(t)|^2\Bigr)\mathrm{d}x\\
				\leq&\int_{B_{2R}(x_0)}\Bigl(|v_0|^2+\chi|F_0|^2+|\nabla M_0|^2
				+|E_0|^2+|H_0|^2\Bigr)\mathrm{d}x\\
				&+C_1t\left(1+\frac{1}{R^2}\right)
				+C_2\frac{t^{\frac{1}{3}}}{R^{\frac{2}{3}}}
				\left[1+t\left(1+\frac{1}{R^2}\right)\right]^{\frac{2}{3}}.
			\end{split}
		\end{equation*}
		The constants $C_1$ and $C_1$ depend only on the model parameters, the domain, $\widetilde T$, and $\mathcal E_0$ and $\|F_0\|_{L^2}$.
	\end{lemma}
	\begin{proof}
		Fix \(x_0\in\mathbb T^2\). Take a radially nonincreasing cutoff function $\phi\in C_c^\infty(B_{2R}(x_0))$ satisfying $\phi=1$ on $B_R(x_0)$, $|\nabla\phi|\leq \frac{1}{R}$, $|\nabla^2\phi|\leq \frac{1}{R^2}$. According to Lemma \ref{lem3.4}, inequalities \eqref{c1} and \eqref{c2}, we have
		\begin{equation*}
			\begin{split}
				&\int_{B_R(x_0)}\bigl(|v(t)|^2+\chi|F(t)|^2+|\nabla M(t)|^2+|E(t)|^2+|H(t)|^2\bigr)\mathrm{d}x\\
				&\quad+\int_0^t\int_{\mathbb{T}^2}
				\bigl(\nu|\nabla v|^2+\kappa\chi|\nabla F|^2
				+|\Delta M+|\nabla M|^2M|^2+|E|^2\bigr)\phi^2\mathrm{d}x\mathrm{d}s\\
				\leq&\int_{B_{2R}(x_0)}\bigl(|v_0|^2+\chi|F_0|^2+|\nabla M_0|^2+|E_0|^2+|H_0|^2\bigr)\mathrm{d}x\\
				&+C\int_0^t\int_{\mathbb{T}^2}
				\bigl(|v|^2+|F|^2+|\nabla M|^2+|p|\bigr)
				|v||\phi||\nabla\phi|\mathrm{d}x\mathrm{d}s\\
				&+C\int_0^t\int_{\mathbb{T}^2}
				|\nabla v||F||\chi F-W'(F)|\phi^2\mathrm{d}x\mathrm{d}s+C\int_0^t\int_{\mathbb{T}^2} (|v|^2+|H|^2)\phi^2\mathrm{d}x\mathrm{d}s\\
				&+C\frac{t}{R^2}(\mathcal{E}_{0}+1).
			\end{split}
		\end{equation*}
		Let $\delta>0$ be chosen below. By \eqref{a5}, we have
		\begin{equation*}
			\begin{split}
				\int_0^t\int_{\mathbb T^2}|\nabla v||F||\chi F-W'(F)|\phi^2\mathrm{d}x\mathrm{d}s
				&\leq C\int_0^t\int_{\mathbb T^2}|\nabla v||F|\phi^2\mathrm{d}x\mathrm{d}s\\
				&\leq \delta\int_0^t\int_{\mathbb T^2}|\nabla v|^2\phi^2\mathrm{d}x\mathrm{d}s
				+\frac{C}{\delta}\int_0^t\int_{\mathbb T^2}\chi|F|^2\phi^2\mathrm{d}x\mathrm{d}s.
			\end{split}
		\end{equation*}
		By Young's inequality and Lemma~\ref{lem2.2} with radius $2R$ and weight $\varphi=\phi^2$, we obtain
		\begin{equation*}
			\begin{split}
				&\int_0^t\int_{\mathbb T^2}\bigl(|v|^2+|F|^2+|\nabla M|^2\bigr)
				|v||\phi||\nabla\phi|\mathrm{d}x\mathrm{d}s\\
				\leq&\delta\int_0^t\int_{\mathbb T^2}\bigl(|v|^4+|F|^4+|\nabla M|^4\bigr)\phi^2\mathrm{d}x\mathrm{d}s+\frac{C}{\delta}\int_0^t\int_{\mathbb T^2}|v|^2|\nabla\phi|^2\mathrm{d}x\mathrm{d}s\\
				\leq& C\delta\left(\operatorname*{ess\,sup}_{0<s<\widetilde T,\;x\in\mathbb T^2}\int_{B_{2R}(x)}\bigl(|v(s)|^2+\chi|F(s)|^2+|\nabla M(s)|^2\bigr)\mathrm{d}y
				\right)\\
				&\times\left[\int_0^t\int_{\mathbb T^2}\bigl(|\nabla v|^2+\chi|\nabla F|^2+|\nabla^2M|^2\bigr)\phi^2\mathrm{d}x\mathrm{d}s
				+\frac{1}{R^2}\int_0^t\int_{\mathbb T^2}\bigl(|v|^2+\chi|F|^2+|\nabla M|^2\bigr)\phi^2\mathrm{d}x\mathrm{d}s
				\right]\\
				&+\frac{C}{\delta R^2}t(\mathcal{E}_{0}+1)\\
				\leq& C\delta(1+\mathcal E_0)\int_0^t\int_{\mathbb T^2}\bigl(|\nabla v|^2+\chi|\nabla F|^2\bigr)\phi^2\mathrm{d}x\mathrm{d}s+C\delta(1+\mathcal E_0)
				\int_0^t\int_{\mathbb T^2}|\nabla^2M|^2\phi^2\mathrm{d}x\mathrm{d}s\\
				&+\frac{C\delta t}{R^2}(1+\mathcal E_0)^2+\frac{Ct}{\delta R^2}(1+\mathcal E_0).
			\end{split}
		\end{equation*}
		Here we used \eqref{c1} and \eqref{a4}. For the pressure, we use
		$(\nabla H)^\top M=\nabla(M\cdot H)-(\nabla M)^\top H$.
		Taking the divergence of the momentum equation and using $\nabla\cdot v=0$, we obtain
		\begin{equation*}
		    -\Delta(p-M\cdot H)
		    =\nabla\cdot\nabla\cdot\bigl(v\otimes v+\nabla M\odot\nabla M-W'(F)F^\top\bigr)
		    +\nabla\cdot\bigl((\nabla M)^\top H\bigr).
		\end{equation*}
		With the normalization $\overline p=0$, the original pressure is therefore
		\begin{equation*}
		    \begin{split}
		        p={}&M\cdot H-\overline{M\cdot H}
		        +(-\Delta)^{-1}\nabla\cdot\nabla\cdot
		        \bigl(v\otimes v+\nabla M\odot\nabla M-W'(F)F^\top\bigr)\\
		        &+(-\Delta)^{-1}\nabla\cdot\bigl((\nabla M)^\top H\bigr).
		    \end{split}
		\end{equation*}
		The periodic elliptic estimates, $W^{1,\frac{4}{3}}(\mathbb T^2)\hookrightarrow L^2(\mathbb T^2)$,
		$|W'(F)|\leq C|F|$ and $|M|=1$ imply
		\begin{equation*}
		    \|p\|_{L^2}\leq C\bigl(\|v\|_{L^4}^2+\|F\|_{L^4}^2+\|\nabla M\|_{L^4}^2
		    +\|H\|_{L^2}+\|\nabla M\|_{L^4}\|H\|_{L^2}\bigr).
		\end{equation*}
		Squaring and integrating in time, we obtain by Lemmas~\ref{lem2.1} and~\ref{lem3.3},
		\begin{equation*}
			\begin{split}
				&\int_0^t\int_{\mathbb T^2}|p|^2\mathrm{d}x\mathrm{d}s\\
				\leq& C\int_0^t\int_{\mathbb T^2}\bigl(|v|^4+|F|^4+|\nabla M|^4\bigr)\mathrm{d}x\mathrm{d}s+C\int_0^t\bigl(\|H(s)\|_{L^2}^2+\|H(s)\|_{L^2}^4\bigr)\mathrm{d}s\\
				\leq &C\left(\operatorname*{ess\,sup}_{0<s<\widetilde T,\;x\in\mathbb T^2}
				\int_{B_{2R}(x)}\bigl(|v(s)|^2+|F(s)|^2+|\nabla M(s)|^2\bigr)\mathrm{d}y
				\right)\\
				&\times\left[\int_0^t\int_{\mathbb T^2}\bigl(|\nabla v|^2+|\nabla F|^2+|\nabla^2M|^2\bigr)\mathrm{d}x\mathrm{d}s+\frac{1}{R^2}\int_0^t\int_{\mathbb T^2}\bigl(|v|^2+|F|^2+|\nabla M|^2\bigr)\mathrm{d}x\mathrm{d}s
				\right]+Ct(\mathcal E_0+\mathcal E_0^2)\\
				\leq& C(1+\mathcal E_0)\left[\mathcal L+\left(1+t+\frac{t}{R^2}\right)\mathcal E_0+\frac{t}{R^2}(1+\mathcal E_0)\right]+Ct(\mathcal E_0+\mathcal E_0^2)\\
				\leq& C\bigl(1+\mathcal E_0+\mathcal L\bigr)^2\left[1+t\left(1+\frac{1}{R^2}\right)\right].
			\end{split}
		\end{equation*}
		Here \eqref{c2} gives $\int_0^t\|\nabla F(s)\|_{L^2}^2\mathrm{d}s\leq\mathcal L$. By Lemma \ref{lem2.2}, we deduce that
		\begin{equation*}
			\begin{split}
				&\int_0^t\int_{\mathbb T^2}|p||v||\phi||\nabla\phi|\mathrm{d}x\mathrm{d}s\\
				\leq& \delta\int_0^t\int_{\mathbb T^2}|v|^4\phi^2\mathrm{d}x\mathrm{d}s+\frac{C}{\delta^{\frac{1}{3}}}
				\int_0^t\int_{B_{2R}(x_0)}|p|^{\frac{4}{3}}|\phi|^{\frac{2}{3}}|\nabla\phi|^{\frac{4}{3}}\mathrm{d}x\mathrm{d}s\\
				\leq& C\delta\left(\operatorname*{ess\,sup}_{0<s<t,\;x\in\mathbb T^2}
				\int_{B_{2R}(x)}|v(s,y)|^2\mathrm{d}y\right)
				\left[\int_0^t\int_{\mathbb T^2}|\nabla v|^2\phi^2\mathrm{d}x\mathrm{d}s+\frac{1}{R^2}\int_0^t\int_{\mathbb T^2}|v|^2\phi^2\mathrm{d}x\mathrm{d}s
				\right]\\
				&+\frac{C}{\delta^{\frac{1}{3}}R^{\frac{4}{3}}}
				\bigl(t|B_{2R}(x_0)|\bigr)^{\frac{1}{3}}\left(\int_0^t\int_{B_{2R}(x_0)}|p|^2\mathrm{d}x\mathrm{d}s\right)^{\frac{2}{3}}\\
				\le& C\delta\mathcal E_0\int_0^t\int_{\mathbb T^2}|\nabla v|^2\phi^2\mathrm{d}x\mathrm{d}s+\frac{C\delta t}{R^2}\mathcal E_0^2+\frac{C}{\delta^{\frac{1}{3}}}
				(1+\mathcal E_0+\mathcal L)^{\frac{4}{3}}\frac{t^{\frac{1}{3}}}{R^{\frac{2}{3}}}
				\bigl[1+t(1+R^{-2})\bigr]^{\frac{2}{3}}.
			\end{split}
		\end{equation*}
		Integrating by parts twice, applying Young’s inequality, and using $|M|=1$ and $M\cdot\Delta M=-|\nabla M|^2$, we obtain
		\begin{equation*}
			\begin{split}
				\int_{\mathbb T^2}|\nabla^2M|^2\phi^2\mathrm{d}x
				&\leq 2\int_{\mathbb T^2}|\Delta M|^2\phi^2\mathrm{d}x+C\int_{\mathbb T^2}|\nabla M|^2|\nabla\phi|^2\mathrm{d}x\\
				&=2\int_{\mathbb T^2}\Bigl(\bigl|\Delta M+|\nabla M|^2M\bigr|^2+|\nabla M|^4\Bigr)\phi^2\mathrm{d}x+C\int_{\mathbb T^2}|\nabla M|^2|\nabla\phi|^2\mathrm{d}x.
			\end{split}
		\end{equation*}
		Applying Lemma~\ref{lem2.2} with weight $\phi^2$ and using the smallness assumption on all balls of radius $2R$, we obtain
		\begin{equation*}
			\begin{split}
				\int_0^t\int_{\mathbb T^2}|\nabla^2M|^2\phi^2\mathrm{d}x\mathrm{d}s
				&\leq C\int_0^t\int_{\mathbb T^2}\bigl|\Delta M+|\nabla M|^2M\bigr|^2\phi^2\,\mathrm{d}x\,\mathrm{d}s\\
				&\quad+C\iint_{Q_t}|\nabla M|^4\phi^2\mathrm{d}x\mathrm{d}s
				+C\int_0^t\int_{\mathbb T^2}|\nabla M|^2|\nabla\phi|^2\mathrm{d}x\mathrm{d}s\\
				&\leq C\int_0^t\int_{\mathbb T^2}\bigl|\Delta M+|\nabla M|^2M\bigr|^2\phi^2\mathrm{d}x\mathrm{d}s\\
				&\quad+C\varepsilon_1\int_0^t\int_{\mathbb T^2}|\nabla^2M|^2\phi^2\mathrm{d}x\mathrm{d}s+\frac{C}{R^2}
				\int_0^t\int_{\mathbb T^2}|\nabla M|^2\mathrm{d}x\mathrm{d}s .
			\end{split}
		\end{equation*}
		Decreasing the threshold $\varepsilon_1$ in Lemma~\ref{lem3.3} if necessary so that $C\varepsilon_1\leq\frac{1}{2}$, we conclude that
		\begin{equation*}
			\int_0^t\int_{\mathbb T^2}|\nabla^2M|^2\phi^2\mathrm{d}x\mathrm{d}s
			\leq C\int_0^t\int_{\mathbb T^2}\bigl|\Delta M+|\nabla M|^2M\bigr|^2\phi^2\mathrm{d}x\mathrm{d}s
			+\frac{Ct}{R^2}\mathcal E_0 .
		\end{equation*}
		Finally, we take $\delta=\frac{c}{1+\mathcal E_0}$ with $c>0$ sufficiently small in terms of the fixed parameters and the torus. Substituting the preceding bounds into the local energy inequality and absorbing the weighted dissipation terms gives
		\begin{equation*}
			\begin{split}
				&\int_{B_R(x_0)}\Bigl(|v(t)|^2+\chi|F(t)|^2+|\nabla M(t)|^2+|E(t)|^2+|H(t)|^2\Bigr)\mathrm{d}x\\
				\leq&\int_{B_{2R}(x_0)}\Bigl(|v_0|^2+\chi|F_0|^2+|\nabla M_0|^2
				+|E_0|^2+|H_0|^2\Bigr)\mathrm{d}x\\
				&+C(1+\mathcal E_0)^2\,t\left(1+\frac{1}{R^2}\right)+C(1+\mathcal E_0+\mathcal L)^{\frac{4}{3}}\frac{t^{\frac{1}{3}}}{R^{\frac{2}{3}}}
				\left[1+t\left(1+\frac{1}{R^2}\right)\right]^{\frac{2}{3}}.
			\end{split}
		\end{equation*}
		Defining
		\begin{equation*}
			C_1=C(1+\mathcal E_0)^2,
			\qquad
C_2=C(1+\mathcal E_0)^{\frac{1}{3}}(1+\mathcal E_0+\mathcal L)^{\frac{4}{3}},
		\end{equation*}
		we conclude the proof of Lemma \ref{lem3.5}.
	\end{proof}
	We now apply these estimates to prove Theorem~\ref{thm3.1}.

	\begin{proof}[Proof of Theorem~\ref{thm3.1}]
		Fix $T>0$ and take the approximating sequence introduced at the beginning of this section.

		By Lemma~\ref{lem3.1} and local continuation, each set of regularized initial data generates a strong solution $(v^m,F^m,M^m,E^m,H^m)$ of \eqref{a1} on a maximal interval $[0,T^m)$. If $T^m<\infty$, Lemma~\ref{lem3.2} gives $\lim_{t\to (T^m)^-}\int_0^t\|\Delta M^m(s)\|_{L^2}^2\mathrm{d}s=+\infty$.
		
		On the other hand, Lemma~\ref{lem3.3} bounds this integral as long as the local exchange energy remains sufficiently small on all balls of a fixed radius. We first show that this condition holds on a time interval independent of $m$. Choose $\varepsilon_1>0$ to be a common smallness threshold for Lemmas~\ref{lem3.3} and~\ref{lem3.5}. By Lemma~\ref{lem3.5}, for any $0<R\leq \frac{R_0}{2}$, if $0<t<\min\{T,T^m\}$ and
		\begin{equation*}
			\operatorname*{ess\,sup}_{0<s<t,\;x\in\mathbb T^2}
			\int_{B_{2R}(x)}|\nabla M^m(s,y)|^2\mathrm{d}y<\varepsilon_1,
		\end{equation*}
		then, for any $x_0\in\mathbb T^2$,
		\begin{equation}\label{c7}
			\begin{split}
				&\int_{B_R(x_0)}\Bigl(|v^m(t)|^2+\chi|F^m(t)|^2+|\nabla M^m(t)|^2
				+|E^m(t)|^2+|H^m(t)|^2\Bigr)\mathrm{d}x\\
				\leq&\int_{B_{2R}(x_0)}\Bigl(|v_0^m|^2+\chi|F_0^m|^2+|\nabla M_0^m|^2
				+|E_0^m|^2+|H_0^m|^2\Bigr)\mathrm{d}x\\
				&+C_1t(1+R^{-2})+C_2\frac{t^{\frac{1}{3}}}{R^{\frac{2}{3}}}\bigl[1+t(1+R^{-2})\bigr]^{\frac{2}{3}},
			\end{split}
		\end{equation}
		where $C_1$ and $C_2$ can be chosen independently of $m$, $R$ and $t$ for $t\leq T$, since the initial energies and $\|F_0^m\|_{L^2}$ are uniformly bounded. For almost every $s$, the integral over $B_{2R}(x)$ is continuous in the center $x$ by continuity of translations in $L^1(\mathbb T^2)$. Consequently, the essential supremum in time of the spatial supremum agrees with the joint essential supremum over $(s,x)$.
		
		We now explain how to control the exchange energy on $B_{2R}(x_0)$ by means of \eqref{c7}. For $R>0$ sufficiently small, lift $B_{2R}(x_0)$ to a Euclidean disk and enclose it in a square of side length $4R$. Dividing each side into four equal parts gives sixteen squares of side length $R$. Every point of each small square lies at a distance at most $\frac{R}{\sqrt{2}}<R$ from its center. Projecting the centers back onto $\mathbb T^2$, we obtain points $x_1,\ldots,x_{16}$ such that
		\begin{equation*}
			B_{2R}(x_0)\subset\bigcup_{j=1}^{16}B_R(x_j).
		\end{equation*}
		Since $|\nabla M^m|^2$ is nonnegative, for any $0\leq t<T^m$ we have
		\begin{equation*}
			\begin{split}
				\int_{B_{2R}(x_0)}|\nabla M^m(t,y)|^2\mathrm{d}y
				&\leq\sum_{j=1}^{16}\int_{B_R(x_j)}|\nabla M^m(t,y)|^2\mathrm{d}y\\
				&\leq16\sup_{x\in\mathbb T^2}\int_{B_R(x)}|\nabla M^m(t,y)|^2\mathrm{d}y .
			\end{split}
		\end{equation*}
		The number of balls is independent of $x_0$, $R$ and $m$. Taking the supremum over $x_0\in\mathbb T^2$ therefore gives
		\begin{equation*}
			\sup_{x_0\in\mathbb T^2}\int_{B_{2R}(x_0)}|\nabla M^m(t,y)|^2\mathrm{d}y
			\leq16\sup_{x\in\mathbb T^2}\int_{B_R(x)}|\nabla M^m(t,y)|^2\mathrm{d}y .
		\end{equation*}
		
		The strong convergence of the initial data implies that the quadratic initial energy densities in \eqref{c7} converge in $L^1(\mathbb T^2)$ and are therefore uniformly integrable. Since the area of $B_{2R}(x_0)$ tends to zero uniformly in $x_0$ as $R\to 0^+$, we can choose $0<R\leq \frac{R_0}{2}$ sufficiently small, independently of $m$, such that
		\begin{equation*}
			16\sup_{m\in\mathbb N}\;\sup_{x_0\in\mathbb T^2}
			\int_{B_{2R}(x_0)}\Bigl(|v_0^m|^2+\chi|F_0^m|^2+|\nabla M_0^m|^2
			+|E_0^m|^2+|H_0^m|^2\Bigr)\mathrm{d}y<\frac{\varepsilon_1}{3}.
		\end{equation*}
		With this radius fixed, take
		\begin{equation*}
			\tilde{T}=\min\left\{\frac{T}{2},\,
			\frac{\varepsilon_1R^2}{48C_1(1+R^2)},\,
			\frac{\varepsilon_1^3R^2}{(48C_2)^3[1+T(1+R^{-2})]^2}
			\right\}.
		\end{equation*}
		Then, for any $0\leq t\leq \tilde{T}$,
		\begin{equation*}
			16C_1t(1+R^{-2})\leq\frac{\varepsilon_1}{3},
			\qquad
			16C_2\frac{t^{\frac{1}{3}}}{R^{\frac{2}{3}}}
			\bigl[1+t(1+R^{-2})\bigr]^{\frac{2}{3}}\leq\frac{\varepsilon_1}{3}.
		\end{equation*}
		
		Since $\nabla M^m\in C([0,T^m);L^2(\mathbb T^2))$, the function
		\begin{equation*}
			t\longmapsto\sup_{x\in\mathbb T^2}\int_{B_{2R}(x)}|\nabla M^m(t,y)|^2\mathrm{d}y
		\end{equation*}
		is continuous. Indeed, the absolute difference between its values at two times is bounded by the $L^1(\mathbb T^2)$-norm of the difference of the corresponding densities $|\nabla M^m|^2$. At $t=0$ the supremum is strictly less than $\varepsilon_1$ by the choice of $R$. Suppose, by contradiction, that it first reaches $\varepsilon_1$ at some $\tau\in(0,\min\{\tilde{T},T^m\})$. For any $0<t<\tau$, the smallness condition of Lemma~\ref{lem3.5} holds on $[0,t]$. Combining the covering estimate with \eqref{c7}, we obtain
		\begin{equation*}
			\begin{split}
				&\sup_{x_0\in\mathbb T^2}\int_{B_{2R}(x_0)}|\nabla M^m(t,y)|^2\mathrm{d}y
				\leq16\sup_{x\in\mathbb T^2}\int_{B_R(x)}|\nabla M^m(t,y)|^2\mathrm{d}y\\
				\leq&16\sup_{x\in\mathbb T^2}\int_{B_{2R}(x)}
				\Bigl(|v_0^m|^2+\chi|F_0^m|^2+|\nabla M_0^m|^2+|E_0^m|^2+|H_0^m|^2\Bigr)\mathrm{d}y
				+\frac{2\varepsilon_1}{3}\\
				<&\frac{\varepsilon_1}{3}+\frac{2\varepsilon_1}{3}=\varepsilon_1 .
			\end{split}
		\end{equation*}
		The upper bound in the second line is independent of $t$ and strictly smaller than $\varepsilon_1$. Letting $t\to\tau^-$ contradicts the choice of $\tau$. Hence the same estimate holds throughout the interval, and
		\begin{equation*}
			\operatorname*{ess\,sup}_{0<t<\min\{\tilde{T},T^m\},\;x\in\mathbb T^2}
			\int_{B_{2R}(x)}|\nabla M^m(t,y)|^2\mathrm{d}y<\varepsilon_1
			\qquad\text{for any }m.
		\end{equation*}
		Applying Lemma~\ref{lem3.3} with radius $2R$ on $[0,t]$ and letting $t\to\bigl(\min\{\tilde{T},T^m\}\bigr)^-$, we obtain
		\begin{equation*}
			\sup_{m\in\mathbb N}\int_0^{\min\{\tilde{T},T^m\}}\|\Delta M^m(s)\|_{L^2(\mathbb T^2)}^2\mathrm{d}s
			\leq C(1+TR^{-2}+T)\sup_{m\in\mathbb N}\mathcal E_0^m<\infty ,
		\end{equation*}
		where $\mathcal E_0^m$ is the energy of the regularized initial data. If $T^m\leq \tilde{T}$ for some $m$, this bound contradicts the blow-up criterion of Lemma~\ref{lem3.2} at $T^m$. Therefore $\tilde{T}<T^m$ for any $m$, and all approximate solutions exist on the common interval $[0,\tilde{T}]$.
		
		We now pass to the limit on the common interval $[0,\tilde{T}]$. Estimates \eqref{c1}--\eqref{c2} and Lemma~\ref{lem3.3} give uniform bounds for $v^m,F^m,\nabla M^m$ in $L^\infty(0,\tilde{T};L^2)\cap L^2(0,\tilde{T};H^1)$ and hence in $L^4((0,\tilde{T})\times\mathbb T^2)$. It follows from \eqref{a1} that
		\begin{equation*}
			\begin{split}
				&\|\partial_t v^m\|_{L^2(0,\tilde{T};H^{-1})}
				+\|\partial_t F^m\|_{L^{\frac{4}{3}}(0,\tilde{T};H^{-1})}
				+\|\partial_t M^m\|_{L^2(0,\tilde{T};L^2)}\\
				&\quad+\|\partial_t E^m\|_{L^2(0,\tilde{T};H^{-1})}
				+\|\partial_t H^m\|_{L^2(0,\tilde{T};H^{-1})}\leq C .
			\end{split}
		\end{equation*}
		Here we use $(\nabla H^m)^\top M^m=\nabla(H^m\cdot M^m)-(\nabla M^m)^\top H^m$ in the momentum equation tested against divergence-free functions. By the Aubin--Lions lemma, along a subsequence, $v^m,F^m,M^m,\nabla M^m$ converge strongly to $v,F,M,\nabla M$ in $L^2((0,\tilde{T})\times\mathbb T^2)$, while $E^m,H^m$ converge weakly-$\ast$ to $E,H$ in $L^\infty(0,\tilde{T};L^2)$. These convergences and \eqref{a6} allow passage to the limit in both stresses and in the magnetic force $(\nabla M^m)^\top H^m$.
		The products $v^m\otimes v^m$, $v^m\otimes F^m$ and $(v^m\cdot\nabla)M^m$ converge in $L^1$, and $(\nabla v^m)F^m\to(\nabla v)F$ in distributions by weak $L^2$ convergence of $\nabla v^m$ and strong $L^2$ convergence of $F^m$.
        After a further extraction, $M^m\to M$ almost everywhere, so $|M|=1$. For any space-time $L^2$ test field $\psi$, dominated convergence gives
        \begin{equation*}
            \psi\times M^m\to\psi\times M,\qquad
            (\psi\times M^m)\times M^m\to(\psi\times M)\times M
            \quad\text{in }L^2.
        \end{equation*}
        Since $\Delta M^m+H^m\rightharpoonup\Delta M+H$ in $L^2$, both cross products converge weakly in $L^2$ by the scalar triple product identity. Passing to the limit in the time-integrated equations, we obtain a weak solution with the prescribed initial data satisfying
		\begin{equation*}
			\begin{split}
				(v,F,M)\in{}&C_w\!\left([0,\tilde{T}];L^2(\mathbb T^2)\times L^2(\mathbb T^2)\times H^1(\mathbb T^2)\right)\\
				&{}\cap L^2\!\left(0,\tilde{T};H^1(\mathbb T^2)\times H^1(\mathbb T^2)\times H^2(\mathbb T^2)\right),
			\end{split}
		\end{equation*}
		with $\partial_tM\in L^2(0,\tilde{T};L^2)$, $|M|=1$ almost everywhere, and
		\begin{equation*}
			(E,H)\in C_w\!\left([0,\tilde{T}];L^2(\mathbb T^2)\times L^2(\mathbb T^2)\right).
		\end{equation*}
		The time-derivative bounds also give convergence of the scalar pairings with smooth spatial test functions uniformly in time, after extraction of a subsequence. Thus the convergence at each fixed time is weak in the corresponding energy spaces. Since $\mathcal E_0^m\to\mathcal E_0$ and $W$ is convex, weak lower semicontinuity gives \eqref{c1} for the limiting solution.
		
		We continue the solution on a maximal regular interval. On any compact subinterval $[a,t]$ of a regular interval, the tests justified before Lemma~\ref{lem3.3} give \eqref{c3} and
		\begin{equation*}
		    \|F(t)\|_{L^2}^2+\kappa\int_a^t\|\nabla F(s)\|_{L^2}^2\,\mathrm{d}s
		    \leq\|F(a)\|_{L^2}^2\exp\left(C_\kappa\int_a^t\|\nabla v(s)\|_{L^2}^2\,\mathrm{d}s\right).
		\end{equation*}
		Taking $a$ to be the initial time of the regular interval gives bounds independent of the number of continuations.
		Order compatible extensions by restriction. The union of any chain is an extension on the union of the intervals, since each compact subinterval is covered by one member of the chain. Zorn's lemma thus gives a maximal extension.
		If it is regular up to $T$, the existence proof is complete. Otherwise, denote its first singular time by $T_1\leq T$. We claim that for any $R>0$,
		\begin{equation}\label{c8}
			\limsup_{t\to T_1^-}\;\sup_{x_0\in\mathbb T^2}
			\int_{B_R(x_0)}|\nabla M(t,y)|^2\mathrm{d}y
			\geq\varepsilon_1 .
		\end{equation}
		Indeed, if \eqref{c8} failed for some $R>0$, there would exist $0<t_0<T_1$ such that
		\begin{equation*}
			\operatorname*{ess\,sup}_{t_0<t<T_1,\;x_0\in\mathbb T^2}
			\int_{B_R(x_0)}|\nabla M(t,y)|^2\mathrm{d}y<\varepsilon_1 .
		\end{equation*}
		The same bound holds with radius $\min\{R,R_0\}$. Applying \eqref{c5}--\eqref{c6} from Lemma~\ref{lem3.3} on $[t_0,t]$ and using \eqref{c1}, we would obtain a bound for $\int_{t_0}^t\|\Delta M\|_{L^2}^2\mathrm{d}s$ independent of $t<T_1$. Letting $t\to T_1^-$ and using regularity on $[0,t_0]$, we would deduce that
		\begin{equation*}
			\int_0^{T_1}\|\Delta M(t)\|_{L^2}^2\mathrm{d}t<\infty .
		\end{equation*}
		Two-dimensional interpolation would then give $v,\nabla M\in L^4((0,T_1)\times\mathbb T^2)$. The magnetization equation would yield $\partial_tM\in L^2(0,T_1;L^2)$ and hence $M\in C([0,T_1];H^1)$. The time-derivative estimates above would also hold up to $T_1$. If $T_1<T$, the local construction with the endpoint data would extend the regular interval across $T_1$. If $T_1=T$, the same estimates would give regularity up to $T$. This contradicts singularity at $T_1$ and proves \eqref{c8}.
		
		At $T_1$, the energy bounds and the weak formulations give weak $L^2$ traces for $v,F,E$ and $H+M$. Indeed, their pairings with smooth spatial test functions have integrable time derivatives on $(0,T_1)$. Moreover, \eqref{c1} and the magnetization equation give
		\begin{equation*}
			\begin{split}
				\|\partial_tM\|_{L^2(0,T_1;L^{\frac{4}{3}})}\leq\|v\|_{L^2(0,T_1;L^4)}\|\nabla M\|_{L^\infty(0,T_1;L^2)}+C\|M\times(\Delta M+H)\|_{L^2(0,T_1;L^2)}<\infty .
			\end{split}
		\end{equation*}
		Thus $M(t)$ has a limit in $L^{\frac{4}{3}}$ as $t\to T_1^-$. Together with $M\in L^\infty(0,T_1;H^1)$ and the compact embedding $H^1(\mathbb T^2)\subset\subset L^2(\mathbb T^2)$, this yields
		\begin{equation*}
			M(t)\to M(T_1)\quad\text{strongly in }L^2,
			\qquad
			M(t)\rightharpoonup M(T_1)\quad\text{weakly in }H^1
			\qquad\text{as }t\to T_1^- .
		\end{equation*}
		In particular, $|M(T_1)|=1$ almost everywhere, and the traces of $H+M$ and $M$ determine the weak $L^2$ trace of $H$. Thus the endpoint data satisfy $(v(T_1),F(T_1),E(T_1),H(T_1))\in L^2(\mathbb T^2)\times L^2(\mathbb T^2)\times L^2(\mathbb T^2)\times L^2(\mathbb T^2)$, $M(T_1)\in H^1(\mathbb T^2;\mathbb S^2)$ and $\nabla\cdot v(T_1)=0$.
		
		We claim that the energy at the first singular time satisfies
		\begin{equation}\label{c9}
			\begin{split}
				2\mathcal E_1:=\int_{\mathbb T^2}\Bigl(|v(T_1)|^2+2W(F(T_1))+|\nabla M(T_1)|^2
				+|E(T_1)|^2+|H(T_1)|^2\Bigr)\mathrm{d}x\leq 2\mathcal E_0-\varepsilon_1 .
			\end{split}
		\end{equation}
		Suppose, by contradiction, that \eqref{c9} is false. By \eqref{c1}, the weak convergence of the endpoint traces and the weak lower semicontinuity of the kinetic, elastic and electromagnetic energies, we obtain
		\begin{equation*}
			\begin{split}
				\limsup_{t\to T_1^-}\|\nabla M(t)-\nabla M(T_1)\|_{L^2}^2=\limsup_{t\to T_1^-}\Bigl(\|\nabla M(t)\|_{L^2}^2-\|\nabla M(T_1)\|_{L^2}^2\Bigr)\leq 2(\mathcal E_0-\mathcal E_1)<\varepsilon_1 .
			\end{split}
		\end{equation*}
		Since $\nabla M(T_1)\in L^2(\mathbb T^2)$, its $L^2$ norm on $B_R(x)$ tends to zero uniformly in $x$ as $R\to 0^+$. Thus, for sufficiently small $R>0$, the triangle inequality gives
		\begin{equation*}
			\begin{split}
				\limsup_{t\to T_1^-}\;\sup_{x\in\mathbb T^2}
				\|\nabla M(t)\|_{L^2(B_R(x))}
				\leq \sqrt{2(\mathcal E_0-\mathcal E_1)}
				+\sup_{x\in\mathbb T^2}\|\nabla M(T_1)\|_{L^2(B_R(x))}<\sqrt{\varepsilon_1},
			\end{split}
		\end{equation*}
		which contradicts \eqref{c8}. This proves \eqref{c9}.
		
		If $T_1<T$, we restart the construction with $(v(T_1),F(T_1),M(T_1),E(T_1),H(T_1))$ as initial data. The traces from the two intervals agree in the weak formulation, including the trace of $H+M$ in the last Maxwell equation. Thus the two solutions together give a weak solution across $T_1$. If a second singular time $T_2$ occurs, the same argument gives
		\begin{equation*}
			2\mathcal E_2\leq 2\mathcal E_1-\varepsilon_1\leq 2\mathcal E_0-2\varepsilon_1 .
		\end{equation*}
		Continuing recursively, suppose that infinitely many singular times $T_1<T_2<\cdots\leq T$ occur. Since the threshold $\varepsilon_1$ is independent of the starting time and the initial data, applying \eqref{c9} on each successive interval gives
		\begin{equation*}
			0\leq 2\mathcal E_n\leq 2\mathcal E_0-n\varepsilon_1\qquad\text{for any }n\in\mathbb N .
		\end{equation*}
		For $n>\frac{2\mathcal E_0}{\varepsilon_1}$, the right-hand side is negative, a contradiction. Hence the construction reaches $T$ after at most finitely many singular times. In particular, $N\leq \frac{2\mathcal E_0}{\varepsilon_1}$. On each interval ending at a singular time $T_i$, we retain the dissipation in \eqref{c3}, let $t_2\to T_i^-$ and use weak lower semicontinuity of the endpoint energy and monotone convergence of the dissipation. Summing over the intervals, including the final regular interval if present, gives the global energy bounds. Since \eqref{a4} bounds $\|F(T_i)\|_{L^2}^2$ in terms of $\mathcal E_0$ and the area of the torus, the estimate obtained by testing the deformation equation by $F$ on each interval gives $\nabla F\in L^2(0,T;L^2)$. The deformation and Maxwell equations then yield $\partial_tF\in L^{\frac{4}{3}}(0,T;H^{-1})$ and $\partial_tE,\partial_tH\in L^2(0,T;H^{-1})$, since $\partial_tM\in L^2(0,T;L^{\frac{4}{3}})$ and $L^{\frac{4}{3}}(\mathbb T^2)\hookrightarrow H^{-1}(\mathbb T^2)$.
		
		Finally, fix any singular time $T_i$. By \eqref{c8} applied at $T_i$, there exist $r_j\to 0^+$, $t_j\to T_i^-$ and $x_j\in\mathbb T^2$ such that
		\begin{equation*}
			\int_{B_{r_j}(x_j)}|\nabla M(t_j,y)|^2\mathrm{d}y\geq\frac{\varepsilon_1}{2}.
		\end{equation*}
		By compactness of $\mathbb T^2$, a subsequence of $x_j$ converges to some $y_i\in\mathbb T^2$. For any fixed $R>0$, we have $r_j<\frac{R}{2}$ and $\operatorname{dist}_{\mathbb T^2}(x_j,y_i)<\frac{R}{2}$ for all sufficiently large $j$. Hence $B_{r_j}(x_j)\subset B_R(y_i)$, and consequently
		\begin{equation*}
			\limsup_{t\to T_i^-}\int_{B_R(y_i)}|\nabla M(t,y)|^2\mathrm{d}y
			\geq \frac{\varepsilon_1}{2} \qquad\text{for any }R>0 .
		\end{equation*}
		Taking $\varepsilon_0=\frac{\varepsilon_1}{2}$ proves Theorem~\ref{thm3.1}.
	\end{proof}

	\section{Uniqueness of weak solutions}
	\setcounter{equation}{0}
	\begin{theorem}\label{thm4.1}
		Let $T>0$, and assume that $(v_0,F_0,E_0,H_0)\in L^2(\mathbb T^2)\times L^2(\mathbb T^2)\times L^2(\mathbb T^2)\times L^2(\mathbb T^2)$, $M_0\in H^1(\mathbb T^2)$. Under the assumptions of Theorem \ref{thm3.1}, the weak solution of system \eqref{a1} is unique in the class of Struwe-like weak solutions introduced in Definition \ref{def1.1}.
	\end{theorem}
	Let $(v_1,F_1,M_1,E_1,H_1)$ and $(v_2,F_2,M_2,E_2,H_2)$ be two Struwe-like weak solutions with the same initial data. Denote their difference by
	\begin{equation*}
		(\delta v,\delta F,\delta M,\delta E,\delta H)=(v_1-v_2,F_1-F_2,M_1-M_2,E_1-E_2,H_1-H_2).
	\end{equation*}
	We estimate the zero-mean parts of the velocity and deformation
	differences in $\dot H^{-\frac{1}{2}}$ and the zero-mean part of
	the magnetization difference in $\dot H^{\frac{1}{2}}$, while
	controlling their spatial averages separately. For the electromagnetic
	fields, we estimate $\delta E$ and $\delta H+\delta M$ in $L^2$.
	
	Let $T_1<\cdots<T_N$ list the singular times of either solution in $(0,T)$, with $N=0$ if neither solution has a singular time there. Set $T_0=0$ and $T_{N+1}=T$. For any $i=0,\ldots,N$ and any $T_i<\widetilde T<T_{i+1}$, the regularity of the two solutions gives
	\begin{equation}\label{d1}
		\begin{split}
			\delta v_h,\ \delta F_h&\in L^\infty(T_i,\widetilde T;\dot H^{-\frac{1}{2}}(\mathbb{T}^2))\cap L^2(T_i,\widetilde T;\dot H^{\frac{1}{2}}(\mathbb{T}^2)),\\
			\delta M&\in L^\infty(T_i,\widetilde T;H^{\frac{1}{2}}(\mathbb{T}^2))\cap L^2(T_i,\widetilde T;H^{\frac{3}{2}}(\mathbb{T}^2)),\\
			\delta E,\ \delta H+\delta M&\in L^\infty(T_i,\widetilde T;L^2(\mathbb{T}^2)),
		\end{split}
	\end{equation}
	where the subscript $h$ denotes the zero-mean part and all spatial spaces are taken over $\mathbb T^2$. Our aim is to prove that
	\begin{equation*}
		(\delta v(t),\delta F(t),\delta M(t),\delta E(t),\delta H(t))=(0,0,0,0,0)
		\qquad\text{for any }t\in[0,T].
	\end{equation*}
	We define the difference energy and its associated dissipation by
	\begin{equation}\label{d2}
		\begin{split}
			\delta\mathcal E(t)=&\frac{1}{2}\Bigl(|\overline{\delta v}(t)|^2+|\overline{\delta F}(t)|^2+|\overline{\delta M}(t)|^2
			\Bigr)+\frac{1}{2}\|\delta v_h(t)\|_{\dot H^{-\frac{1}{2}}}^2+\frac{1}{2}\|\delta F_h(t)\|_{\dot H^{-\frac{1}{2}}}^2\\
            &+\frac{1}{2}\|\nabla\delta M(t)\|_{\dot H^{-\frac{1}{2}}}^2+\frac{1}{2}\|\delta E(t)\|_{L^2}^2
			+\frac{1}{2}\|\delta H(t)+\delta M(t)\|_{L^2}^2,\\[2mm]
			\delta\mathcal D(t)
			={}&\nu\|\nabla\delta v(t)\|_{\dot H^{-\frac{1}{2}}}^2+\kappa\|\nabla\delta F(t)\|_{\dot H^{-\frac{1}{2}}}^2+\|\Delta\delta M(t)\|_{\dot H^{-\frac{1}{2}}}^2+\|\delta E(t)\|_{L^2}^2,
		\end{split}
	\end{equation}
	where $\overline{\delta v}(t)$, $\overline{\delta F}(t)$, and $\overline{\delta M}(t)$ denote the spatial averages of the velocity, deformation, and magnetization differences, respectively.
	
	Under the assumptions of Theorem~\ref{thm3.1}, the spatial averages need not vanish. We therefore write
	\begin{equation*}
		\delta v=\overline{\delta v}+\delta v_h,\qquad
		\delta F=\overline{\delta F}+\delta F_h,\qquad
		\delta M=\overline{\delta M}+\delta M_h .
	\end{equation*}
	
	For $j=1,2$, testing the momentum equation against a smooth divergence-free spatial field gives a pairing with integrable time derivative on $(0,T)$. Indeed, the stresses and the convection tensor belong to $L^\infty(0,T;L^1)$, as does $(\nabla M_j)^\top H_j$. By density and the uniform $L^2$ bound, $v_j\in C_w([0,T];L^2)$. The global time-derivative bounds in \eqref{aa} give the same weak continuity for $F_j,E_j,H_j$. Moreover, the last Maxwell equation gives
	\begin{equation*}
		\partial_t M_j=-\nabla\times E_j-\partial_t H_j\in L^2(0,T;H^{-1}).
	\end{equation*}
	Together with $M_j\in L^\infty(0,T;H^1)$, this yields $M_j\in C([0,T];L^2)\cap C_w([0,T];H^1)$. For any $T_i<\widetilde T<T_{i+1}$, these continuity properties and the compact embeddings $L^2\subset\subset H^{-\frac{1}{2}}$ and $H^1\subset\subset H^{\frac{1}{2}}$ give
	\begin{equation*}
		\overline{\delta v},\ \overline{\delta F},\ \overline{\delta M}\in C([T_i,\widetilde T]),\quad\delta v_h,\ \delta F_h\in C([T_i,\widetilde T];\dot H^{-\frac{1}{2}}(\mathbb T^2)),\quad\delta M\in C([T_i,\widetilde T];H^{\frac{1}{2}}(\mathbb T^2)).
	\end{equation*}
	For the electromagnetic fields, the pair $(\delta E,\delta H+\delta M)$ satisfies the linear Maxwell system with source $(-\nabla\times\delta M,0)$. Since $\delta M\in L^\infty(0,T;H^1)$, this source belongs to $L^1(0,T;L^2)$. The periodic Maxwell evolution therefore gives
	\begin{equation*}
		\delta E,\ \delta H+\delta M\in C([0,T];L^2(\mathbb T^2)).
	\end{equation*}
	Let $\Lambda=(-\Delta)^{\frac{1}{2}}$ on zero-mean periodic fields. The time derivatives of the homogeneous Sobolev norms in \eqref{d2} satisfy
	\begin{equation}\label{d3}
		\begin{split}
			\frac{\mathrm{d}}{\mathrm{d}t}\|\delta v_h(t)\|_{\dot H^{-\frac{1}{2}}}^2
			&=2\big\langle\partial_t\delta v_h,\Lambda^{-1}\delta v_h
			\big\rangle_{\dot H^{-1}\times\dot H^1},\\[1mm]
			\frac{\mathrm{d}}{\mathrm{d}t}\|\delta F_h(t)\|_{\dot H^{-\frac{1}{2}}}^2
			&=2\big\langle\partial_t\delta F_h,\Lambda^{-1}\delta F_h
			\big\rangle_{\dot H^{-1}\times\dot H^1},\\[1mm]
			\frac{\mathrm{d}}{\mathrm{d}t}\|\delta M_h(t)\|_{\dot H^{\frac{1}{2}}}^2
			&=2\big\langle\partial_t\delta M,\Lambda\delta M_h
			\big\rangle_{L^2\times L^2},\\[1mm]
			\frac{\mathrm{d}}{\mathrm{d}t}\Bigl(
			\|\delta E(t)\|_{L^2}^2+\|\delta H(t)+\delta M(t)\|_{L^2}^2\Bigr)
			&=-2\|\delta E(t)\|_{L^2}^2-2\big\langle\nabla\times\delta M,\delta E
			\big\rangle_{L^2\times L^2}.
		\end{split}
	\end{equation}
	These identities follow by spatial mollification and hold in $\mathcal D'((T_i,T_{i+1}))$. Their right-hand sides belong to $L^1(T_i,\widetilde T)$ for any $\widetilde T<T_{i+1}$ with $\widetilde T>T_i$.
	
	We now prove the Theorem~\ref{thm4.1}.
	\begin{proof}[Proof of Theorem~\ref{thm4.1}]
		We first consider the difference between the momentum equations of the two solutions, thereby obtaining
		\begin{equation}\label{d4}
			\begin{split}
				&\partial_t\delta v+(v_1\cdot\nabla)\delta v+(\delta v\cdot\nabla)v_2-\nu\Delta\delta v+\nabla\delta p\\
                =&-\nabla\cdot \bigl(
				\nabla M_1\odot\nabla\delta M
				+\nabla\delta M\odot\nabla M_2\bigr)+\nabla\cdot \bigl(\delta W'(F)F_1^\top+W'(F_2)\delta F^\top\bigr)\\
				&+\nabla(M_1\cdot H_1-M_2\cdot H_2)-(\nabla\delta M)^\top H_1
				-(\nabla M_2)^\top\delta H ,
			\end{split}
		\end{equation}
		where $\delta p=p_1-p_2$ and $\delta W'(F)=W'(F_1)-W'(F_2)$. By periodicity and $\nabla\cdot v_1=\nabla\cdot\delta v=0$, we take spatial averages and integrate from $T_i$ to $t$ to obtain
		\begin{equation*}
			\overline{\delta v}(t)=\overline{\delta v}(T_i)-\int_{T_i}^{t}
			\overline{(\nabla\delta M)^\top H_1+(\nabla M_2)^\top\delta H}(s)\,\mathrm{d}s.
		\end{equation*}
		Hence, by the Cauchy–Schwarz inequality in space,
		\begin{equation*}
			|\overline{\delta v}(t)|
			\leq |\overline{\delta v}(T_i)|+C
			\int_{T_i}^{t}\Bigl(\|H_1(s)\|_{L^2}\|\nabla\delta M(s)\|_{L^2}
			+\|\nabla M_2(s)\|_{L^2}\|\delta H(s)\|_{L^2}
			\Bigr)\mathrm{d}s .
		\end{equation*}
		It follows that
		\begin{align}\label{d5}
			\nonumber\frac{1}{2}|\overline{\delta v}(t)|^2 \leq&|\overline{\delta v}(T_i)|^2+C\|H_1\|_{L^2(T_i,t;L^2)}^2
			\int_{T_i}^{t}\|\nabla\delta M(s)\|_{L^2}^2\mathrm{d}s\\
            &+C\|\nabla M_2\|_{L^2(T_i,t;L^2)}^2
			\int_{T_i}^{t}\|\delta H(s)\|_{L^2}^2\mathrm{d}s .
		\end{align}
		By \eqref{aa} and the difference equation \eqref{d4}, the zero-mean part $\delta v_h=\delta v-\overline{\delta v}$ satisfies
		\begin{equation*}
			\delta v_h\in L^\infty(0,T;L^2(\mathbb T^2))
			\cap L^2(0,T;\dot H^1(\mathbb T^2)),
			\qquad
			\partial_t\delta v_h\in L^2(T_i,\widetilde T;\dot H^{-1}(\mathbb T^2))
		\end{equation*}
		for any $T_i<\widetilde T<T_{i+1}$. Indeed, on this interval $v_j,F_j,\nabla M_j\in L^4([T_i,\widetilde T)\times\mathbb T^2)$ and $H_j\in L^\infty(T_i,\widetilde T;L^2)$. Thus the convection and stress tensors belong to space-time $L^2$, while the magnetic force terms $(\nabla\delta M)^\top H_1$ and $(\nabla M_2)^\top\delta H$ belong to $L^2(T_i,\widetilde T;L^{\frac{4}{3}})$. Testing \eqref{d5} against zero-mean, divergence-free $H^1$ fields gives the stated time-derivative bound.
		
		Since $\delta v_h$ has zero spatial average, we have
		\begin{equation*}
			(-\Delta)^{-\frac{1}{2}}\delta v_h(t,x)=\sum_{k\ne0}
			\frac{\widehat{\delta v_h}(t,k)}{|k|}\,e^{ik\cdot x}
			\in L^\infty(0,T;\dot H^1(\mathbb T^2))
			\cap L^2(0,T;\dot H^2(\mathbb T^2)).
		\end{equation*}
		Furthermore,
		\begin{equation*}
			\partial_t\bigl((-\Delta)^{-\frac{1}{2}}\delta v_h\bigr)
			=(-\Delta)^{-\frac{1}{2}}\partial_t\delta v_h
			\in L^2(T_i,\widetilde T;L^2(\mathbb T^2)).
		\end{equation*}
		Fix $T_i<t<T_{i+1}$. By smoothing in space and time, we obtain a sequence of smooth, divergence-free periodic functions $\varphi_n$ on $[T_i,t]\times\mathbb T^2$ such that
		\begin{equation}\label{d6}
			\int_{\mathbb T^2}\varphi_n(s,x)\mathrm{d}x=0
			\qquad\text{for any }s\in[T_i,t],
		\end{equation}
		\begin{equation}\label{d7}
			\varphi_n\longrightarrow(-\Delta)^{-\frac{1}{2}}\delta v_h
			\qquad\text{strongly in }L^2(T_i,t;H^1(\mathbb T^2)),
		\end{equation}
		and
		\begin{equation}\label{d8}
			\partial_t\varphi_n\longrightarrow(-\Delta)^{-\frac{1}{2}}\partial_t\delta v_h
			\qquad\text{strongly in }L^2(T_i,t;L^2(\mathbb T^2)).
		\end{equation}
		Testing \eqref{d4} with $\varphi_n$ in the weak formulation of Definition~\ref{def1.1} using time cutoffs at the endpoints and passing to the limit as $n\to\infty$ by \eqref{d6}–\eqref{d8}, we obtain
		\begin{equation*}
			\begin{split}
				&\int_{T_i}^{t}\big\langle \partial_s\delta v_h,(-\Delta)^{-\frac{1}{2}}\delta v_h
				\big\rangle_{\dot H^{-1},\dot H^1}\,\mathrm{d}s+\nu\int_{T_i}^{t}\|\nabla\delta v\|_{\dot H^{-\frac{1}{2}}}^2\mathrm{d}s\\
				=&\int_{T_i}^{t}\Bigl[
				-\big\langle(v_1\cdot\nabla)\delta v,\delta v_h\big\rangle_{\dot H^{-\frac{1}{2}}}
				-\big\langle(\delta v\cdot\nabla)v_2,\delta v_h\big\rangle_{\dot H^{-\frac{1}{2}}}+\big\langle\nabla M_1\odot\nabla\delta M,\nabla\delta v\big\rangle_{\dot H^{-\frac{1}{2}}}\\
                &+\big\langle\nabla\delta M\odot\nabla M_2,\nabla\delta v\big\rangle_{\dot H^{-\frac{1}{2}}}-\big\langle\delta W'(F)F_1^\top+W'(F_2)\delta F^\top,
				\nabla\delta v\big\rangle_{\dot H^{-\frac{1}{2}}}\\& -\big\langle(\nabla\delta M)^\top H_1,\delta v_h\big\rangle_{\dot H^{-\frac{1}{2}}}
                -\big\langle(\nabla M_2)^\top\delta H,\delta v_h\big\rangle_{\dot H^{-\frac{1}{2}}}
				\Bigr]\mathrm{d}s ,
			\end{split}
		\end{equation*}
		where $\nabla\delta v=\nabla\delta v_h$. Both $\nabla\delta p$ and $\nabla(M_1\cdot H_1-M_2\cdot H_2)$ vanish upon testing, since $\nabla\cdot \varphi_n=0$. Moreover, by \eqref{d6},
		\begin{equation*}
			\int_{T_i}^{t}\int_{\mathbb T^2}
			\partial_s\overline{\delta v}(s)\cdot\varphi_n(s,x)\mathrm{d}x\mathrm{d}s=0
			\qquad\text{for any }n\in\mathbb N,
		\end{equation*}
		because $\partial_s\overline{\delta v}$ is spatially constant and $\varphi_n(s,\cdot)$ has zero mean. We can therefore apply \eqref{d3} to the zero-mean part of $\delta v$, which gives
		\begin{equation*}
			\left\langle\partial_t\delta v_h,\,(-\Delta)^{-\frac{1}{2}}\delta v_h
			\right\rangle_{\dot H^{-1}\times\dot H^{1}}
			=\frac{1}{2}\frac{\mathrm{d}}{\mathrm{d}t}
			\|\delta v_h\|_{\dot H^{-\frac{1}{2}}}^{2}
			\qquad\text{in }\mathcal D'((T_i,T_{i+1})).
		\end{equation*}
		Integrating the preceding identity from $T_i$ to $t$, we obtain, for any $T_i\leq t<T_{i+1}$,
		\begin{equation}\label{d9}
			\begin{split}
				&\frac{1}{2}\|\delta v_h(t)\|_{\dot H^{-\frac{1}{2}}}^2+\nu\int_{T_i}^{t}\|\nabla\delta v\|_{\dot H^{-\frac{1}{2}}}^2\mathrm{d}s\\
				=&\frac{1}{2}\|\delta v_h(T_i)\|_{\dot H^{-\frac{1}{2}}}^2+\int_{T_i}^{t}\Bigl[
				-\big\langle (v_1\cdot\nabla)\delta v,\delta v_h\big\rangle_{\dot H^{-\frac{1}{2}}}
				-\big\langle (\delta v\cdot\nabla)v_2,\delta v_h\big\rangle_{\dot H^{-\frac{1}{2}}}\\
				&+\big\langle \nabla M_1\odot\nabla\delta M,\nabla\delta v\big\rangle_{\dot H^{-\frac{1}{2}}}
				+\big\langle \nabla\delta M\odot\nabla M_2,\nabla\delta v\big\rangle_{\dot H^{-\frac{1}{2}}}\\
				&-\big\langle \delta W'(F)F_1^\top+W'(F_2)\delta F^\top,
				\nabla\delta v\big\rangle_{\dot H^{-\frac{1}{2}}}\\
				&-\big\langle (\nabla\delta M)^\top H_1,\delta v_h\big\rangle_{\dot H^{-\frac{1}{2}}}
				-\big\langle (\nabla M_2)^\top\delta H,\delta v_h\big\rangle_{\dot H^{-\frac{1}{2}}}
				\Bigr]\mathrm{d}s .
			\end{split}
		\end{equation}
		We now estimate each term on the right-hand side of \eqref{d9}. We first decompose the convection term in \eqref{d9}. Since $\nabla\delta v=\nabla\delta v_h$ and $v_1=\overline{v_1}+v_{1,h}$, we have
		\begin{equation*}
			\big\langle (v_1\cdot\nabla)\delta v,\delta v_h\big\rangle_{\dot H^{-\frac{1}{2}}}
			=\big\langle(\overline{v_1}\cdot\nabla)\delta v_h,\delta v_h
			\big\rangle_{\dot H^{-\frac{1}{2}}}+\big\langle(v_{1,h}\cdot\nabla)\delta v_h,\delta v_h
			\big\rangle_{\dot H^{-\frac{1}{2}}} .
		\end{equation*}
		For the first term, the Cauchy–Schwarz and Young inequalities give, 
		\begin{equation*}
			\begin{split}
				\left|\big\langle(\overline{v_1}\cdot\nabla)\delta v_h,\delta v_h
				\big\rangle_{\dot H^{-\frac{1}{2}}}\right|
				&\leq |\overline{v_1}|\|\nabla\delta v_h\|_{\dot H^{-\frac{1}{2}}}\|\delta v_h\|_{\dot H^{-\frac{1}{2}}}\\
				&\leq C\|v_1\|_{L^2}\|\nabla\delta v\|_{\dot H^{-\frac{1}{2}}}\|\delta v_h\|_{\dot H^{-\frac{1}{2}}}\\
				&\leq C_\varepsilon\|v_1\|_{L^2}^2\|\delta v_h\|_{\dot H^{-\frac{1}{2}}}^2+\varepsilon\|\nabla\delta v\|_{\dot H^{-\frac{1}{2}}}^2 .
			\end{split}
		\end{equation*}
		Thus, using Lemma \ref{lem2.4} and the divergence-free condition on $v_{1,h}$, we obtain
		\begin{equation*}
			\begin{split}
				\left|\big\langle (v_{1,h}\cdot\nabla)\delta v_h,\delta v_h
				\big\rangle_{\dot H^{-\frac{1}{2}}}\right|
				&\leq C\|\nabla v_{1,h}\|_{L^2}\|\delta v_h\|_{\dot H^{-\frac{1}{2}}}\|\nabla\delta v_h\|_{\dot H^{-\frac{1}{2}}}\\
				&\leq C_\varepsilon\|\nabla v_1\|_{L^2}^2\|\delta v_h\|_{\dot H^{-\frac{1}{2}}}^2+\varepsilon\|\nabla\delta v_h\|_{\dot H^{-\frac{1}{2}}}^2 ,
			\end{split}
		\end{equation*}
		where $\varepsilon>0$ is sufficiently small. Next, we estimate the second term on the right-hand side of \eqref{d9} by first splitting it as
		\begin{equation*}
			\big\langle(\delta v\cdot\nabla)v_2,\delta v_h\big\rangle_{\dot H^{-\frac{1}{2}}}=\big\langle(\overline{\delta v}\cdot\nabla)v_2,\delta v_h
			\big\rangle_{\dot H^{-\frac{1}{2}}}
			+\big\langle(\delta v_h\cdot\nabla)v_2,\delta v_h
			\big\rangle_{\dot H^{-\frac{1}{2}}} .
		\end{equation*}
		For the first term, the Cauchy–Schwarz inequality and interpolation give
		\begin{equation*}
			\begin{split}
				\left|\big\langle(\overline{\delta v}\cdot\nabla)v_2,\delta v_h
				\big\rangle_{\dot H^{-\frac{1}{2}}}
				\right|&\leq |\overline{\delta v}|\|\nabla v_2\|_{\dot H^{-\frac{1}{2}}}
				\|\delta v_h\|_{\dot H^{-\frac{1}{2}}}\\
				&\leq C\|v_2\|_{L^2}^{\frac{1}{2}}\|\nabla v_2\|_{L^2}^{\frac{1}{2}}
				\left(|\overline{\delta v}|^2+\|\delta v_h\|_{\dot H^{-\frac{1}{2}}}^2\right).
			\end{split}
		\end{equation*}
		For the second term, using $\nabla\cdot \delta v_h=0$, we have
		\begin{equation*}
			\begin{split}
				\left|\big\langle(\delta v_h\cdot\nabla)v_2,\delta v_h
				\big\rangle_{\dot H^{-\frac{1}{2}}}
				\right|
				&=\left|\big\langle(\delta v_h\cdot\nabla)v_{2,h},\delta v_h\big\rangle_{\dot H^{-\frac{1}{2}}}
				\right|\\
				&=\left|\big\langle v_{2,h}\otimes\delta v_h,\nabla\delta v\big\rangle_{\dot H^{-\frac{1}{2}}}\right|\\
				&\leq \|v_{2,h}\otimes\delta v_h\|_{\dot H^{-\frac{1}{2}}}
				\|\nabla\delta v\|_{\dot H^{-\frac{1}{2}}}\\
				&\leq C\|\delta v_h\|_{\dot H^{-\frac{1}{4}}}\|v_{2,h}\|_{\dot H^{\frac{3}{4}}}
				\|\nabla\delta v\|_{\dot H^{-\frac{1}{2}}}\\
				&\leq C\|\delta v_h\|_{\dot H^{-\frac{1}{2}}}^{\frac{3}{4}}\|v_2\|_{L^2}^{\frac{1}{4}}
				\|\nabla v_2\|_{L^2}^{\frac{3}{4}}\|\nabla\delta v\|_{\dot H^{-\frac{1}{2}}}^{\frac{5}{4}}\\
				&\leq C_\varepsilon\|v_2\|_{L^2}^{\frac{2}{3}}\|\nabla v_2\|_{L^2}^{2}\|\delta v_h\|_{\dot H^{-\frac{1}{2}}}^{2}+\varepsilon\|\nabla\delta v\|_{\dot H^{-\frac{1}{2}}}^{2}.
			\end{split}
		\end{equation*}
		We now consider the magnetic stress term in \eqref{d9}, followed by interpolation and Young’s inequality, we obtain
		\begin{equation*}
			\begin{split}
				&\left|\big\langle\nabla M_1\odot\nabla\delta M+\nabla\delta M\odot\nabla M_2,\,
				\nabla\delta v\big\rangle_{\dot H^{-\frac{1}{2}}}
				\right|\\
				\leq&\|\nabla M_1\odot\nabla\delta M+\nabla\delta M\odot\nabla M_2\|_{\dot H^{-\frac{1}{2}}}\|\nabla\delta v\|_{\dot H^{-\frac{1}{2}}}\\
			\leq& C\|\nabla\delta M\|_{\dot H^{-\frac{1}{4}}}\|\nabla(M_1,M_2)\|_{\dot H^{\frac{3}{4}}}\|\nabla\delta v\|_{\dot H^{-\frac{1}{2}}}\\
			\leq &C\|\nabla\delta M\|_{\dot H^{-\frac{1}{2}}}^{\frac{3}{4}}
				\|\nabla(M_1,M_2)\|_{L^2}^{\frac{1}{4}}\|\Delta(M_1,M_2)\|_{L^2}^{\frac{3}{4}}
				\|\nabla\delta v\|_{\dot H^{-\frac{1}{2}}}\|\Delta\delta M\|_{\dot H^{-\frac{1}{2}}}^{\frac{1}{4}}\\
				\leq& C_\varepsilon\|\nabla(M_1,M_2)\|_{L^2}^{\frac{2}{3}}
				\|\Delta(M_1,M_2)\|_{L^2}^{2}\|\nabla\delta M\|_{\dot H^{-\frac{1}{2}}}^{2}
				+\varepsilon\|\nabla\delta v\|_{\dot H^{-\frac{1}{2}}}^{2}+\varepsilon\|\Delta\delta M\|_{\dot H^{-\frac{1}{2}}}^{2}.
			\end{split}
		\end{equation*}
		Here we use the notation
		\begin{equation*}
			\begin{split}
				\|\nabla(M_1,M_2)\|_{\dot H^{\frac{3}{4}}}
				&=\|\nabla M_1\|_{\dot H^{\frac{3}{4}}}+\|\nabla M_2\|_{\dot H^{\frac{3}{4}}},\\
				\|\nabla(M_1,M_2)\|_{L^2}
				&=\|\nabla M_1\|_{L^2}+\|\nabla M_2\|_{L^2},\\
				\|\Delta(M_1,M_2)\|_{L^2}
				&=\|\Delta M_1\|_{L^2}+\|\Delta M_2\|_{L^2}.
			\end{split}
		\end{equation*}
		We next estimate the elastic stress. By \eqref{a5} and $W'(0)=0$,
		\begin{equation*}
			\bigl|\delta W'(F)F_1^\top+W'(F_2)\delta F^\top\bigr|
			\leq C\bigl(|F_1|+|F_2|\bigr)|\delta F|.
		\end{equation*}
		To control $\delta F$ by the difference energy in \eqref{d2}, we retain its spatial average and interpolate its zero-mean part. This gives
		\begin{equation*}
			\|\delta F\|_{L^2}^2=|\overline{\delta F}|^2+\|\delta F_h\|_{L^2}^2\leq C\left(|\overline{\delta F}|^2+\|\delta F_h\|_{\dot H^{-\frac{1}{2}}}
			\|\nabla\delta F\|_{\dot H^{-\frac{1}{2}}}
			\right).
		\end{equation*}
		Using the dual of the two-dimensional embedding $\dot H^{\frac{1}{2}}\hookrightarrow L^4$ on zero-mean fields, followed by H$\rm\ddot{o}$lder’s and Young’s inequalities, we obtain
		\begin{equation*}
			\begin{split}
				&\left|\big\langle\delta W'(F)F_1^\top+W'(F_2)\delta F^\top,\,
				\nabla\delta v\big\rangle_{\dot H^{-\frac{1}{2}}}
				\right|\\
				\leq &C\|\delta W'(F)F_1^\top+W'(F_2)\delta F^\top\|_{L^{\frac{4}{3}}}
				\|\nabla\delta v\|_{\dot H^{-\frac{1}{2}}}\\
				\leq& C\|(F_1,F_2)\|_{L^4}\|\delta F\|_{L^2}
				\|\nabla\delta v\|_{\dot H^{-\frac{1}{2}}}\\
				\leq&\varepsilon\|\nabla\delta v\|_{\dot H^{-\frac{1}{2}}}^2
				+C_\varepsilon\|(F_1,F_2)\|_{L^4}^2\|\delta F\|_{L^2}^2\\
				\leq&\varepsilon\|\nabla\delta v\|_{\dot H^{-\frac{1}{2}}}^2
				+C_\varepsilon\|(F_1,F_2)\|_{L^4}^2
				\left(|\overline{\delta F}|^2+\|\delta F_h\|_{\dot H^{-\frac{1}{2}}}\|\nabla\delta F\|_{\dot H^{-\frac{1}{2}}}
				\right)\\
				\leq&\varepsilon\|\nabla\delta v\|_{\dot H^{-\frac{1}{2}}}^2+\varepsilon\|\nabla\delta F\|_{\dot H^{-\frac{1}{2}}}^2+C_\varepsilon\|(F_1,F_2)\|_{L^4}^2|\overline{\delta F}|^2
				+C_\varepsilon\|(F_1,F_2)\|_{L^4}^4\|\delta F_h\|_{\dot H^{-\frac{1}{2}}}^2\\
				\leq&\varepsilon\|\nabla\delta v\|_{\dot H^{-\frac{1}{2}}}^2
				+\varepsilon\|\nabla\delta F\|_{\dot H^{-\frac{1}{2}}}^2
				+C_\varepsilon\left(\|(F_1,F_2)\|_{L^4}^2+\|(F_1,F_2)\|_{L^4}^4
				\right)\delta\mathcal E(t),
			\end{split}
		\end{equation*}
		where $\|(F_1,F_2)\|_{L^4}=\|F_1\|_{L^4}+\|F_2\|_{L^4}$. Finally, we estimate the two magnetic force terms in \eqref{d9}. By \eqref{d2} and the Poincar\'e inequality for $\delta M_h$, we have
		\begin{equation*}
			\|\delta H\|_{L^2}\leq \|\delta H+\delta M\|_{L^2}+\|\delta M\|_{L^2}
			\leq C\,\delta\mathcal E(t)^{\frac{1}{2}}.
		\end{equation*}
		Using H\"older’s inequality and the embedding $\dot H^{\frac{1}{2}}(\mathbb T^2)\hookrightarrow L^4(\mathbb T^2)$ for zero-mean fields, we obtain
		\begin{equation*}
			\begin{split}
				\left|\big\langle(\nabla\delta M)^\top H_1,\delta v_h\big\rangle_{\dot H^{-\frac{1}{2}}}\right|&\leq C\|(\nabla\delta M)^\top H_1\|_{L^{\frac{4}{3}}}
				\|\delta v_h\|_{\dot H^{-\frac{1}{2}}}\\
				&\leq C\|H_1\|_{L^2}\|\nabla\delta M\|_{L^4}
				\|\delta v_h\|_{\dot H^{-\frac{1}{2}}}\\
				&\leq C\|H_1\|_{L^2}\|\Delta\delta M\|_{\dot H^{-\frac{1}{2}}}
				\|\delta v_h\|_{\dot H^{-\frac{1}{2}}}\\
				&\leq \varepsilon\|\Delta\delta M\|_{\dot H^{-\frac{1}{2}}}^2
				+C_\varepsilon\|H_1\|_{L^2}^2\,\delta\mathcal E(t),
			\end{split}
		\end{equation*}
		while
		\begin{equation*}
			\begin{split}
				\left|\big\langle(\nabla M_2)^\top\delta H,\delta v_h
				\big\rangle_{\dot H^{-\frac{1}{2}}}
				\right|&\leq C\|(\nabla M_2)^\top\delta H\|_{L^{\frac{4}{3}}}
				\|\delta v_h\|_{\dot H^{-\frac{1}{2}}}\\
				&\leq C\|\nabla M_2\|_{L^4}\|\delta H\|_{L^2}
				\|\delta v_h\|_{\dot H^{-\frac{1}{2}}}\\
				&\leq C\|\nabla M_2\|_{L^4}\,\delta\mathcal E(t).
			\end{split}
		\end{equation*}
		For the spatial mean, taking the scalar product of the mean equation used in \eqref{d5} with $\overline{\delta v}$ gives
		\begin{equation*}
			\begin{split}
				\frac{1}{2}\frac{\mathrm{d}}{\mathrm{d}t}|\overline{\delta v}|^2
				&=-\overline{\delta v}\cdot
				\overline{(\nabla\delta M)^\top H_1+(\nabla M_2)^\top\delta H}\\
				&\leq C|\overline{\delta v}|\left(\|H_1\|_{L^2}\|\nabla\delta M\|_{L^2}
				+\|\nabla M_2\|_{L^2}\|\delta H\|_{L^2}\right)\\
				&\leq \varepsilon\|\Delta\delta M\|_{\dot H^{-\frac{1}{2}}}^2+C_\varepsilon\left(\|H_1\|_{L^2}^2+\|\nabla M_2\|_{L^2}\right)
				\delta\mathcal E(t).
			\end{split}
		\end{equation*}
		Combining this estimate with \eqref{d9} and the preceding estimates for the convection and stress terms, we obtain a constant $C_1>0$ independent of $\varepsilon$ and a nonnegative function $g_1\in L^1(T_i,\widetilde T)$, for any $T_i<\widetilde T<T_{i+1}$, such that
		\begin{equation}\label{d10}
			\begin{split}
				&\frac{1}{2}|\overline{\delta v}(t)|^2
				+\frac{1}{2}\|\delta v_h(t)\|_{\dot H^{-\frac{1}{2}}}^2
				+\nu\int_{T_i}^{t}\|\nabla\delta v(s)\|_{\dot H^{-\frac{1}{2}}}^2\mathrm{d}s\\
				\leq&
				\frac{1}{2}|\overline{\delta v}(T_i)|^2
				+\frac{1}{2}\|\delta v_h(T_i)\|_{\dot H^{-\frac{1}{2}}}^2
				+\int_{T_i}^{t}g_1(s)\,\delta\mathcal E(s)\mathrm{d}s
				+C_1\varepsilon\int_{T_i}^{t}\delta\mathcal D(s)\mathrm{d}s
			\end{split}
		\end{equation}
		for any $t\in[T_i,\widetilde T]$. By the periodic Ladyzhenskaya inequality and the uniform $L^2$ bounds for $v_j,F_j,\nabla M_j,H_j$, we can take
		\begin{equation*}
			g_1(t)=C_\varepsilon\left[1+\sum_{j=1}^2\bigl(\|\nabla v_j(t)\|_{L^2}^2+\|\nabla F_j(t)\|_{L^2}^2+\|\Delta M_j(t)\|_{L^2}^2\bigr)\right]\in L^1(T_i,\widetilde T).
		\end{equation*}
		
		We next consider the deformation difference $\delta F=F_1-F_2$. Subtracting the two deformation equations gives
		\begin{equation*}
			\partial_t\delta F+(\delta v\cdot\nabla)F_1+(v_2\cdot\nabla)\delta F-(\nabla\delta v)F_1-(\nabla v_2)\delta F=\kappa\Delta\delta F .
		\end{equation*}
		Integrating over $\mathbb T^2$ and using $\nabla\cdot \delta v=\nabla\cdot v_2=0$, we obtain $\partial_t\overline{\delta F}
		=\overline{(\nabla\delta v)F_1+(\nabla v_2)\delta F}$. We retain this spatial mean in the difference energy \eqref{d2}. Since $\partial_t\delta F_h\in L^{\frac{4}{3}}(T_i,t;\dot H^{-1})$ and the Fourier truncations of $(-\Delta)^{-\frac{1}{2}}\delta F_h$ converge strongly in $L^4(T_i,t;\dot H^1)$, we can test the difference equation with $(-\Delta)^{-\frac{1}{2}}\delta F_h$. Using \eqref{d3} as in \eqref{d9}, we obtain
		\begin{equation}\label{d11}
			\begin{split}
				&\frac{1}{2}\|\delta F_h(t)\|_{\dot H^{-\frac{1}{2}}}^2+\kappa\int_{T_i}^{t}\|\nabla\delta F(s)\|_{\dot H^{-\frac{1}{2}}}^2\mathrm{d}s\\
				={}&\frac{1}{2}\|\delta F_h(T_i)\|_{\dot H^{-\frac{1}{2}}}^2+\int_{T_i}^{t}\Bigl[
				-\big\langle(\delta v\cdot\nabla)F_1,\delta F_h\big\rangle_{\dot H^{-\frac{1}{2}}}
				-\big\langle(v_2\cdot\nabla)\delta F,\delta F_h\big\rangle_{\dot H^{-\frac{1}{2}}}\\
				&+\big\langle(\nabla\delta v)F_1,\delta F_h\big\rangle_{\dot H^{-\frac{1}{2}}}
				+\big\langle(\nabla v_2)\delta F,\delta F_h\big\rangle_{\dot H^{-\frac{1}{2}}}
				\Bigr]\mathrm{d}s .
			\end{split}
		\end{equation}
		We first split the first term on the right-hand side of \eqref{d11} as
		\begin{equation*}
			\big\langle(\delta v\cdot\nabla)F_1,\delta F_h\big\rangle_{\dot H^{-\frac{1}{2}}}
			=\big\langle(\overline{\delta v}\cdot\nabla)F_1,\delta F_h
			\big\rangle_{\dot H^{-\frac{1}{2}}}+\big\langle(\delta v_h\cdot\nabla)F_1,\delta F_h
			\big\rangle_{\dot H^{-\frac{1}{2}}} .
		\end{equation*}
		For the spatial mean term, the Cauchy–Schwarz inequality and interpolation yield
		\begin{equation*}
			\begin{split}
				\left|\big\langle(\overline{\delta v}\cdot\nabla)F_1,\delta F_h
				\big\rangle_{\dot H^{-\frac{1}{2}}}\right|
				&\leq |\overline{\delta v}|\,\|\nabla F_1\|_{\dot H^{-\frac{1}{2}}}\,\|\delta F_h\|_{\dot H^{-\frac{1}{2}}}\\
				&\leq C|\overline{\delta v}|\,\|F_1\|_{L^2}^{\frac{1}{2}}\|\nabla F_1\|_{L^2}^{\frac{1}{2}}
				\|\delta F_h\|_{\dot H^{-\frac{1}{2}}}\\
				&\leq C\|F_1\|_{L^2}^{\frac{1}{2}}\|\nabla F_1\|_{L^2}^{\frac{1}{2}}
				\left(|\overline{\delta v}|^2+\|\delta F_h\|_{\dot H^{-\frac{1}{2}}}^2\right).
			\end{split}
		\end{equation*}
		For the zero-mean term, we use $\nabla F_1=\nabla F_{1,h}$ and $\nabla\cdot \delta v_h=0$. Integrating by parts, we obtain
		\begin{equation*}
			\begin{split}
				\left|\big\langle(\delta v_h\cdot\nabla)F_1,\delta F_h
				\big\rangle_{\dot H^{-\frac{1}{2}}}\right|&=\left|\sum_{j=1}^{2}
				\big\langle(\delta v_h)_j F_{1,h},\partial_j\delta F
				\big\rangle_{\dot H^{-\frac{1}{2}}}\right|\\
				&\leq\|\delta v_h\otimes F_{1,h}\|_{\dot H^{-\frac{1}{2}}}\|\nabla\delta F\|_{\dot H^{-\frac{1}{2}}}\\
				&\leq C\|\delta v_h\|_{\dot H^{-\frac{1}{4}}}\|F_{1,h}\|_{\dot H^{\frac{3}{4}}}
				\|\nabla\delta F\|_{\dot H^{-\frac{1}{2}}}\\
				&\leq C\|\delta v_h\|_{\dot H^{-\frac{1}{2}}}^{\frac{3}{4}}\|F_1\|_{L^2}^{\frac{1}{4}}\|\nabla F_1\|_{L^2}^{\frac{3}{4}}
				\|\nabla\delta F\|_{\dot H^{-\frac{1}{2}}}\|\nabla\delta v\|_{\dot H^{-\frac{1}{2}}}^{\frac{1}{4}}\\
				&\leq C_\varepsilon\|F_1\|_{L^2}^{\frac{2}{3}}\|\nabla F_1\|_{L^2}^{2}
				\|\delta v_h\|_{\dot H^{-\frac{1}{2}}}^{2}
				+\varepsilon\|\nabla\delta F\|_{\dot H^{-\frac{1}{2}}}^{2}
				+\varepsilon\|\nabla\delta v\|_{\dot H^{-\frac{1}{2}}}^{2}.
			\end{split}
		\end{equation*}
		We split the second term on the right-hand side of \eqref{d11} as
		\begin{equation*}
			\big\langle(v_2\cdot\nabla)\delta F,\delta F_h\big\rangle_{\dot H^{-\frac{1}{2}}}
			=\big\langle(\overline{v_2}\cdot\nabla)\delta F_h,\delta F_h
			\big\rangle_{\dot H^{-\frac{1}{2}}}+\big\langle(v_{2,h}\cdot\nabla)\delta F_h,\delta F_h
			\big\rangle_{\dot H^{-\frac{1}{2}}}.
		\end{equation*}
		The first term vanishes by periodicity since $\Lambda=(-\Delta)^{\frac{1}{2}}$ commutes with $\overline{v_2}\cdot\nabla$.
        
		For the second term, using $\nabla\cdot v_{2,h}=0$ and applying the product estimate of Lemma \ref{lem2.3}, we obtain
		\begin{equation*}
			\begin{split}
				\left|\big\langle(v_{2,h}\cdot\nabla)\delta F_h,\delta F_h
				\big\rangle_{\dot H^{-\frac{1}{2}}}\right|&\leq
				\|v_{2,h}\otimes\delta F_h\|_{\dot H^{-\frac{1}{2}}}\|\nabla\delta F\|_{\dot H^{-\frac{1}{2}}}\\
				&\leq C\|\delta F_h\|_{\dot H^{-\frac{1}{4}}}\|v_{2,h}\|_{\dot H^{\frac{3}{4}}}\|\nabla\delta F\|_{\dot H^{-\frac{1}{2}}}\\
				&\leq C\|\delta F_h\|_{\dot H^{-\frac{1}{2}}}^{\frac{3}{4}}\|v_2\|_{L^2}^{\frac{1}{4}}\|\nabla v_2\|_{L^2}^{\frac{3}{4}}\|\nabla\delta F\|_{\dot H^{-\frac{1}{2}}}^{\frac{5}{4}}\\
				&\leq C_\varepsilon\|v_2\|_{L^2}^{\frac{2}{3}}\|\nabla v_2\|_{L^2}^{2}
				\|\delta F_h\|_{\dot H^{-\frac{1}{2}}}^{2}+\varepsilon\|\nabla\delta F\|_{\dot H^{-\frac{1}{2}}}^{2}.
			\end{split}
		\end{equation*}
		For the first stretching term in \eqref{d11}, we use $\nabla\delta v=\nabla\delta v_h$. Since we do not assume $\nabla\cdot F_1^\top=0$, we retain both terms produced by integration by parts:
		\begin{align*}
			\big\langle(\nabla\delta v)F_1,\delta F_h\big\rangle_{\dot H^{-\frac{1}{2}}}
			=&-\sum_{a,b,j=1}^{2}\int_{\mathbb T^2}(\delta v_h)_a(F_1)_{jb}\,
			\partial_j(\Lambda^{-1}\delta F_h)_{ab}\mathrm{d}x\\
            &-\sum_{a,b,j=1}^{2}\int_{\mathbb T^2}(\delta v_h)_a\,\partial_j(F_1)_{jb}\,
			(\Lambda^{-1}\delta F_h)_{ab}\mathrm{d}x .
		\end{align*}
		By H\"older’s inequality and the embedding $\dot H^{\frac{1}{2}}\hookrightarrow L^4$ for zero-mean fields, it follows
		\begin{equation*}
			\begin{split}
				&\left|\big\langle(\nabla\delta v)F_1,\delta F_h\big\rangle_{\dot H^{-\frac{1}{2}}}\right|\\
				\leq& C\|\delta v_h\|_{L^2}\|F_1\|_{L^4}\|\nabla\Lambda^{-1}\delta F_h\|_{L^4}
				+C\|\delta v_h\|_{L^4}\|\nabla F_1\|_{L^2}\|\Lambda^{-1}\delta F_h\|_{L^4}\\
				\leq& C\|F_1\|_{L^4}\|\delta v_h\|_{\dot H^{-\frac{1}{2}}}^{\frac{1}{2}}
				\|\nabla\delta v\|_{\dot H^{-\frac{1}{2}}}^{\frac{1}{2}}
				\|\nabla\delta F\|_{\dot H^{-\frac{1}{2}}}
				+C\|\nabla F_1\|_{L^2}\|\nabla\delta v\|_{\dot H^{-\frac{1}{2}}}\|\delta F_h\|_{\dot H^{-\frac{1}{2}}}\\
			\leq& C_\varepsilon\|F_1\|_{L^4}^{4}\|\delta v_h\|_{\dot H^{-\frac{1}{2}}}^{2}
				+C_\varepsilon\|\nabla F_1\|_{L^2}^{2}\|\delta F_h\|_{\dot H^{-\frac{1}{2}}}^{2}
				+\varepsilon\bigl(\|\nabla\delta v\|_{\dot H^{-\frac{1}{2}}}^{2}+\|\nabla\delta F\|_{\dot H^{-\frac{1}{2}}}^{2}\bigr).
			\end{split}
		\end{equation*}
		For the remaining stretching term, we write $\delta F=\overline{\delta F}+\delta F_h$. Thus,
		\begin{equation*}
			\begin{split}
				\left|\big\langle(\nabla v_2)\delta F,\delta F_h\big\rangle_{\dot H^{-\frac{1}{2}}}\right|&\leq\|\nabla v_2\|_{L^2}\|\delta F\|_{L^4}
				\|\Lambda^{-1}\delta F_h\|_{L^4}\\
				&\leq C\|\nabla v_2\|_{L^2}\bigl(|\overline{\delta F}|+\|\nabla\delta F\|_{\dot H^{-\frac{1}{2}}}\bigr)\|\delta F_h\|_{\dot H^{-\frac{1}{2}}}\\
				&\leq C_\varepsilon\bigl(1+\|\nabla v_2\|_{L^2}^{2}\bigr)
				\bigl(|\overline{\delta F}|^2+\|\delta F_h\|_{\dot H^{-\frac{1}{2}}}^2\bigr)
				+\varepsilon\|\nabla\delta F\|_{\dot H^{-\frac{1}{2}}}^2.
			\end{split}
		\end{equation*}
		Finally, we estimate the spatial mean using the equation for $\overline{\delta F}$ preceding \eqref{d11}. Periodicity gives
		\begin{equation*}
			\begin{split}
				\frac{1}{2}\frac{\mathrm{d}}{\mathrm{d}t}|\overline{\delta F}|^2&=\overline{\delta F}:
				\overline{(\nabla\delta v)F_1+(\nabla v_2)\delta F}\\
				&\leq C|\overline{\delta F}|\bigl(\|\delta v_h\|_{L^2}\|\nabla F_1\|_{L^2}
				+\|\nabla v_2\|_{L^2}\|\delta F_h\|_{L^2}\bigr)\\
				&\leq C_\varepsilon\bigl(\|\nabla F_1\|_{L^2}^2+\|\nabla v_2\|_{L^2}^2\bigr)
				|\overline{\delta F}|^2+\varepsilon\bigl(\|\nabla\delta v\|_{\dot H^{-\frac{1}{2}}}^2
				+\|\nabla\delta F\|_{\dot H^{-\frac{1}{2}}}^2\bigr).
			\end{split}
		\end{equation*}
		In the last line we used the periodic Poincar\'e inequality on the zero-mean fields $\delta v_h$ and $\delta F_h$.
		
		Combining these estimates with \eqref{d11} and the preceding estimate for $(\delta v\cdot\nabla)F_1$, we obtain
		\begin{equation}\label{d12}
			\begin{split}
				&\frac{1}{2}|\overline{\delta F}(t)|^2+\frac{1}{2}\|\delta F_h(t)\|_{\dot H^{-\frac{1}{2}}}^2
				+\kappa\int_{T_i}^{t}\|\nabla\delta F(s)\|_{\dot H^{-\frac{1}{2}}}^2\mathrm{d}s\\
				\leq&				\frac{1}{2}|\overline{\delta F}(T_i)|^2+\frac{1}{2}\|\delta F_h(T_i)\|_{\dot H^{-\frac{1}{2}}}^2+\int_{T_i}^{t}g_2(s)\,\delta\mathcal E(s)\mathrm{d}s
				+C_2\varepsilon\int_{T_i}^{t}\delta\mathcal D(s)\mathrm{d}s
			\end{split}
		\end{equation}
		for any $T_i\leq t<T_{i+1}$, where $C_2$ is independent of $\varepsilon$. By the uniform $L^2$ bounds for $v_2,F_1$ and the periodic Ladyzhenskaya inequality, we can take
		\begin{equation*}
			g_2(t)=C_\varepsilon\bigl(1+\|\nabla v_2(t)\|_{L^2}^2+\|\nabla F_1(t)\|_{L^2}^2\bigr)
			\in L^1(T_i,T_{i+1}).
		\end{equation*}
		
		We now consider the difference $\delta M=M_1-M_2$ between the two magnetization fields. Using $|M_1|=|M_2|=1$ and subtracting the two magnetization equations, we obtain
		\begin{equation}\label{d13}
			\begin{split}
				&\partial_t\delta M
				+(v_1\cdot\nabla)\delta M+(\delta v\cdot\nabla)M_2-\Delta\delta M\\
                =&-\delta M\times\Delta M_1-M_2\times\Delta\delta M-\delta M\times H_1-M_2\times\delta H\\
				&+(\nabla\delta M:\nabla M_1)M_1+(\nabla M_2:\nabla\delta M)M_1+|\nabla M_2|^2\delta M\\
				&+\delta H-(\delta M\cdot H_1)M_1-(M_2\cdot\delta H)M_1-(M_2\cdot H_2)\delta M .
			\end{split}
		\end{equation}
		We take the $L^2$-inner product of \eqref{d13} with $\delta M$. Since $\nabla\cdot v_1=0$ and $(\delta M\times A)\cdot\delta M=0$ for any $A\in\mathbb R^3$, integration over $(T_i,t)\times\mathbb T^2$ gives
		\begin{equation}\label{d14}
			\begin{split}
				&\frac{1}{2}\|\delta M(t)\|_{L^2}^2+\int_{T_i}^{t}\|\nabla\delta M(s)\|_{L^2}^2\mathrm{d}s\\
				=&\frac{1}{2}\|\delta M(T_i)\|_{L^2}^2+\int_{T_i}^{t}\!\!\int_{\mathbb T^2}
				\Bigl[-((\delta v\cdot\nabla)M_2)\cdot\delta M-(M_2\times\Delta\delta M)\cdot\delta M\\
				&+(\nabla\delta M:\nabla M_1)(M_1\cdot\delta M)
				+(\nabla M_2:\nabla\delta M)(M_1\cdot\delta M)
				+|\nabla M_2|^2|\delta M|^2\\
				&-(\delta M\cdot H_1)(M_1\cdot\delta M)-(M_2\cdot H_2)|\delta M|^2+\delta H\cdot\delta M-(M_2\times\delta H)\cdot\delta M\\
				&-(M_2\cdot\delta H)(M_1\cdot\delta M)\Bigr]\mathrm{d}x\mathrm{d}s .
			\end{split}
		\end{equation}
		We first split the transport term as
		\begin{equation*}
			\int_{\mathbb T^2}((\delta v\cdot\nabla)M_2)\cdot\delta M\mathrm{d}x=
			\int_{\mathbb T^2}((\overline{\delta v}\cdot\nabla)M_2)\cdot\delta M\mathrm{d}x
			+\int_{\mathbb T^2}((\delta v_h\cdot\nabla)M_2)\cdot\delta M\mathrm{d}x .
		\end{equation*}
		For the spatial mean, we have
		\begin{equation*}
			\left|\int_{\mathbb T^2}
			((\overline{\delta v}\cdot\nabla)M_2)\cdot\delta M\,\mathrm{d}x\right|\leq |\overline{\delta v}|\,\|\nabla M_2\|_{L^2}\|\delta M\|_{L^2}\leq C\|\nabla M_2\|_{L^2}\,\delta\mathcal E(t).
		\end{equation*}
		For the zero-mean part, we use the embedding $H^{\frac{1}{2}}(\mathbb T^2)\hookrightarrow L^4(\mathbb T^2)$. By \eqref{d2},
		\begin{equation*}
			\|\delta M\|_{L^4}\leq C\bigl(|\overline{\delta M}|+\|\delta M_h\|_{\dot H^{\frac{1}{2}}}\bigr)
			\leq C\delta\mathcal E(t)^{\frac{1}{2}}.
		\end{equation*}
		Hence, by interpolation and Young’s inequality,
		\begin{equation*}
			\begin{split}
				\left|\int_{\mathbb T^2}((\delta v_h\cdot\nabla)M_2)\cdot\delta M\mathrm{d}x\right|
				&\leq \|\delta v_h\|_{L^2}\|\nabla M_2\|_{L^4}\|\delta M\|_{L^4}\\
				&\leq C\|\delta v_h\|_{\dot H^{-\frac{1}{2}}}^{\frac{1}{2}}\|\nabla\delta v\|_{\dot H^{-\frac{1}{2}}}^{\frac{1}{2}}\|\nabla M_2\|_{L^4}\delta\mathcal E(t)^{\frac{1}{2}}\\
				&\leq \varepsilon\|\nabla\delta v\|_{\dot H^{-\frac{1}{2}}}^2+C_\varepsilon\|\nabla M_2\|_{L^4}^{\frac{4}{3}}\,\delta\mathcal E(t).
			\end{split}
		\end{equation*}
		Next, for the precession term, periodic integration by parts gives
		\begin{equation*}
			\begin{split}
				\left|\int_{\mathbb T^2}(M_2\times\Delta\delta M)\cdot\delta M\mathrm{d}x\right|&=
				\left|-\sum_{j=1}^{2}\int_{\mathbb T^2}(\partial_jM_2\times\partial_j\delta M)\cdot\delta M\mathrm{d}x-\sum_{j=1}^{2}\int_{\mathbb T^2}
				\underbrace{(M_2\times\partial_j\delta M)\cdot\partial_j\delta M}_{=0}\mathrm{d}x
				\right|\\
				&\quad\leq\|\nabla M_2\|_{L^4}\|\nabla\delta M\|_{L^2}\|\delta M\|_{L^4}\\
				&\quad\leq\varepsilon\|\nabla\delta M\|_{L^2}^2+C_\varepsilon\|\nabla M_2\|_{L^4}^2\,\delta\mathcal E(t).
			\end{split}
		\end{equation*}
		For the three terms arising from $|\nabla M|^2M$, we use $|M_1|=1$ to obtain
		\begin{equation*}
			\begin{split}
				\left|\int_{\mathbb T^2}(\nabla\delta M:\nabla M_1)(M_1\cdot\delta M)\mathrm{d}x\right|
				&\leq \|\nabla\delta M\|_{L^2}\|\nabla M_1\|_{L^4}\|\delta M\|_{L^4}\\
				&\leq \varepsilon\|\nabla\delta M\|_{L^2}^2+C_\varepsilon\|\nabla M_1\|_{L^4}^2\,\delta\mathcal E(t),
			\end{split}
		\end{equation*}
		\begin{equation*}
			\begin{split}
				\left|\int_{\mathbb T^2}(\nabla M_2:\nabla\delta M)(M_1\cdot\delta M)\mathrm{d}x\right|
				&\leq \|\nabla M_2\|_{L^4}\|\nabla\delta M\|_{L^2}\|\delta M\|_{L^4}\\
				&\leq \varepsilon\|\nabla\delta M\|_{L^2}^2+C_\varepsilon\|\nabla M_2\|_{L^4}^2\,\delta\mathcal E(t),
			\end{split}
		\end{equation*}
		and
		\begin{equation*}
			\int_{\mathbb T^2}|\nabla M_2|^2|\delta M|^2\mathrm{d}x
			\leq \|\nabla M_2\|_{L^4}^2\|\delta M\|_{L^4}^2
			\leq C\|\nabla M_2\|_{L^4}^2\,\delta\mathcal E(t).
		\end{equation*}
		Finally, we estimate the magnetic field terms. Since $|M_1|=|M_2|=1$,
		\begin{equation*}
			\begin{split}
				\left|\int_{\mathbb T^2}(\delta M\cdot H_1)(M_1\cdot\delta M)\,\mathrm{d}x\right|
				+\left|\int_{\mathbb T^2}(M_2\cdot H_2)|\delta M|^2\,\mathrm{d}x\right|
&\leq\bigl(\|H_1\|_{L^2}+\|H_2\|_{L^2}\bigr)\|\delta M\|_{L^4}^2\\&\leq C\bigl(\|H_1\|_{L^2}+\|H_2\|_{L^2}\bigr)\delta\mathcal E(t).
			\end{split}
		\end{equation*}
		For the terms containing $\delta H$, the triangle inequality and \eqref{d2} give
		\begin{equation*}
			\|\delta H\|_{L^2}\leq \|\delta H+\delta M\|_{L^2}+\|\delta M\|_{L^2}\leq C\delta\mathcal E(t)^{\frac{1}{2}}.
		\end{equation*}
		Consequently,
		\begin{equation*}
			\begin{split}
				&\left|\int_{\mathbb T^2}\delta H\cdot\delta M\mathrm{d}x\right|
				+\left|\int_{\mathbb T^2}(M_2\times\delta H)\cdot\delta M\mathrm{d}x\right|
				+\left|\int_{\mathbb T^2}(M_2\cdot\delta H)(M_1\cdot\delta M)\mathrm{d}x\right|\\
				\leq& 3\|\delta H\|_{L^2}\|\delta M\|_{L^2}\leq C\delta\mathcal E(t).
			\end{split}
		\end{equation*}
		Combining these estimates with \eqref{d14} and using $\|\nabla\delta M\|_{L^2}^2\leq C\|\Delta\delta M\|_{\dot H^{-\frac{1}{2}}}^2$ on the fixed torus, we obtain
		\begin{equation}\label{d15}
			\frac{1}{2}\|\delta M(t)\|_{L^2}^2+\int_{T_i}^{t}\|\nabla\delta M(s)\|_{L^2}^2\mathrm{d}s
			\leq\frac{1}{2}\|\delta M(T_i)\|_{L^2}^2+\int_{T_i}^{t}g_3(s)\,\delta\mathcal E(s)\mathrm{d}s+C_3\varepsilon\int_{T_i}^{t}\delta\mathcal D(s)\mathrm{d}s,
		\end{equation}
		for any $T_i\leq t\leq\widetilde T<T_{i+1}$, where $C_3$ is independent of $\varepsilon$. Here one can take
		\begin{equation*}
			g_3(t)=C_\varepsilon\left(1+\|\nabla M_1(t)\|_{L^4}^{2}+\|\nabla M_2(t)\|_{L^4}^{2}+\|H_1(t)\|_{L^2}+\|H_2(t)\|_{L^2}\right)\in L^1(T_i,\widetilde T).
		\end{equation*}
		It remains to estimate $\|\nabla\delta M\|_{\dot H^{-\frac{1}{2}}}$. Taking the $\dot H^{-\frac{1}{2}}$-inner product of \eqref{d13} with $-\Delta\delta M$, or equivalently testing with $\Lambda\delta M_h$ and using \eqref{d3}, we obtain
		\begin{equation}\label{d16}
			\begin{split}
				&\frac{1}{2}\frac{\mathrm{d}}{\mathrm{d}t}\|\nabla\delta M\|_{\dot H^{-\frac{1}{2}}}^2
				+\|\Delta\delta M\|_{\dot H^{-\frac{1}{2}}}^2\\
				={}&\big\langle(v_1\cdot\nabla)\delta M, \Delta\delta M\big\rangle_{\dot H^{-\frac{1}{2}}}
				+\big\langle(\delta v\cdot\nabla)M_2,\Delta\delta M\big\rangle_{\dot H^{-\frac{1}{2}}}\\
				&+\big\langle\delta M\times\Delta M_1,\Delta\delta M\big\rangle_{\dot H^{-\frac{1}{2}}}
				+\big\langle M_2\times\Delta\delta M,\Delta\delta M\big\rangle_{\dot H^{-\frac{1}{2}}}\\
				&+\big\langle\delta M\times H_1,\Delta\delta M\big\rangle_{\dot H^{-\frac{1}{2}}}
				+\big\langle M_2\times\delta H,\Delta\delta M\big\rangle_{\dot H^{-\frac{1}{2}}}\\
				&-\big\langle(\nabla\delta M:\nabla M_1)M_1,\Delta\delta M\big\rangle_{\dot H^{-\frac{1}{2}}}
				-\big\langle(\nabla M_2:\nabla\delta M)M_1,\Delta\delta M\big\rangle_{\dot H^{-\frac{1}{2}}}\\
				&-\big\langle|\nabla M_2|^2\delta M,\Delta\delta M\big\rangle_{\dot H^{-\frac{1}{2}}}
				-\big\langle\delta H,\Delta\delta M\big\rangle_{\dot H^{-\frac{1}{2}}}\\
				&+\big\langle(\delta M\cdot H_1)M_1,\Delta\delta M\big\rangle_{\dot H^{-\frac{1}{2}}}
				+\big\langle(M_2\cdot\delta H)M_1,\Delta\delta M\big\rangle_{\dot H^{-\frac{1}{2}}}\\
				&+\big\langle(M_2\cdot H_2)\delta M,\Delta\delta M\big\rangle_{\dot H^{-\frac{1}{2}}}.
			\end{split}
		\end{equation}
		We split the first term on the right-hand side of \eqref{d16} as
		\begin{equation*}
			\big\langle(v_1\cdot\nabla)\delta M,\Delta\delta M\big\rangle_{\dot H^{-\frac{1}{2}}}
			=\big\langle(\overline{v_1}\cdot\nabla)\delta M,\Delta\delta M
			\big\rangle_{\dot H^{-\frac{1}{2}}}+\big\langle(v_{1,h}\cdot\nabla)\delta M,\Delta\delta M
			\big\rangle_{\dot H^{-\frac{1}{2}}}.
		\end{equation*}
		For the spatial mean, the Cauchy–Schwarz and Young inequalities give
		\begin{equation*}
			\begin{split}
				\left|\big\langle(\overline{v_1}\cdot\nabla)\delta M,\Delta\delta M\big\rangle_{\dot H^{-\frac{1}{2}}}\right|
				&\leq |\overline{v_1}|\|\nabla\delta M\|_{\dot H^{-\frac{1}{2}}}\|\Delta\delta M\|_{\dot H^{-\frac{1}{2}}}\\
				&\leq C_\varepsilon\|v_1\|_{L^2}^2\|\nabla\delta M\|_{\dot H^{-\frac{1}{2}}}^2+\varepsilon\|\Delta\delta M\|_{\dot H^{-\frac{1}{2}}}^2 .
			\end{split}
		\end{equation*}
		For the zero-mean part, applying the product estimate of Lemma \ref{lem2.3}, followed by interpolation and Young’s inequality, we obtain
		\begin{equation*}
			\begin{split}
				&\left|\big\langle(v_{1,h}\cdot\nabla)\delta M,\Delta\delta M\big\rangle_{\dot H^{-\frac{1}{2}}}\right|\\
				\leq&\|(v_{1,h}\cdot\nabla)\delta M\|_{\dot H^{-\frac{1}{2}}}\|\Delta\delta M\|_{\dot H^{-\frac{1}{2}}}\\
				\leq &C\|v_{1,h}\|_{\dot H^{\frac{3}{4}}}\|\nabla\delta M\|_{\dot H^{-\frac{1}{4}}}
				\|\Delta\delta M\|_{\dot H^{-\frac{1}{2}}}\\
				\leq& C\|v_1\|_{L^2}^{\frac{1}{4}}\|\nabla v_1\|_{L^2}^{\frac{3}{4}}
				\|\nabla\delta M\|_{\dot H^{-\frac{1}{2}}}^{\frac{3}{4}}
				\|\Delta\delta M\|_{\dot H^{-\frac{1}{2}}}^{\frac{5}{4}}\\
				\leq& C_\varepsilon\|v_1\|_{L^2}^{\frac{2}{3}}\|\nabla v_1\|_{L^2}^{2}
				\|\nabla\delta M\|_{\dot H^{-\frac{1}{2}}}^{2}+\varepsilon\|\Delta\delta M\|_{\dot H^{-\frac{1}{2}}}^{2}.
			\end{split}
		\end{equation*}
		We split the second term on the right-hand side of \eqref{d16} as
		\begin{equation*}
			\big\langle(\delta v\cdot\nabla)M_2,\Delta\delta M\big\rangle_{\dot H^{-\frac{1}{2}}}
			=\big\langle(\overline{\delta v}\cdot\nabla)M_2,\Delta\delta M
			\big\rangle_{\dot H^{-\frac{1}{2}}}+\big\langle(\delta v_h\cdot\nabla)M_2,\Delta\delta M
			\big\rangle_{\dot H^{-\frac{1}{2}}}.
		\end{equation*}
		For the spatial mean, interpolation and Young’s inequalities give
		\begin{equation*}
			\begin{split}
				\left|\big\langle(\overline{\delta v}\cdot\nabla)M_2,\Delta\delta M\big\rangle_{\dot H^{-\frac{1}{2}}}\right|
				&\leq |\overline{\delta v}|\|\nabla M_2\|_{\dot H^{-\frac{1}{2}}}\|\Delta\delta M\|_{\dot H^{-\frac{1}{2}}}\\
				&\leq C|\overline{\delta v}|\|M_2\|_{L^2}^{\frac{1}{2}}\|\nabla M_2\|_{L^2}^{\frac{1}{2}}
				\|\Delta\delta M\|_{\dot H^{-\frac{1}{2}}}\\
				&\leq C_\varepsilon\|\nabla M_2\|_{L^2}|\overline{\delta v}|^2
				+\varepsilon\|\Delta\delta M\|_{\dot H^{-\frac{1}{2}}}^2,
			\end{split}
		\end{equation*}
		where we used $|M_2|=1$.
		
		For the zero-mean part, applying the product estimate of Lemma \ref{lem2.3}, followed by interpolation and Young’s inequalities, we obtain
		\begin{equation*}
			\begin{split}
				&\left|\big\langle(\delta v_h\cdot\nabla)M_2,\Delta\delta M
				\big\rangle_{\dot H^{-\frac{1}{2}}}\right|\\
				\leq& C\|\delta v_h\|_{\dot H^{-\frac{1}{4}}}\|\nabla M_2\|_{\dot H^{\frac{3}{4}}}
				\|\Delta\delta M\|_{\dot H^{-\frac{1}{2}}}\\
				\leq& C\|\delta v_h\|_{\dot H^{-\frac{1}{2}}}^{\frac{3}{4}}
				\|\nabla\delta v\|_{\dot H^{-\frac{1}{2}}}^{\frac{1}{4}}\|\nabla M_2\|_{L^2}^{\frac{1}{4}}
				\|\Delta M_2\|_{L^2}^{\frac{3}{4}}\|\Delta\delta M\|_{\dot H^{-\frac{1}{2}}}\\
				\leq& C_\varepsilon\|\nabla M_2\|_{L^2}^{\frac{2}{3}}
				\|\Delta M_2\|_{L^2}^{2}\|\delta v_h\|_{\dot H^{-\frac{1}{2}}}^{2}
				+\varepsilon\|\Delta\delta M\|_{\dot H^{-\frac{1}{2}}}^{2}
				+\varepsilon\|\nabla\delta v\|_{\dot H^{-\frac{1}{2}}}^{2}.
			\end{split}
		\end{equation*}
		We next consider the precession term in \eqref{d16}. Writing $M_2=\overline{M_2}+M_{2,h}$, we have
		\begin{equation*}
			\big\langle M_2\times\Delta\delta M,\Delta\delta M\big\rangle_{\dot H^{-\frac{1}{2}}}
			=\underbrace{\big\langle\overline{M_2}\times\Delta\delta M,\Delta\delta M
				\big\rangle_{\dot H^{-\frac{1}{2}}}}_{=\,0}+\big\langle M_{2,h}\times\Delta\delta M,\Delta\delta M\big\rangle_{\dot H^{-\frac{1}{2}}} .
		\end{equation*}
	The constant skew-symmetric map $z\mapsto\overline{M_2}\times z$ commutes with $\Lambda^{-\frac{1}{2}}$, so the first pairing vanishes. Lemma~\ref{lem2.5} gives
		\begin{equation*}
			\left|\left\langle M_{2,h}\times\Delta\delta M,\Delta\delta M
			\right\rangle_{\dot H^{-\frac{1}{2}}}\right|\leq C_\varepsilon
			\bigl(1+\|\nabla M_2\|_{L^2}^2\bigr)
			\|\Delta M_2\|_{L^2}^2
			\|\nabla\delta M\|_{\dot H^{-\frac{1}{2}}}^2+\varepsilon\|\Delta\delta M\|_{\dot H^{-\frac{1}{2}}}^2.
		\end{equation*}
		We next consider the magnetic field contribution. By H\"older’s inequality and the embedding $\dot H^{\frac{1}{2}}(\mathbb T^2)\hookrightarrow L^4(\mathbb T^2)$ for zero-mean functions, we obtain
		\begin{equation*}
			\begin{split}
				\left|\left\langle\delta M\times H_1,\Delta\delta M
				\right\rangle_{\dot H^{-\frac{1}{2}}}\right|
				&\leq\|\delta M\times H_1\|_{L^{\frac{4}{3}}}\|(-\Delta)^{-\frac{1}{2}}\Delta\delta M\|_{L^4}\\
				&\leq C\|\delta M\|_{L^4}\|H_1\|_{L^2}\|\Delta\delta M\|_{\dot H^{-\frac{1}{2}}}\\
				&\leq C_\varepsilon\|H_1\|_{L^2}^2\left(|\overline{\delta M}|^2+\|\nabla\delta M\|_{\dot H^{-\frac{1}{2}}}^2
				\right)+\varepsilon\|\Delta\delta M\|_{\dot H^{-\frac{1}{2}}}^2\\
				&\leq C_\varepsilon\|H_1\|_{L^2}^2\,\delta\mathcal E(t)+\varepsilon\|\Delta\delta M\|_{\dot H^{-\frac{1}{2}}}^2 .
			\end{split}
		\end{equation*}
		Furthermore, using $|M_2|=1$ and the difference energy in \eqref{d2}, we have
		\begin{equation*}
			\begin{split}
				\left|\left\langle M_2\times\delta H,\Delta\delta M\right\rangle_{\dot H^{-\frac{1}{2}}}
				\right|
				&\leq C\|\delta H\|_{L^2}\|\Delta\delta M\|_{\dot H^{-\frac{1}{2}}}\\
				&\le C\left(\|\delta H+\delta M\|_{L^2}+\|\delta M\|_{L^2}
				\right)\|\Delta\delta M\|_{\dot H^{-\frac{1}{2}}}\\
				&\le C_\varepsilon\delta\mathcal E(t)+\varepsilon\|\Delta\delta M\|_{\dot H^{-\frac{1}{2}}}^2 .
			\end{split}
		\end{equation*}
		We now turn to the term $\langle(\nabla\delta M:\nabla M_1)M_1,\Delta\delta M\rangle_{\dot H^{-\frac{1}{2}}}$. Splitting $M_1$ into its spatial average and its zero-mean part gives
		\begin{equation*}
			\left\langle(\nabla\delta M:\nabla M_1)M_1,\Delta\delta M
			\right\rangle_{\dot H^{-\frac{1}{2}}}=\left\langle(\nabla\delta M:\nabla M_1)\overline{M_1},\Delta\delta M
			\right\rangle_{\dot H^{-\frac{1}{2}}}
			+\left\langle(\nabla\delta M:\nabla M_1)M_{1,h},\Delta\delta M
			\right\rangle_{\dot H^{-\frac{1}{2}}} .
		\end{equation*}
		Since $|\overline{M_1}|\leq 1$ and $\|M_{1,h}\|_{L^\infty}\leq 2$, Lemma \ref{lem2.3}, interpolation and Young’s inequality give
		\begin{equation*}
			\begin{split}
				&\left|\left\langle(\nabla\delta M:\nabla M_1)\overline{M_1},\Delta\delta M
				\right\rangle_{\dot H^{-\frac{1}{2}}}\right|\\
				\leq&|\overline{M_1}|\,\|(\nabla\delta M:\nabla M_1)_h\|_{\dot H^{-\frac{1}{2}}}
				\|\Delta\delta M\|_{\dot H^{-\frac{1}{2}}}\\
				\leq& C\|\nabla\delta M\|_{\dot H^{-\frac{1}{4}}}
				\|\nabla M_1\|_{\dot H^{\frac{3}{4}}}
				\|\Delta\delta M\|_{\dot H^{-\frac{1}{2}}}\\
				\leq& C\|\nabla M_1\|_{L^2}^{\frac{1}{4}}\|\Delta M_1\|_{L^2}^{\frac{3}{4}}
				\|\nabla\delta M\|_{\dot H^{-\frac{1}{2}}}^{\frac{3}{4}}
				\|\Delta\delta M\|_{\dot H^{-\frac{1}{2}}}^{\frac{5}{4}}\\
				\leq&C_\varepsilon\|\nabla M_1\|_{L^2}^{\frac{2}{3}}\|\Delta M_1\|_{L^2}^{2}
				\|\nabla\delta M\|_{\dot H^{-\frac{1}{2}}}^{2}+\varepsilon\|\Delta\delta M\|_{\dot H^{-\frac{1}{2}}}^{2}.
			\end{split}
		\end{equation*}
		\begin{equation*}
			\begin{split}
				&\left|\left\langle(\nabla\delta M:\nabla M_1)M_{1,h},\Delta\delta M
				\right\rangle_{\dot H^{-\frac{1}{2}}}
				\right|\\
				\leq&\|M_{1,h}\|_{L^\infty}\|\nabla\delta M\|_{L^2}\|\nabla M_1\|_{L^4}
				\|(-\Delta)^{-\frac{1}{2}}\Delta\delta M\|_{L^4}\\
				\leq& C\|\nabla\delta M\|_{L^2}\|\nabla M_1\|_{L^4}\|\Delta\delta M\|_{\dot H^{-\frac{1}{2}}}\\
				\leq &C\|\nabla M_1\|_{L^2}^{\frac{1}{2}}\|\Delta M_1\|_{L^2}^{\frac{1}{2}}
				\|\nabla\delta M\|_{\dot H^{-\frac{1}{2}}}^{\frac{1}{2}}\|\Delta\delta M\|_{\dot H^{-\frac{1}{2}}}^{\frac{3}{2}}\\
			\leq &C_\varepsilon\|\nabla M_1\|_{L^2}^{2}
				\|\Delta M_1\|_{L^2}^{2}\|\nabla\delta M\|_{\dot H^{-\frac{1}{2}}}^{2}
				+\varepsilon\|\Delta\delta M\|_{\dot H^{-\frac{1}{2}}}^{2}.
			\end{split}
		\end{equation*}
		Similarly, using $|M_1|=1$,
		\begin{equation*}
			\left|\left\langle(\nabla M_2:\nabla\delta M)M_1,\,\Delta\delta M
			\right\rangle_{\dot H^{-\frac{1}{2}}}\right|\leq C_\varepsilon\|\nabla M_2\|_{L^2}^{2}\|\Delta M_2\|_{L^2}^{2}\|\nabla\delta M\|_{\dot H^{-\frac{1}{2}}}^{2}+\varepsilon\|\Delta\delta M\|_{\dot H^{-\frac{1}{2}}}^{2}.
		\end{equation*}
		We next consider the term involving $|\nabla M_2|^2\delta M$. Separating the spatial average of $\delta M$, we obtain
		\begin{equation*}
			\begin{split}
				&\left|\left\langle |\nabla M_2|^2\delta M,\Delta\delta M\right\rangle_{\dot H^{-\frac{1}{2}}}\right|\\
				\leq&\left|\left\langle |\nabla M_2|^2\overline{\delta M},
				\Delta\delta M\right\rangle_{\dot H^{-\frac{1}{2}}}\right|+
				\left|\left\langle |\nabla M_2|^2\delta M_h,\Delta\delta M\right\rangle_{\dot H^{-\frac{1}{2}}}\right|\\
				\leq& C\|\nabla M_2\|_{L^4}^{2}\left(|\overline{\delta M}|+\|\delta M_h\|_{L^4}\right)
				\|\Delta\delta M\|_{\dot H^{-\frac{1}{2}}}\\
				\leq& C\|\nabla M_2\|_{L^2}\|\Delta M_2\|_{L^2}\left(|\overline{\delta M}|+\|\nabla\delta M\|_{\dot H^{-\frac{1}{2}}}\right)
				\|\Delta\delta M\|_{\dot H^{-\frac{1}{2}}}\\
			\leq& C_\varepsilon\|\nabla M_2\|_{L^2}^{2}\|\Delta M_2\|_{L^2}^{2}
				\,\delta\mathcal E(t)+\varepsilon\|\Delta\delta M\|_{\dot H^{-\frac{1}{2}}}^{2}.
			\end{split}
		\end{equation*}
		The term containing $\delta M\times\Delta M_1$ is estimated using $\|\delta M\|_{L^4}\leq C\bigl(\delta\mathcal E(t)\bigr)^{\frac{1}{2}}$. Thus
		\begin{equation*}
			\begin{split}
				\left|\left\langle\delta M\times\Delta M_1,\Delta\delta M\right\rangle_{\dot H^{-\frac{1}{2}}}\right|
				&\leq C\|\delta M\|_{L^4}\|\Delta M_1\|_{L^2}\|\Delta\delta M\|_{\dot H^{-\frac{1}{2}}}\\
				&\leq C_\varepsilon\|\Delta M_1\|_{L^2}^{2}\,\delta\mathcal E(t)+\varepsilon\|\Delta\delta M\|_{\dot H^{-\frac{1}{2}}}^{2}.
			\end{split}
		\end{equation*}
		It remains to estimate the field terms arising from $H-(M\cdot H)M$. For the two terms containing $\delta M$, the identities $|M_1|=|M_2|=1$ give
		\begin{equation*}
			\begin{split}
				&\left|\left\langle(\delta M\cdot H_1)M_1,\Delta\delta M
				\right\rangle_{\dot H^{-\frac{1}{2}}}\right|
				+\left|\left\langle(M_2\cdot H_2)\delta M,\Delta\delta M
				\right\rangle_{\dot H^{-\frac{1}{2}}}\right|\\
				\leq &C\left(\|H_1\|_{L^2}+\|H_2\|_{L^2}\right)
				\|\delta M\|_{L^4}\|\Delta\delta M\|_{\dot H^{-\frac{1}{2}}}\\
			\leq &C_\varepsilon\left(\|H_1\|_{L^2}^{2}+\|H_2\|_{L^2}^{2}\right)\delta\mathcal E(t)+\varepsilon\|\Delta\delta M\|_{\dot H^{-\frac{1}{2}}}^{2}.
			\end{split}
		\end{equation*}
		For the two terms containing \(\delta H\), we use the bound for $\|\delta H\|_{L^2}$ from \eqref{d2} to obtain
		\[
		\begin{aligned}
			&\left|\left\langle
			(M_2\cdot\delta H)M_1,\Delta\delta M
			\right\rangle_{\dot H^{-\frac{1}{2}}}\right|
			+
			\left|\left\langle
			\delta H,\Delta\delta M
			\right\rangle_{\dot H^{-\frac{1}{2}}}\right|\\
			\le& C\|\delta H\|_{L^2}\|\Delta\delta M\|_{\dot H^{-\frac{1}{2}}}\\
		\le &C\left(\|\delta H+\delta M\|_{L^2}
			+\|\delta M\|_{L^2}\right)
			\|\Delta\delta M\|_{\dot H^{-\frac{1}{2}}}\\
			\le &C_\varepsilon\delta\mathcal E(t)
			+\varepsilon\|\Delta\delta M\|_{\dot H^{-\frac{1}{2}}}^{2}.
		\end{aligned}
		\]
		Combining these estimates with the preceding transport and precession estimates in \eqref{d16} and integrating from $T_i$ to $t$, we conclude that
		\begin{align}\label{d17}
			\nonumber&\frac{1}{2}\|\nabla\delta M(t)\|_{\dot H^{-\frac{1}{2}}}^{2}+\int_{T_i}^{t}\|\Delta\delta M(s)\|_{\dot H^{-\frac{1}{2}}}^{2}\mathrm{d}s\\
            \leq&\frac{1}{2}\|\nabla\delta M(T_i)\|_{\dot H^{-\frac{1}{2}}}^{2}+\int_{T_i}^{t}g_4(s)\,\delta\mathcal E(s)\mathrm{d}s
			+C_4\varepsilon\int_{T_i}^{t}\delta\mathcal D(s)\mathrm{d}s .
		\end{align}
		Here $C_4$ is independent of $\varepsilon$, and $g_4\in L^1(T_i,\widetilde T)$ for any $T_i<\widetilde T<T_{i+1}$. Indeed, after using the uniform $L^2$ bounds for $v_1,\nabla M_1,\nabla M_2$, one can take
		\begin{equation*}
			g_4(s)=C_\varepsilon\left[1+\|\nabla v_1(s)\|_{L^2}^{2}+\sum_{j=1}^{2}
			\left(\|\Delta M_j(s)\|_{L^2}^{2}+\|H_j(s)\|_{L^2}^{2}\right)
			\right].
		\end{equation*}
		When the two solutions have the same trace at $T_i$, the initial terms in \eqref{d15} and \eqref{d17} vanish. Fix $C_0>0$ depending only on the torus such that $|\overline{\delta M}(t)|^2\leq C_0\|\delta M(t)\|_{L^2}^2$.
		
		We finally consider the difference between the two Maxwell systems. Subtracting the equations for $(E_2,H_2,M_2)$ from those for $(E_1,H_1,M_1)$, we obtain
		\begin{equation*}
			\begin{split}
				\partial_t\delta E+\delta E&=\nabla\times(\delta H+\delta M)
				-\nabla\times\delta M,\\
				\partial_t(\delta H+\delta M)&=-\nabla\times\delta E .
			\end{split}
		\end{equation*}
		We mollify both equations in space and test them by the corresponding mollifications of $\delta E$ and $\delta H+\delta M$. Adding the two identities and passing to the limit gives
		\begin{equation*}
			\frac{1}{2}\frac{\mathrm{d}}{\mathrm{d}t}
			\left(\|\delta E\|_{L^2}^2+\|\delta H+\delta M\|_{L^2}^2\right)+\|\delta E\|_{L^2}^2=-\int_{\mathbb T^2}\nabla\times\delta M\cdot\delta E\mathrm{d}x .
		\end{equation*}
		Indeed, the two curl terms involving $\delta E$ and $\delta H+\delta M$ cancel by periodic integration by parts before passage to the limit. The remaining pairing converges in $L^1(0,T)$ by strong $L^2$ convergence of the spatial mollifications of $\nabla\times\delta M$ and $\delta E$.
		
		For the remaining term, interpolation and Young’s inequalities yield
		\begin{equation*}
			\begin{split}
				\left|\int_{\mathbb T^2}\nabla\times\delta M\cdot\delta E\mathrm{d}x\right|
				&\leq C\|\nabla\delta M\|_{L^2}\|\delta E\|_{L^2}\\
				&\leq \|\nabla\delta M\|_{L^2}^2+C\|\delta E\|_{L^2}^2\\
				&\leq C\|\nabla\delta M\|_{\dot H^{-\frac{1}{2}}}\|\Delta\delta M\|_{\dot H^{-\frac{1}{2}}}+C\|\delta E\|_{L^2}^2\\
				&\leq\varepsilon\|\Delta\delta M\|_{\dot H^{-\frac{1}{2}}}^2
				+C_\varepsilon\left(\|\nabla\delta M\|_{\dot H^{-\frac{1}{2}}}^2+\|\delta E\|_{L^2}^2\right)\\
				&\leq\varepsilon\|\Delta\delta M\|_{\dot H^{-\frac{1}{2}}}^2+C_\varepsilon\delta\mathcal E(t),
			\end{split}
		\end{equation*}
		where the last inequality follows from \eqref{d2}.
		
		Integrating from $T_i$ to $t$, we conclude that, for any $T_i\leq t<T_{i+1}$,
		\begin{equation}\label{d18}
			\begin{split}
				&\frac{1}{2}\|\delta E(t)\|_{L^2}^2+\frac{1}{2}\|(\delta H+\delta M)(t)\|_{L^2}^2
				+\int_{T_i}^{t}\|\delta E(s)\|_{L^2}^2\mathrm{d}s\\
				\leq&\frac{1}{2}\|\delta E(T_i)\|_{L^2}^2+\frac{1}{2}\|(\delta H+\delta M)(T_i)\|_{L^2}^2+C_\varepsilon\int_{T_i}^{t}\delta\mathcal E(s)\mathrm{d}s+\varepsilon\int_{T_i}^{t}\|\Delta\delta M(s)\|_{\dot H^{-\frac{1}{2}}}^2\mathrm{d}s .
			\end{split}
		\end{equation}
		We multiply \eqref{d15} by $C_0$ and add \eqref{d10}, \eqref{d12}, \eqref{d17} and \eqref{d18}. Choosing $\varepsilon>0$ sufficiently small, we absorb the dissipative terms on the right-hand side. If the two solutions coincide at $T_i$, we obtain, for any $t\in[T_i,\widetilde T]$,
		\begin{equation*}
			\delta\mathcal E(t)
			+\frac{1}{2}\int_{T_i}^{t}\delta\mathcal D(s)\mathrm{d}s
			\leq\int_{T_i}^{t}f(s)\delta\mathcal E(s)\mathrm{d}s,
		\end{equation*}
		where
		\begin{equation*}
			f(s)=C\bigl(g_1(s)+g_2(s)+g_3(s)+g_4(s)+C_\varepsilon\bigr)\in L^1(T_i,\widetilde T)
		\end{equation*}
		for any $T_i<\widetilde T<T_{i+1}$.
		
		Since the two solutions have the same initial data, we have $\delta\mathcal E(0)=0$. Applying Gr\"onwall's inequality on $[0,\widetilde T]$ for any $0<\widetilde T<T_1$, we deduce that
		\begin{equation*}
			\delta\mathcal E(t)=0,\qquad \forall\,t\in[0,T_1).
		\end{equation*}
		By weak continuity the solutions also agree at $T_1$. Repeating the argument on each successive interval $[T_i,T_{i+1})$ and using weak continuity at its right endpoint, including $T$, we conclude that
		\begin{equation*}
			(\delta v(t),\delta F(t),\delta M(t),\delta E(t),\delta H(t))=(0,0,0,0,0),\qquad \forall\,t\in[0,T].
		\end{equation*}
		This completes the proof of Theorem~\ref{thm4.1}.
	\end{proof}

 Having established the existence and uniqueness of Struwe-like weak solutions, we further investigate the regularity of the magnetization field $M$. Lemma \ref{lem3.3} provides an estimate of $\nabla^2M$ in $L^2(0,\widetilde T;L^2(\mathbb T^2))$. Following the idea of Struwe \(\cite{Struwe1985}\), we show that, under the same local smallness assumption, the second-order spatial derivatives of $M$ are uniformly bounded in $L^2(\mathbb T^2)$ for any positive time away from the initial time. More precisely, we have the following result.
    \begin{corollary}\label{cor4.2}
    Under the assumptions of Lemma \ref{lem3.3}, suppose that
    \begin{equation*}
    \operatorname*{ess\,sup}_{0\leq t\leq\widetilde T,\;x\in\mathbb T^2}\int_{B_R(x)}|\nabla M(t,y)|^2\,\mathrm{d}y<\varepsilon_1,    
    \end{equation*}
for some $R>0$ and sufficiently small $\varepsilon_1>0$. Then, for any $0<\tau<\widetilde T$, the following estimate holds true
\begin{equation}\label{4.19}
\sup_{\tau\leq t\leq\widetilde T}
\int_{\mathbb T^2}|\nabla^2M(t,x)|^2\,\mathrm{d}x
\leq C\mathcal E_0
\left(1+\frac{1}{\tau}+\frac{1}{R^2}\right),    
\end{equation}
where $C>0$ depends only on the model parameters, the structural constants of $W$, the periodic domain and an upper bound for the initial energy.
\end{corollary}
\begin{proof}
 We first establish the estimate for the strong solutions given by Lemma \ref{lem3.1}, omitting the superscript $m$ for simplicity. The case $\mathcal E_0=0$ follows directly from \eqref{c1}. Hence we assume that $\mathcal E_0>0$.

First, recalling that $|M|=1$, we deduce from the magnetization equation of \eqref{a1} that
\begin{equation*}
|\partial_tM+(v\cdot\nabla)M|^2=2|M\times(\Delta M+H)|^2.    
\end{equation*}
Combining the above identity with \eqref{c5}, we obtain
\begin{equation*}
\begin{split}
\|\Delta M\|_{L^2}^2
&\leq 2\|M\times(\Delta M+H)\|_{L^2}^2
+2\|H\|_{L^2}^2+\|\nabla M\|_{L^4}^4\\
&=\|\partial_tM+(v\cdot\nabla)M\|_{L^2}^2
+2\|H\|_{L^2}^2+\|\nabla M\|_{L^4}^4\\
&\leq 2\|\partial_tM\|_{L^2}^2
+2\|v\|_{L^4}^2\|\nabla M\|_{L^4}^2+2\|H\|_{L^2}^2+\|\nabla M\|_{L^4}^4.    
\end{split}
\end{equation*}
By Ladyzhenskaya's inequality, Young's inequality and \eqref{c1}, we have
\begin{equation*}
    \begin{split}
2\|v\|_{L^4}^2\|\nabla M\|_{L^4}^2&\leq C\|v\|_{L^4}^2
\|\nabla M\|_{L^2}\|\Delta M\|_{L^2}\\
&\leq\frac{1}{4}\|\Delta M\|_{L^2}^2
+C\|v\|_{L^4}^4\|\nabla M\|_{L^2}^2\\
&\leq\frac{1}{4}\|\Delta M\|_{L^2}^2
+C\|v\|_{L^2}^2
\left(\|v\|_{L^2}^2+\|\nabla v\|_{L^2}^2\right)
\|\nabla M\|_{L^2}^2\\
&\leq\frac{1}{4}\|\Delta M\|_{L^2}^2
+C\mathcal E_0\left(1+\|\nabla v\|_{L^2}^2\right).        
    \end{split}
\end{equation*}
Furthermore, applying Lemma \ref{lem2.1} to the time-independent function $\nabla M(t,\cdot)$, we obtain
\begin{equation*}
    \begin{split}
\|\nabla M\|_{L^4}^4
&\leq C\left(
\sup_{x\in\mathbb T^2}
\int_{B_R(x)}|\nabla M(t,y)|^2\mathrm{d}y
\right)\times\left(\|\nabla^2M\|_{L^2}^2+\frac{1}{R^2}\|\nabla M\|_{L^2}^2\right)\\
&\leq C\varepsilon_1\left(\|\Delta M\|_{L^2}^2+\frac{1}{R^2}\|\nabla M\|_{L^2}^2\right)\\
&\leq\frac{1}{2}\|\Delta M\|_{L^2}^2
+\frac{C}{R^2}\mathcal E_0.        
    \end{split}
\end{equation*}
Choosing $\varepsilon_1>0$ sufficiently small and combining the above inequalities, we deduce that
\begin{equation}\label{d20}
 \|\Delta M\|_{L^2}^2\leq C\|\partial_tM\|_{L^2}^2
+C\mathcal E_0\left(1+\|\nabla v\|_{L^2}^2+\frac{1}{R^2}\right).   
\end{equation}
On the other hand, the magnetization equation and the preceding interpolation inequalities yield
\begin{equation}\label{d21}
    \begin{split}
\|\partial_tM\|_{L^2}^2
&\leq C\|v\|_{L^4}^2\|\nabla M\|_{L^4}^2
+C\|\Delta M\|_{L^2}^2+C\|H\|_{L^2}^2\\
&\leq C\|\Delta M\|_{L^2}^2
+C\mathcal E_0\left(1+\|\nabla v\|_{L^2}^2\right).        
    \end{split}
\end{equation}
We next derive the estimate for $\partial_tM$. Differentiating the magnetization equation of \eqref{a1} with respect to time, taking the $L^2(\mathbb T^2)$-inner product with $\partial_tM$ and integrating by parts, we obtain
\begin{equation}\label{d22}
    \begin{split}
&\frac{1}{2}\frac{\mathrm{d}}{\mathrm{d}t}\|\partial_tM\|_{L^2}^2
+\|\nabla\partial_tM\|_{L^2}^2\\
={}&-\int_{\mathbb T^2}
(\partial_tv\cdot\nabla)M\cdot\partial_tM\,\mathrm{d}x+\sum_{j=1}^2\int_{\mathbb T^2}(\partial_jM\times\partial_j\partial_tM)\cdot\partial_tM\,\mathrm{d}x\\
&+\int_{\mathbb T^2}|\nabla M|^2|\partial_tM|^2\,\mathrm{d}x-\int_{\mathbb T^2}(M\cdot H)|\partial_tM|^2\,\mathrm{d}x\\
&+\int_{\mathbb T^2}\partial_tH\cdot(\partial_tM+M\times\partial_tM)\mathrm{d}x,      \end{split}
\end{equation}
where we have used $\nabla\cdot v=0$ and the following cancellations
\begin{equation*}
 M\cdot\partial_tM=0,\qquad\bigl(\partial_tM\times(\Delta M+H)\bigr)
\cdot\partial_tM=0.   
\end{equation*}
For the last term on the right-hand side of \eqref{d22}, using the Maxwell equations and periodic integration by parts, we obtain
\begin{equation}\label{d23}
    \begin{split}
&\int_{\mathbb T^2}
\partial_tH\cdot(\partial_tM+M\times\partial_tM)\mathrm{d}x\\
={}&-\int_{\mathbb T^2}(\nabla\times E)\cdot(\partial_tM+M\times\partial_tM)\,\mathrm{d}x-\int_{\mathbb T^2}\partial_tM\cdot(\partial_tM+M\times\partial_tM)\mathrm{d}x\\
={}&-\int_{\mathbb T^2}E\cdot\nabla\times(\partial_tM+M\times\partial_tM)\mathrm{d}x-\|\partial_tM\|_{L^2}^2.        
    \end{split}
\end{equation}
We proceed to estimate each term on the right-hand side of \eqref{d22}. By H$\rm\ddot{o}$lder's, Ladyzhenskaya's and Young's inequalities, we have
\begin{equation*}
\begin{split}
    &\left|\int_{\mathbb T^2}
(\partial_tv\cdot\nabla)M\cdot\partial_tM\,\mathrm{d}x\right|\\
&\leq\|\partial_tv\|_{L^2}
\|\nabla M\|_{L^4}\|\partial_tM\|_{L^4}\\
&\leq\varepsilon\mathcal E_0\|\partial_tv\|_{L^2}^2
+\frac{C_\varepsilon}{\mathcal E_0}
\|\nabla M\|_{L^4}^2\|\partial_tM\|_{L^4}^2\\
&\leq\varepsilon\mathcal E_0\|\partial_tv\|_{L^2}^2+\frac{C_\varepsilon}{\mathcal E_0}
\|\nabla M\|_{L^2}\|\Delta M\|_{L^2}
\|\partial_tM\|_{L^2}
\left(\|\partial_tM\|_{L^2}
+\|\nabla\partial_tM\|_{L^2}\right)\\
&\leq\varepsilon\mathcal E_0\|\partial_tv\|_{L^2}^2
+\varepsilon\|\nabla\partial_tM\|_{L^2}^2+C_\varepsilon
\left(1+\frac{\|\Delta M\|_{L^2}^2}{\mathcal E_0}\right)
\|\partial_tM\|_{L^2}^2.
\end{split}    
\end{equation*}
Similarly,
\begin{equation*}
    \begin{split}
&\left|\sum_{j=1}^2\int_{\mathbb T^2}(\partial_jM\times\partial_j\partial_tM)\cdot\partial_tM\,\mathrm{d}x\right|\\
&\leq\|\nabla M\|_{L^4}\|\nabla\partial_tM\|_{L^2}\|\partial_tM\|_{L^4}\\
&\leq\varepsilon\|\nabla\partial_tM\|_{L^2}^2+C_\varepsilon\|\nabla M\|_{L^4}^2\|\partial_tM\|_{L^4}^2\\
&\leq2\varepsilon\|\nabla\partial_tM\|_{L^2}^2+C_\varepsilon\left(1+\|\nabla M\|_{L^2}^2\|\Delta M\|_{L^2}^2\right)\|\partial_tM\|_{L^2}^2.        
    \end{split}
\end{equation*}
Moreover,
\begin{equation*}
    \begin{split}
&\int_{\mathbb T^2}
|\nabla M|^2|\partial_tM|^2\,\mathrm{d}x\\
&\leq\|\nabla M\|_{L^4}^2\|\partial_tM\|_{L^4}^2\\
&\leq\varepsilon\|\nabla\partial_tM\|_{L^2}^2+C_\varepsilon
\left(1+\|\nabla M\|_{L^2}^2\|\Delta M\|_{L^2}^2\right)
\|\partial_tM\|_{L^2}^2,        
    \end{split}
\end{equation*}
and
\begin{equation*}
    \begin{split}
\left|\int_{\mathbb T^2}(M\cdot H)|\partial_t M|^2\,dx\right|
&\leq \|H\|_{L^2}\|\partial_t M\|_{L^4}^2\\
&\le C\|H\|_{L^2}\|\partial_t M\|_{L^2}
  \bigl(\|\partial_t M\|_{L^2}+\|\nabla\partial_t M\|_{L^2}\bigr)\\
&\leq \varepsilon\|\nabla\partial_t M\|_{L^2}^2
  +C_\varepsilon(1+\|H\|_{L^2}^2)\|\partial_t M\|_{L^2}^2.        
    \end{split}
\end{equation*}
Finally, recalling that $|M|=1$, we deduce from \eqref{d23} that
\begin{equation*}
    \begin{split}
&\left|\int_{\mathbb T^2}
E\cdot\nabla\times
(\partial_tM+M\times\partial_tM)\,\mathrm{d}x\right|\\
&\leq C\|E\|_{L^2}
\left(\|\nabla\partial_tM\|_{L^2}
+\|\nabla M\|_{L^4}\|\partial_tM\|_{L^4}\right)\\
&\leq\varepsilon\|\nabla\partial_tM\|_{L^2}^2
+C_\varepsilon\|E\|_{L^2}^2
+C\|\nabla M\|_{L^4}^2\|\partial_tM\|_{L^4}^2\\
&\leq2\varepsilon\|\nabla\partial_tM\|_{L^2}^2
+C_\varepsilon\mathcal E_0+C_\varepsilon
\left(1+\|\nabla M\|_{L^2}^2
\|\Delta M\|_{L^2}^2\right)
\|\partial_tM\|_{L^2}^2.        
    \end{split}
\end{equation*}
Substituting the above estimates into \eqref{d22} and choosing $\varepsilon>0$ sufficiently small, we obtain, in view of \eqref{c1} and \eqref{d21},
\begin{equation}\label{d24}
    \begin{split}
 &\frac{\mathrm{d}}{\mathrm{d}t}\|\partial_tM\|_{L^2}^2
+\|\nabla\partial_tM\|_{L^2}^2\\
&\leq\varepsilon\mathcal E_0\|\partial_tv\|_{L^2}^2
+C_\varepsilon\mathcal E_0+C_\varepsilon\left(1+\frac{\|\Delta M\|_{L^2}^2}{\mathcal E_0}\right)\|\partial_tM\|_{L^2}^2\\
&\leq\varepsilon\mathcal E_0\|\partial_tv\|_{L^2}^2+C_\varepsilon\mathcal E_0\left(1+\|\nabla v\|_{L^2}^2+\|\nabla F\|_{L^2}^2+\frac{\|\Delta M\|_{L^2}^2}{\mathcal E_0}\right)^2.       
    \end{split}
\end{equation}
We next turn to the momentum equation and the deformation equation. Recalling that
\begin{equation*}
    \begin{split}
\nabla\cdot(\nabla M\odot\nabla M)
&=(\nabla M)^\top\Delta M+\frac{1}{2}\nabla|\nabla M|^2,\\
(\nabla H)^\top M
&=\nabla(M\cdot H)-(\nabla M)^\top H,        
    \end{split}
\end{equation*}
we rewrite the momentum equation as
\begin{equation*}
    \begin{split}
 &\partial_tv+(v\cdot\nabla)v-\nu\Delta v
+\nabla\left(p+\frac{1}{2}|\nabla M|^2-M\cdot H\right)\\
&\qquad=\nabla\cdot(W'(F)F^\top)
-(\nabla M)^\top(\Delta M+H).       
    \end{split}
\end{equation*}
Since $M\cdot\partial_jM=0$, it follows from the magnetization equation that
\begin{equation*}
    \begin{split}
|(\nabla M)^\top(\Delta M+H)|
&\leq|\nabla M||M\times(\Delta M+H)|\\
&=\frac{1}{\sqrt{2}}|\nabla M||\partial_tM+(v\cdot\nabla)M|\\
&\leq C|\nabla M||\partial_tM|+C|v||\nabla M|^2.        
    \end{split}
\end{equation*}
Consequently, by the two-dimensional Gagliardo–Nirenberg inequality, \eqref{c1} and \eqref{d21}, we 
\begin{equation}\label{d25}
    \begin{split}
 &\|(\nabla M)^\top(\Delta M+H)\|_{L^2}^2\\
&\leq C\|\nabla M\|_{L^4}^2
\|\partial_tM\|_{L^4}^2+C\|v\|_{L^6}^2\|\nabla M\|_{L^6}^4\\
&\leq C\|\nabla M\|_{L^2}\|\Delta M\|_{L^2}\|\partial_tM\|_{L^2}
\left(\|\partial_tM\|_{L^2}+\|\nabla\partial_tM\|_{L^2}\right)\\
&\quad+C\|v\|_{L^2}^{\frac{2}{3}}\left(\|v\|_{L^2}+\|\nabla v\|_{L^2}\right)^{\frac{4}{3}}\|\nabla M\|_{L^2}^{\frac{4}{3}}
\|\Delta M\|_{L^2}^{\frac{8}{3}}\\
&\leq\frac{\varepsilon}{\mathcal E_0}
\|\nabla\partial_tM\|_{L^2}^2+C_\varepsilon
\left(1+\|\nabla v\|_{L^2}^2+\frac{\|\Delta M\|_{L^2}^2}{\mathcal E_0}\right)^2.       
    \end{split}
\end{equation}
Furthermore, using the assumptions on $W$, we obtain
\begin{equation}\label{d26}
    \begin{split}
&\|(v\cdot\nabla)v\|_{L^2}^2+\|\nabla\cdot(W'(F)F^\top)\|_{L^2}^2+\|(v\cdot\nabla)F\|_{L^2}^2+\|(\nabla v)F\|_{L^2}^2\\
&\leq C\left(\|v\|_{L^4}^2+\|F\|_{L^4}^2\right)
\left(\|\nabla v\|_{L^4}^2+\|\nabla F\|_{L^4}^2\right)\\
&\leq C\left(1+\|\nabla v\|_{L^2}^2
+\|\nabla F\|_{L^2}^2\right)
\left(\|\Delta v\|_{L^2}+\|\Delta F\|_{L^2}\right)\\
&\leq\varepsilon
\left(\|\Delta v\|_{L^2}^2+\|\Delta F\|_{L^2}^2\right)+C_\varepsilon
\left(1+\|\nabla v\|_{L^2}^2+\|\nabla F\|_{L^2}^2\right)^2.        
    \end{split}
\end{equation}
Taking the \(L^2(\mathbb T^2)\)-inner products of the momentum equation and the deformation equation with \(\partial_tv-\nu\Delta v\) and \(\partial_tF-\kappa\Delta F\), respectively, and adding the resulting identities, we deduce from \eqref{d25} and \eqref{d26} that
\begin{equation}\label{d27}
    \begin{split}
 &\frac{\mathrm{d}}{\mathrm{d}t}
\left(\nu\|\nabla v\|_{L^2}^2+\kappa\|\nabla F\|_{L^2}^2\right)+c\left(
\|\partial_tv\|_{L^2}^2+\|\partial_tF\|_{L^2}^2
+\|\Delta v\|_{L^2}^2+\|\Delta F\|_{L^2}^2
\right)\\
&\leq\frac{\varepsilon}{\mathcal E_0}
\|\nabla\partial_tM\|_{L^2}^2+C_\varepsilon\left(1+\|\nabla v\|_{L^2}^2+\|\nabla F\|_{L^2}^2+\frac{\|\Delta M\|_{L^2}^2}{\mathcal E_0}\right)^2,       
    \end{split}
\end{equation}
where $c>0$ depends only on $\nu$ and $\kappa$.

Multiplying \eqref{d27} by $\mathcal E_0$, adding \eqref{d24} and choosing $\varepsilon>0$ sufficiently small, we obtain, in view of \eqref{d20},
\begin{equation}\label{d28}
    \begin{split}
&\frac{\mathrm{d}}{\mathrm{d}t}
\left(\nu\|\nabla v\|_{L^2}^2
+\kappa\|\nabla F\|_{L^2}^2
+\frac{\|\partial_tM\|_{L^2}^2}{\mathcal E_0}\right)\\
&\leq C\left(1+\|\nabla v\|_{L^2}^2
+\|\nabla F\|_{L^2}^2
+\frac{\|\Delta M\|_{L^2}^2}{\mathcal E_0}\right)^2\\
&\leq C\left(1+\|\nabla v\|_{L^2}^2
+\|\nabla F\|_{L^2}^2
+\frac{\|\Delta M\|_{L^2}^2}{\mathcal E_0}\right)\\
&\qquad\times
\left(1+\frac{1}{R^2}
+\nu\|\nabla v\|_{L^2}^2
+\kappa\|\nabla F\|_{L^2}^2
+\frac{\|\partial_tM\|_{L^2}^2}{\mathcal E_0}\right).        
    \end{split}
\end{equation}
For any $\tau\leq t\leq\widetilde T$ and
\begin{equation*}
 0<h\leq\min\left\{\frac{\tau}{2},R^2,1\right\},   
\end{equation*}
applying \eqref{c1}, \eqref{c2} and Lemma \ref{lem3.3} on the interval $[t-h,t]$, we obtain
\begin{equation}\label{d29}
  \begin{split}
&\int_{t-h}^{t}\left(1+\|\nabla v(s)\|_{L^2}^2
+\|\nabla F(s)\|_{L^2}^2+\frac{\|\Delta M(s)\|_{L^2}^2}{\mathcal E_0}\right)\mathrm{d}s\\
&\leq h+C\mathcal E_0+\mathcal L+C\left(1+h+\frac{h}{R^2}\right)
\leq C.      
  \end{split}  
\end{equation}
Consequently, by \eqref{d21},
\begin{equation}\label{d30}
    \begin{split}
&\int_{t-h}^{t}
\left(1+\frac{1}{R^2}
+\nu\|\nabla v(s)\|_{L^2}^2
+\kappa\|\nabla F(s)\|_{L^2}^2
+\frac{\|\partial_sM(s)\|_{L^2}^2}{\mathcal E_0}\right)
\mathrm{d}s\\
&\leq C\left(1+h+\frac{h}{R^2}\right).        
    \end{split}
\end{equation}
Applying Gr\''onwall's inequality to \eqref{d28} and using \eqref{d29}, we deduce that, for any $t-h\leq s\leq t$,
\begin{equation*}
    \begin{split}
&1+\frac{1}{R^2}
+\nu\|\nabla v(t)\|_{L^2}^2
+\kappa\|\nabla F(t)\|_{L^2}^2
+\frac{\|\partial_tM(t)\|_{L^2}^2}{\mathcal E_0}\\
&\leq C\left(1+\frac{1}{R^2}+\nu\|\nabla v(s)\|_{L^2}^2
+\kappa\|\nabla F(s)\|_{L^2}^2+\frac{\|\partial_sM(s)\|_{L^2}^2}{\mathcal E_0}
\right).        
    \end{split}
\end{equation*}
Integrating the above inequality with respect to $s$ over $[t-h,t]$ and recalling \eqref{d30}, we obtain
\begin{equation*}
    \begin{split}
&1+\frac{1}{R^2}+\nu\|\nabla v(t)\|_{L^2}^2+\kappa\|\nabla F(t)\|_{L^2}^2+\frac{\|\partial_tM(t)\|_{L^2}^2}{\mathcal E_0}\\
&\leq\frac{C}{h}\int_{t-h}^{t}\left(1+\frac{1}{R^2}+\nu\|\nabla v(s)\|_{L^2}^2+\kappa\|\nabla F(s)\|_{L^2}^2+\frac{\|\partial_sM(s)\|_{L^2}^2}{\mathcal E_0}\right)\mathrm{d}s\\
&\leq\frac{C}{h}.        
    \end{split}
\end{equation*}
Taking $h=\min\{\frac{\tau}{2},R^2,1\}$ and combining the preceding estimate with \eqref{d20}, we finally obtain
\begin{equation}\label{d31}
\begin{split}
\int_{\mathbb T^2}|\nabla^2M(t,x)|^2\,\mathrm{d}x
&=\int_{\mathbb T^2}|\Delta M(t,x)|^2\,\mathrm{d}x\\
&\leq C\|\partial_tM(t)\|_{L^2}^2+C\mathcal E_0
\left(1+\|\nabla v(t)\|_{L^2}^2+\frac{1}{R^2}\right)\\
&\leq C\mathcal E_0
\left(1+\frac{1}{\tau}+\frac{1}{R^2}\right).    
\end{split}    
\end{equation}
It remains to justify the above estimate for weak solutions. For each fixed $m$, the regularity given by Lemma 3.1 and the equations imply that
\begin{equation*}
\partial_tM^m\in L^2(0,\widetilde T;H^1),
\qquad
\partial_{tt}M^m\in L^2(0,\widetilde T;H^{-1})    
\end{equation*}
on any closed interval of strong existence. Thus the preceding time differentiation and testing can be justified by time difference quotients. In particular, the constant in \eqref{d31} is independent of $m$.

We claim that the strong approximations constructed in the proof of Theorem \ref{thm3.1} satisfy, for all sufficiently large $m$,
\begin{equation}\label{d32}
 \operatorname*{ess\,sup}_{0\leq t\leq\widetilde T,\;x\in\mathbb T^2}
\int_{B_R(x)}|\nabla M^m(t,y)|^2\mathrm{d}y
<\varepsilon_1.   
\end{equation}
Otherwise, by the strong convergence of the initial data and the continuity of $M^m$ in $H^1$, there exists a sequence of first times $t_m\in(0,\widetilde T]$ such that
\begin{equation*}
 \sup_{x\in\mathbb T^2}\int_{B_R(x)}|\nabla M^m(t_m,y)|^2\,\mathrm{d}y
=\varepsilon_1.   
\end{equation*}
Here Lemmas \ref{lem3.2} and \ref{lem3.3} exclude the termination of the strong solutions before reaching this threshold.

Passing to a subsequence, we may assume that $t_m\to t_0\in[0,\widetilde T]$. By \eqref{d21}, Lemma \ref{lem3.3} and the basic energy estimate, we have
\begin{equation*}
 \int_0^{t_m}\|\partial_tM^m(s)\|_{L^2}^2\mathrm{d}s\leq C,   
\end{equation*}
where $C$ is independent of $m$. Consequently, for any $0\leq s<t_m$,
\begin{equation*}
    \begin{split}
 \|M^m(t_m)-M^m(s)\|_{L^2}
&\leq\int_s^{t_m}\|\partial_tM^m(r)\|_{L^2}\mathrm{d}r\\
&\leq(t_m-s)^{\frac{1}{2}}\left(\int_s^{t_m}\|\partial_tM^m(r)\|_{L^2}^2\mathrm{d}r\right)^{\frac{1}{2}}\\
&\leq C(t_m-s)^{\frac{1}{2}}.       
    \end{split}
\end{equation*}
For any fixed $s<t_0$, the compactness argument in the proof of Theorem \ref{thm3.1} and the uniqueness established in Theorem \ref{thm4.1} yield
\begin{equation*}
M^m(s)\to M(s)
\quad\text{strongly in }L^2(\mathbb T^2).    
\end{equation*}
Passing to the limit first as $m\to\infty$ and then as $s\to t_0^-$, we obtain
\begin{equation*}
M^m(t_m)\to M(t_0)
\quad\text{strongly in }L^2(\mathbb T^2).    
\end{equation*}
If $t_0=0$, the same conclusion follows by taking $s=0$ and using the strong convergence of the initial data.

If $t_0>0$, applying \eqref{d31} with $\tau=\frac{t_0}{2}$ and passing to the endpoint $t_m$, we obtain
\begin{equation*}
 \sup_m\|\nabla^2M^m(t_m)\|_{L^2}^2
\leq C\sup_m\mathcal E_0^m
\left(1+\frac{2}{t_0}+\frac{1}{R^2}\right)<\infty   
\end{equation*}
after discarding finitely many indices. Hence, by the compact embedding $H^2(\mathbb T^2)\subset\subset H^1(\mathbb T^2)$,
\begin{equation*}
M^m(t_m)\to M(t_0)
\qquad\text{strongly in }H^1(\mathbb T^2).   
\end{equation*}
If $t_0=0$, the weak convergence of the endpoint data to the initial data, the basic energy inequality \eqref{c1}, the convexity of $W$ and $\mathcal E_0^m\to\mathcal E_0$ yield
\begin{equation*}
\limsup_{m\to\infty}\|\nabla M^m(t_m)\|_{L^2}^2\leq\|\nabla M_0\|_{L^2}^2.    
\end{equation*}
Together with weak lower semicontinuity, this again implies strong convergence in $H^1$.

Consequently, in both cases,
\begin{equation*}
    \begin{split}
\varepsilon_1&=\lim_{m\to\infty}\sup_{x\in\mathbb T^2}
\int_{B_R(x)}|\nabla M^m(t_m,y)|^2\,\mathrm{d}y\\
&=\sup_{x\in\mathbb T^2}\int_{B_R(x)}|\nabla M(t_0,y)|^2\,\mathrm{d}y\\
&<\varepsilon_1,        
    \end{split}
\end{equation*}
where we have used $M\in C([0,\widetilde T];H^1)$. This contradiction proves \eqref{d32}.

Finally, by \eqref{d31} and \eqref{d32}, we have
\begin{equation*}
\sup_{\tau\leq t\leq\widetilde T}
\int_{\mathbb T^2}|\nabla^2M^m(t,x)|^2\,\mathrm{d}x
\leq C\mathcal E_0^m
\left(1+\frac{1}{\tau}+\frac{1}{R^2}\right).    
\end{equation*}
Passing to the limit as $m\to\infty$, by weak lower semicontinuity and the convergence of the initial energies, we obtain
\begin{equation*}
\operatorname*{ess\,sup}_{\tau\leq t\leq\widetilde T}
\int_{\mathbb T^2}|\nabla^2M(t,x)|^2\,\mathrm{d}x
\leq C\mathcal E_0
\left(1+\frac{1}{\tau}+\frac{1}{R^2}\right).    
\end{equation*}
Since
\begin{equation*}
M\in C([\tau,\widetilde T];H^1)\cap L^\infty(\tau,\widetilde T;H^2),    
\end{equation*}
we further have $M\in C_w([\tau,\widetilde T];H^2)$. The weak lower semicontinuity of the $L^2$-norm of $\nabla^2M$ therefore gives
\begin{equation*}
 \sup_{\tau\leq t\leq\widetilde T}\int_{\mathbb T^2}|\nabla^2M(t,x)|^2\mathrm{d}x
\leq C\mathcal E_0\left(1+\frac{1}{\tau}+\frac{1}{R^2}\right).   
\end{equation*}
This completes the proof of Corollary \ref{cor4.2}. 
\end{proof}

    \section*{Declarations}

\noindent\textbf{Data Availability Statement}\quad Data sharing not applicable to this
article as no datasets were generated or analysed during the current study.

\medskip
\noindent\textbf{Disclosure of AI assistance}\quad During the preparation of the manuscript,
the authors used AI tools (such as ChatGPT) to assist with language polishing, checking
calculations and proofs, and carrying out auxiliary computations.

\medskip
\noindent\textbf{Conflict of interest}\quad On behalf of all authors, the corresponding
author states that there is no conflict of interest.

\end{document}